\documentclass[11pt,reqno]{amsart}
\usepackage[a4paper,left=29mm,right=29mm,top=28mm,bottom=28mm]{geometry}
\usepackage[T1]{fontenc}
\usepackage{lmodern}
\usepackage{amsmath,amssymb,amsthm,mathtools}
\usepackage{microtype,enumitem,needspace,booktabs,tabularx,array}
\usepackage{xcolor}
\definecolor{linkblue}{RGB}{24,55,88}
\usepackage[colorlinks=true,linkcolor=linkblue,citecolor=linkblue,urlcolor=linkblue]{hyperref}
\hypersetup{
 pdftitle={Equivalent Algebraic Characterizations of Local Smoothing Estimates},
 pdfsubject={Real and complex locally smoothing polynomials in two spatial variables},
 pdfkeywords={real local smoothing, complex local smoothing, homogeneous polynomials, characteristic varieties, root selections, Puiseux expansion}
}
\newcommand{\C}{\mathbb C}
\newcommand{\R}{\mathbb R}
\newcommand{\CP}{\mathbb{CP}}
\newcommand{\eps}{\varepsilon}
\DeclareMathOperator{\supp}{supp}
\newtheorem{theorem}{Theorem}[section]
\newtheorem{proposition}[theorem]{Proposition}
\newtheorem{lemma}[theorem]{Lemma}
\newtheorem{corollary}[theorem]{Corollary}
\theoremstyle{definition}
\newtheorem{definition}{Definition}[section]
\theoremstyle{remark}
\newtheorem{remark}[theorem]{Remark}
\numberwithin{equation}{section}
\allowdisplaybreaks[2]
\title[Equivalent algebraic characterizations]{Equivalent Algebraic Characterizations of Local Smoothing Estimates}
\author{Bin Deng}
\author{Jiahuan Li}
\author{Yilu Liu}
\date{Revised proof draft, December 10, 2026}

\newcommand{\Sone}{\mathbb S^1}
\newcommand{\LS}{\mathsf{LS}^{+}_{\R,2}}
\DeclareMathOperator{\Var}{Var}
\newcommand{\ind}{\mathbf 1}

\begin{document}
\begin{abstract}
We classify homogeneous characteristic polynomials of positive temporal
degree in two spatial variables by the existence of a semialgebraic
root selection satisfying local smoothing estimates. For real
frequencies and positive real time, a selected angular root $g=a-ib$
works precisely when $b\ge0$ and $a$ is bounded on every bounded-damping
set $\{b\le B\}$. The polynomial existence criterion is
$\pi_P(\mathcal G_P)=X_P$, where $X_P$ is the cut frequency circle and
$\mathcal G_P$ records the allowed limits of stable roots.
For the unit-modulus complex spacetime propagator, the polynomial
criterion is $\gcd(c_1,\ldots,c_m)=1$ after primitive reduction.
A prescribed complex root works precisely when it is essentially bounded
relative to frequency and agrees almost everywhere on each chamber
of a finite real hyperplane arrangement with a holomorphic root. For a
complex selection, an $L^4$ bound for one cutoff equal to one near
an entire frequency sphere already forces both requirements.
\end{abstract}
\maketitle
\tableofcontents
\clearpage

\section{Introduction and main results}
\label{sec:introduction}

For the wave equation, the two roots of
\(\tau^2-|\xi|^2=0\) give the half-wave propagators
\(e^{\mp it|D|}\). Sogge's local smoothing problem~\cite{Sogge}
asks how much spatial regularity one gains by averaging in time.
OpenAI~\cite{OpenAIWave} proved the Euclidean half-wave estimates
in every spatial dimension \(n\ge2\). Which other homogeneous
characteristic polynomials give rise to such estimates?

Even in two spatial variables, a root may ramify or have a pole
in an angular direction. When several roots are available, one may
also follow different branches on different parts of frequency
space. We give criteria for a polynomial to admit at least one
root selection satisfying the full range of local smoothing estimates.
For a given polynomial we also characterize all such selections.

The distinction already appears for the quadratic equation
\(\tau^2=\zeta_1\zeta_2\) in two complex spatial variables.
Using principal square roots, put
\[
 \Phi_1(\zeta)=\sqrt{\zeta_1}\sqrt{\zeta_2},
 \qquad
 \Phi_2(\zeta)=\sqrt{\zeta_1\zeta_2}.
\]
Here \(\sqrt{-s}=i\sqrt{s}\) for \(s\ge0\). Both selections are
semialgebraic and positively homogeneous of degree one. They satisfy
\[
 |\Phi_1(\zeta)|=|\Phi_2(\zeta)|
   =\sqrt{|\zeta_1\zeta_2|}\le |\zeta|/\sqrt2.
\]
Yet the propagator with multiplier
\(e^{-i\operatorname{Re}(t\Phi_1(\zeta))}\), \(t\in\C\), satisfies
the full range of estimates, whereas the one associated with \(\Phi_2\)
fails the spacetime \(L^4\) estimate even on a single fixed frequency
annulus. The two selections differ in the geometry of their jumps.
Those of \(\Phi_1\) lie in two real hyperplanes, while the jump set
of \(\Phi_2\) is curved near \((1,-1)\).

For real frequencies and real time a different issue arises.
A complex root \(\phi(r\omega)=r(a(\omega)-ib(\omega))\) gives
\[
 e^{-it\phi(r\omega)}=e^{-itr a(\omega)}e^{-tr b(\omega)}.
\]
On a fixed positive time interval, a pole of \(a\) is compatible
with local smoothing if \(b\) tends to \(+\infty\) on the same
side. No comparison of their rates of divergence is needed.
For complex time the factor \(e^{-i\operatorname{Re}(t\Phi)}\)
has modulus one. A pole on any open chamber then obstructs the
estimate.

In both settings \(P\) is a nonzero homogeneous polynomial of
arbitrary degree with complex coefficients. We allow reducible
polynomials and repeated factors. We take root selections to be
semialgebraic in real coordinates, homogeneous
of degree one under positive real dilations and defined up to sets
of measure zero. A single selection must satisfy the estimates for
all \(2\le p<\infty\), all smooth annular cutoffs and every
\(\eps>0\). The exponents below allow an additional loss of
\(\eps\) derivatives. The subscript \(2\) counts spatial variables
over the indicated field.
\begin{center}
\renewcommand{\arraystretch}{1.25}
\begin{tabularx}{\textwidth}{@{}lXX@{}}
\toprule
 & Real setting & Complex setting\\
\midrule
Spatial variables & $x,\xi\in\R^2$ & $z,\zeta\in\C^2\simeq\R^4$\\
Time domain & $I=[1,2]$ & $\mathbb D=\{t\in\C:|t|<1\}$\\
Sobolev exponent & $\sigma_{\R}(p)=\max\{0,\frac12-\frac2p\}$
 & $\sigma_{\C}(p)=\max\{0,1-\frac4p\}$\\
Polynomial class & $\mathsf{RLS}_2$ & $\mathsf{CLS}_2$\\
\bottomrule
\end{tabularx}
\end{center}

\subsection{Real time and the stable characteristic set}
\label{sec:real-definitions}

Let \(\xi=(\xi_1,\xi_2)\in\R^2\), \(\tau\in\C\), and write
\[
 P(\tau,\xi)=\sum_{j=0}^{m}p_j(\xi)\tau^j
        \in\C[\tau,\xi_1,\xi_2]\setminus\{0\}.
\]
Here \(P\) is homogeneous of total degree \(d\), \(m=\deg_\tau P\)
and \(p_m\not\equiv0\). Each nonzero \(p_j\) has degree \(d-j\).
Write \(\xi=r\omega\), where \(r=|\xi|>0\) and \(\omega\in\Sone\).
A semialgebraic set is a finite Boolean combination of real polynomial
equalities and inequalities. A map is semialgebraic if its graph is.

\begin{definition}[Full real-variable root selection]
Let \(U\subset\Sone\) be open and semialgebraic with finite complement.
A \emph{full semialgebraic root selection} of \(P\) on the cone over
\(U\) has the form
\[
 \phi(r\omega)=r\,g(\omega),\qquad
 g:U\longrightarrow\C,\qquad P(g(\omega),\omega)=0,
\]
where \(g=a-ib\) is semialgebraic and \(a,b\) are real-valued.
\end{definition}

A semialgebraic homogeneous root defined almost everywhere has this
form after finitely many directions are removed. By semialgebraic
cell decomposition we may delete finitely many more directions to
make \(a,b\) real analytic on each remaining arc. We call this a
\emph{regular representative}. Two regular representatives of the same
selection agree on every common open arc by continuity. We test
the conditions below on any such representative, with \(U\)
denoting its domain on the circle.

Put \(\mathcal A_{\R}=\{\eta\in\R^2:1/2<|\eta|<2\}\).
For \(\chi\in C_c^\infty(\mathcal A_{\R})\) and \(N\ge2\), set
\begin{equation}\label{real:eq:T}
 T^\phi_{\chi,N}f(t,x)=
 (2\pi)^{-2}\int_{\R^2}e^{ix\cdot\xi-it\phi(\xi)}
     \chi(\xi/N)\widehat f(\xi)\,d\xi,\qquad
 \widehat f(\xi)=\int_{\R^2}e^{-ix\cdot\xi} f(x)\,dx .
\end{equation}
Initially \(\widehat f\) is smooth and compactly supported away from
the origin and the rays over \(\Sone\setminus U\). These data are
dense in \(L^p(\R^2)\) for \(1<p<\infty\), as shown in
Section~\ref{real:sec:prelim}.

We write \(\LS(\phi)\) if for every such \(\chi\), every
\(2\le p<\infty\) and every \(\varepsilon>0\) there is a constant
\(C\), independent of \(N,f\), such that
\begin{equation}\label{real:eq:LS}
 \|T^\phi_{\chi,N}f\|_{L^p(I\times\R^2)}
 \leq C N^{\sigma_{\R}(p)+\varepsilon}\|f\|_{L^p(\R^2)},\qquad
 \sigma_{\R}(p)=\max\{0,\tfrac12-\tfrac2p\}.
\end{equation}
Here \(I=[1,2]\). We call a root \emph{stable} if \(b\ge0\).

\begin{definition}[Real locally smoothing polynomial]\label{def:rlsp}
We write \(P\in\mathsf{RLS}_2\) if \(P\) admits a full semialgebraic
root selection \(\phi\) satisfying \(\LS(\phi)\). Different arcs may
use roots of different irreducible factors.
\end{definition}

To decide whether such a selection exists, we must keep track of the
two sides of each direction where the degree in \(\tau\) drops.
For \(m\ge1\) put
\[
 E_P=\{\omega\in\Sone:p_m(\omega)=0\},\qquad U_P=\Sone\setminus E_P.
\]
Since \(p_m\) is a nonzero homogeneous binary form, \(E_P\) is finite.
Cut \(\Sone\) at the points of \(E_P\), keeping the two ends of each
component of \(U_P\) separate. Denote the resulting disjoint union of
closed arcs by \(X_P\), with \(X_P=\Sone\) if \(E_P=\varnothing\).
This allows a stable branch on one side to have a different limit
from the branch chosen on the other.

Compactify the real part and the damping separately, using the
extended intervals \(\overline{\R}=[-\infty,+\infty]\) and
\(\overline{\R}_+=[0,+\infty]\) with their order topologies. Define
\begin{align*}
 \mathcal Z_P^- &=
 \{(\omega,a,b)\in U_P\times\R\times[0,\infty):
                           P(a-ib,\omega)=0\},\\
 \mathcal B &=
 X_P\times\{-\infty,+\infty\}\times[0,\infty),\\
 \mathcal G_P &=
 \overline{\mathcal Z_P^-}^{\,X_P\times\overline{\R}\times\overline{\R}_+}
          \setminus\mathcal B .
\end{align*}
The closure is taken in the indicated product topology.
Removing \(\mathcal B\) discards exactly those limits at which
the real part is infinite and the damping is finite. Let
\(\pi_P:\mathcal G_P\to X_P\) denote projection onto the first coordinate.

\Needspace{6\baselineskip}
\begin{theorem}[Classification of real locally smoothing polynomials]\label{real:thm:P}
A nonzero polynomial independent of \(\tau\) is not a real locally smoothing polynomial. If \(\deg_\tau P\ge1\), then
\[
 \boxed{\,P\text{ is a real locally smoothing polynomial}
          \quad\Longleftrightarrow\quad
          \pi_P(\mathcal G_P)=X_P.\,}
\]
Thus each ordinary direction must admit a stable root, and each
side of a cut must admit a stable branch with an allowed limit.
\end{theorem}

For the positive half-wave, \(g(\omega)=1\) and \(X_P=\Sone\).
The points \((\omega,1,0)\) project onto the whole circle.
Section~\ref{real:sec:examples} gives two roots with the same
real pole for which the damping leads to opposite conclusions.

\subsection{Complex time and the projective characteristic curve}
\label{sec:complex-definitions}

We use the real bilinear Fourier pairing
\[
 \langle z,\zeta\rangle=\operatorname{Re}(z_1\zeta_1+z_2\zeta_2),
 \qquad
 \widehat f(\zeta)=\int_{\C^2}e^{-i\langle z,\zeta\rangle}f(z)\,dz.
\]
Let $\mathbb D=\{t\in\C:|t|<1\}$ and
$\mathcal A_{\C}=\{\zeta\in\C^2:1/2<|\zeta|<2\}$. For a measurable
function $\Phi$ defined almost everywhere, set
\begin{equation}\label{eq:propagator}
 T_{\Phi,R}^{\chi}f(z,t)
 =\frac1{(2\pi)^4}\int_{\C^2}
 e^{i\operatorname{Re}(z\cdot\zeta-t\Phi(\zeta))}
 \chi(\zeta/R)\widehat f(\zeta)\,d\zeta,
 \quad \chi\in C_c^\infty(\mathcal A_{\C}),\quad R\ge2.
\end{equation}
Here $dz$ and $d\zeta$ are four-dimensional Lebesgue measure, and $dt$ is two-dimensional Lebesgue measure. The temporal factor has modulus one for every complex $t$.

\begin{definition}[Complex locally smoothing polynomial]
\label{def:clsp}
A nonzero homogeneous polynomial
$P\in\C[\tau,\zeta_1,\zeta_2]$ is called a
\emph{complex locally smoothing polynomial} if there exist a
semialgebraic set $E\subset\C^2\setminus\{0\}$ of full measure,
invariant under positive real dilations, and a semialgebraic map
$\Phi:E\to\C$ such that
\begin{equation}\label{eq:admissible-selection}
 P(\Phi(\zeta),\zeta)=0,
 \qquad \Phi(r\zeta)=r\Phi(\zeta)
 \quad(\zeta\in E,\ r>0),
\end{equation}
and, for every $2\le p<\infty$, every $\eps>0$, and every
$\chi\in C_c^\infty(\mathcal A_{\C})$,
\begin{equation}\label{eq:complex-sogge}
 \|T_{\Phi,R}^{\chi}f\|_{L^p(\C^2\times\mathbb D)}
 \le C_{\Phi,\chi,p,\eps}
 R^{\sigma_{\C}(p)+\eps}\|f\|_{L^p(\C^2)},
 \qquad \sigma_{\C}(p)=\max\{0,1-4/p\},
\end{equation}
uniformly for $R\ge2$ and $f\in\mathcal S(\C^2)$.
We denote the class by $\mathsf{CLS}_2$.
\end{definition}

A pair \((E,\Phi)\) as in Definition~\ref{def:clsp} satisfying
\eqref{eq:admissible-selection} is called an \emph{admissible root
selection}, whether or not \eqref{eq:complex-sogge} holds.
The cutoff may meet a branch direction.

Write
\begin{equation}\label{eq:primitive-polynomial}
 P(\tau,\zeta)=\sum_{j=0}^m a_j(\zeta)\tau^j,
 \quad G(\zeta)=\gcd(a_0,\ldots,a_m),
 \quad Q=P/G=\sum_{j=0}^m c_j(\zeta)\tau^j.
\end{equation}
All greatest common divisors are taken in $\C[\zeta_1,\zeta_2]$,
up to multiplication by a nonzero constant. The homogeneous polynomial
$Q$ is primitive in its temporal coefficients. Let
\[
 \mathcal C_Q=\{[\tau:\zeta_1:\zeta_2]\in\CP^2:Q(\tau,\zeta)=0\},
 \qquad p_\infty=[1:0:0],
\]
and consider the projection
\begin{equation}\label{eq:projective-projection}
 \pi:\mathcal C_Q\setminus\{p_\infty\}\longrightarrow\CP^1,
 \qquad [\tau:\zeta_1:\zeta_2]\longmapsto[\zeta_1:\zeta_2].
\end{equation}
Removing $G$ removes precisely the characteristic components supported
over a single spatial projective direction.

\Needspace{6\baselineskip}
\begin{theorem}[Classification of complex locally smoothing polynomials]
\label{thm:classification}
Let $P\in\C[\tau,\zeta_1,\zeta_2]$ be nonzero and homogeneous,
with $m=\deg_\tau P\ge1$, and let $Q$ be given by
\eqref{eq:primitive-polynomial}. The following are equivalent:
\begin{enumerate}[label=\textup{(\roman*)}]
 \item $P\in\mathsf{CLS}_2$;
 \item the projection \eqref{eq:projective-projection} is surjective;
 equivalently, $Q(\tau,\zeta)=0$ has a finite complex root in $\tau$
 for every $\zeta\in\C^2\setminus\{0\}$;
 \item $\gcd(c_1,\ldots,c_m)=1$.
\end{enumerate}
When these conditions hold, there is a single admissible selection
$\Phi$ that is holomorphic on each chamber of a finite arrangement of
real hyperplanes through the origin and satisfies
\[
 |\Phi(\zeta)|\le C_P|\zeta|.
\]
This selection satisfies \eqref{eq:complex-sogge} on every fixed bounded
complex time disk, with a constant allowed to depend on the disk.
\end{theorem}

The criterion in \textup{(iii)} reads
\(\gcd(a_1/G,\ldots,a_m/G)=1\). Only the positive powers of
\(\tau\) enter this last gcd. If their coefficients all vanish
at one projective direction, primitivity forces \(c_0\ne0\) there,
so the fiber has no finite root. Otherwise at least one root
remains finite in each direction, even if other roots diverge.
A nonzero polynomial independent of \(\tau\) has no selection
on a set of full measure, since its spatial zero set has measure zero.

\subsection{Which root selections satisfy the estimates?}
\label{sec:selection-statements}

For a stable root in real time, the question is whether its real
part can become arbitrarily large on the unit circle while the
damping stays bounded.

\begin{theorem}[Classification of real-variable root selections]\label{real:thm:phi}
Let \(\phi\) be any full semialgebraic root selection and write \(g=a-ib\) on a regular representative \(U\). Then \(\LS(\phi)\) holds if and only if
\begin{enumerate}
 \item \(b(\omega)\geq0\) for every \(\omega\in U\);
 \item for every finite \(B\geq0\) there exists \(A_B<\infty\) such that
 \[
   \omega\in U,\quad b(\omega)\leq B
       \quad\Longrightarrow\quad |a(\omega)|\leq A_B .
 \]
\end{enumerate}
Equivalently, for a stable selection, \(b\to+\infty\) on every
side on which \(|a|\to\infty\). The root may jump across exceptional rays.
\end{theorem}

For complex time, a single \(L^4\) estimate detects both poles and
curved jumps. Fix a nonnegative radial \(\chi_*\in C_c^\infty(\mathcal A_{\C})\)
such that
\begin{equation}\label{sel:fixed-cutoff}
 \chi_*(\eta)=1\qquad\text{if }3/4\le|\eta|\le5/4.
\end{equation}
Thus \(\chi_*(\zeta/2)=1\) near the entire sphere \(|\zeta|=2\).

\Needspace{19\baselineskip}
\begin{theorem}[Classification of complex-variable root selections]
\label{thm:selection-classification}
Let $P\in\C[\tau,\zeta_1,\zeta_2]$ be nonzero and homogeneous
of positive temporal degree, and let $\Phi$ be an admissible root
selection. The following are equivalent:
\begin{enumerate}[label=\textup{(\roman*)}]
 \item the estimate \eqref{eq:complex-sogge} holds for this selection
 for every finite $p\ge2$, every $\eps>0$, and every smooth annular
 cutoff $\chi$;
 \item at the single frequency scale $R_0=2$, the operator
 \begin{equation}\label{sel:fixed-band}
  T_{\Phi,2}^{\chi_*}:L^4(\C^2)\longrightarrow
                        L^4(\C^2\times\mathbb D)
 \end{equation}
 is bounded;
 \item both of the following hold:
 \begin{enumerate}[label=\textup{(\alph*)}]
  \item the selected root is essentially bounded relative to frequency,
  \begin{equation}\label{sel:essential-bound}
   \operatorname*{ess\,sup}_{\zeta\ne0}
             \frac{|\Phi(\zeta)|}{|\zeta|}<\infty;
  \end{equation}
  \item there are finitely many real linear hyperplanes through the
  origin such that, on every chamber of their complement, $\Phi$
  agrees almost everywhere with one holomorphic root of $P$.
 \end{enumerate}
\end{enumerate}
When these conditions hold, the estimates also hold on every fixed
bounded complex time disk.
\end{theorem}

Thus a single \(L^4\) estimate at \(R=2\) determines the full
range of estimates at all frequencies.
Both obstructions can already be seen at this scale. A pole produces
arbitrarily rapid oscillation even on this annulus, and the geometry
of a jump is unchanged by dilation. Only changes between distinct
roots matter. A cut across which the same holomorphic root continues
has no effect.

\paragraph{The two square roots.}
Return to \(\tau^2=\zeta_1\zeta_2\). The root \(\Phi_1\) is
holomorphic on each of the four chambers cut out by
\(\operatorname{Im}\zeta_1=0\) and \(\operatorname{Im}\zeta_2=0\).
Together with the common size bound, this proves \textup{(iii)}
for \(\Phi_1\). In contrast, \(\Phi_2\) jumps across
\[
 \operatorname{Im}(\zeta_1\zeta_2)=0,\qquad
 \operatorname{Re}(\zeta_1\zeta_2)<0
\]
with one-sided limits \(i\) and \(-i\) at \((1,-1)\).
On the real affine plane
\(\zeta_1=1+s+is,\ \zeta_2=-1+iu\), the interface has equation
\[
 u=\frac{s}{1+s},\qquad u''(0)=-2.
\]
This transverse section has nonzero curvature, so the interface
cannot lie locally in a finite union of real hyperplanes. Dilation
by \(\sqrt2\) carries the same obstruction to
\((\sqrt2,-\sqrt2)\) on the sphere \(|\zeta|=2\), near which
\(\chi_*(\zeta/2)=1\).
Thus \(\Phi_2\) fails \eqref{sel:fixed-band} by
Theorem~\ref{thm:selection-classification}, although the polynomial
itself belongs to \(\mathsf{CLS}_2\).

\begin{corollary}\label{cor:monic}
Every homogeneous polynomial of positive temporal degree that is monic
in $\tau$ belongs to $\mathsf{CLS}_2$.
\end{corollary}
\begin{proof}
Condition \textup{(iii)} of Theorem~\ref{thm:classification}
holds because the leading coefficient is \(1\).
\end{proof}

\begin{remark}[Almost-everywhere representatives]\label{sel:ae-remark}
For \(P=\tau(\zeta_1\tau-\zeta_2^2)\), choose \(\Phi=\zeta_2^2/\zeta_1\)
on \(\{\operatorname{Im}\zeta_1=0,\ \zeta_1\ne0\}\) and \(0\) elsewhere.
This selection is unbounded on the unit sphere but agrees almost
everywhere with the zero root. Both give the same propagator,
which explains the essential supremum in \eqref{sel:essential-bound}.
\end{remark}

\subsection{Outline of the proofs}

\paragraph{What a fixed annulus detects.}
The main difficulty in the necessity part of
Theorem~\ref{thm:selection-classification} is to recover the
geometry of the chosen sheets from \eqref{sel:fixed-band}.
Suppose that the selection jumps between two distinct holomorphic
roots at a regular point. Integrating the propagator against a
suitable test function of time gives a spatial multiplier whose
two smooth traces differ at that point. Subtracting one of the
smooth extensions and dividing by the difference of the extensions
recovers a localized indicator of one side of the interface.
A curved planar section would contradict the \(L^4\) multiplier
bound. Section~\ref{sec:flatness} proves this local form of the
ball multiplier obstruction~\cite{Fefferman} by stationary phase.
Semialgebraicity and homogeneity then put all genuine jumps in
finitely many real hyperplanes through the origin.

A pole creates a high frequency even when the spatial frequency
is fixed. If the pole has order \(\lambda>0\) in a projective
coordinate \(w\), the layer \(|w|\asymp\delta\) has effective
frequency \(M=\delta^{-\lambda}\). The focusing argument in
Section~\ref{sec:poles} gives a lower bound of order
\((\log M)^{1/4}\) for the norm in \eqref{sel:fixed-band}.
A chamber may approach the pole only along its boundary. In that
case we shrink the radial frequency disk with \(\delta\). The
corresponding expansion in the normal spatial variable compensates
for the loss in frequency volume.

\paragraph{Estimates on a single branch.}
The positive results in both settings use the same local reduction.
In a projective chart a branch has the form
\(\zeta_2g(\zeta_1/\zeta_2)\), with the analogous expression in real
variables. An affine \(g\) gives a translation for a real phase or
for the complex propagator. Near an exceptional direction a bounded
nonaffine branch, after subtraction of its constant and linear
terms, has a convergent Puiseux expansion
\[
 g(w)-A-Bw=cw^\alpha\bigl(1+O(w^{1/e})\bigr),
 \qquad c\ne0,\quad \alpha>0,\quad\alpha\ne1.
\]
For a real phase \(w\) is a positive one-sided coordinate.
On \(|w|\asymp\delta\), rescaling gives a family with second
derivative bounded away from zero and effective frequency
\(M=R\delta^\alpha\) (or \(N\delta^\alpha\) in real variables).
For \(M\ge1\) we sum the estimates for this family. For \(M<1\)
we sum the affine contribution once and bound the kernel of the
difference in \(L^1\) by \(O(M)\).

In Lemma~\ref{real:lem:smooth} we deduce the uniform estimate
for real phases from the theorem of Gao, Liu, Miao and
Xi~\cite{GLMX}. For complex-valued roots in real
time we separate the damping from the real phase. Where the damping
diverges, its exponential decay controls all derivatives needed for a
uniform kernel estimate. Where it stays bounded, one can undo it on
a fixed frequency annulus, so the focusing obstruction persists.
Sections~\ref{real:sec:prelim}--\ref{real:sec:polynomial} give the
real classification. For related real-time estimates under positivity
and cinematic curvature assumptions on smooth complex phases, see
Cardona~\cite[Sections 2.6 and 5]{Cardona}.

For complex time we prove the uniform \(L^4\) estimate in
Sections~\ref{sec:reverse}--\ref{sec:normalization}. A reverse
square function estimate bounds the sum of angular pieces by their
square function near the cone
\[
 \{(hw,hg(w),h):w,h\in\C,\ |h|\asymp1\}\subset\C^3.
\]
A propagation estimate then bounds the spacetime square function
by the spatial \(L^4\) norm of the initial data, up to a logarithmic
loss.

For the reverse estimate we adapt the two-scale \(L^4\) energy
induction of Guth, Wang and Zhang~\cite{GWZ} for the real cone.
For the complex parabola with a real radial parameter \(h\in[1/2,1]\),
Schippa proved a square function estimate in
\(\C^2\times\R\)~\cite[Theorem 1.3 and Section 4]{SchippaComplex}
and developed related methods for cones over quadratic
manifolds~\cite{Schippa}. Here \(h\) ranges over a complex annulus.

For the model phase \(a^2/h\), whose complex Hessian has rank one,
\(E_w=hw^2-2aw+b\) governs both rescaling and overlap.
At a cone point \((a,b,h)\), \(E_w=h(w-a/h)^2\). The double root dictates the
parabolic rescaling, with angular scale \(s\) and normal scale \(s^2\).
For a fixed frequency difference \((a,b,h)\), the contributing cap
centers are approximate roots of \(E_w\) and cluster in at most two
disks at the angular scale of the shell. This gives bounded overlap.
Both estimates hold uniformly for small holomorphic perturbations of
\(g(w)=w^2\).
Sections~\ref{sec:globalization} and~\ref{sec:bounded-range}
pass to bounded algebraic branches and the full range of exponents.

\paragraph{From branches to polynomials.}
In real time we choose a stable branch separately at each end of
the cut circle. In complex time the issue is to choose bounded
branches with flat cuts. Section~\ref{sec:algebra} first isolates
a bounded cluster of roots near each projective direction. A finite
arrangement of real hyperplanes then gives chambers small enough
to follow a single root in such a cluster. Conversely, a bounded
selection on a set of full measure gives a finite root in every
direction by compactness. Sections~\ref{sec:classification-completion}
and~\ref{sec:comparison} complete the complex classification and
compare the two polynomial classes.
\subsection{Differential interpretation and notation}

For the real propagator, put $D_t=i\partial_t$ and
$D_{x_j}=-i\partial_{x_j}$. If the Fourier transform of the initial
datum is smooth and compactly supported away from the exceptional
rays, the root identity gives
\[
 P(D_t,D_{x_1},D_{x_2})T^\phi_{\chi,N}f=0.
\]
With the Wirtinger derivatives
$\partial_{z_j}=\tfrac12(\partial_{x_j}-i\partial_{y_j})$ and
$\partial_t=\tfrac12(\partial_{\operatorname{Re}t}
-i\partial_{\operatorname{Im}t})$, set
\[
 \mathcal D_{z_j}=-2i\partial_{z_j},\qquad
 \mathcal D_t=2i\partial_t.
\]
Each exponential in \eqref{eq:propagator} has eigenvalues $\zeta_j$
and $\Phi(\zeta)$ for these operators. Thus the frequency-localized
propagator of a bounded admissible selection solves
\[
 P(\mathcal D_t,\mathcal D_{z_1},\mathcal D_{z_2})u=0.
\]
Boundedness relative to frequency justifies differentiation under the
integral for smooth initial data.

We write $dA$ for planar Lebesgue measure. Implicit constants may depend
on fixed supports, a finite number of symbol seminorms, and specified
parameters, but not on the frequency scale. Dyadic angular scales are
powers of $2$; the corresponding frequency parameters are conveniently
powers of $4$. Weighted boxes have nonnegative rapidly decreasing
weights of height comparable to one on the box.

\section{Real angular preliminaries and multiplier bounds}\label{real:sec:prelim}

\paragraph{Test functions.}
The data used in \eqref{real:eq:T} are dense in \(L^p(\R^2)\)
for \(1<p<\infty\). Start with smooth compactly supported Fourier
data and remove a strip of width \(\delta\) about each of finitely
many lines covering the exceptional rays and the origin. In the
normal coordinate the removed multiplier has the form
\(\rho(\cdot/\delta)\), where \(\rho\in C_c^\infty(\R)\) equals
one near zero. Its kernel has bounded \(L^1\) norm and \(L^p\) norm
\(O(\delta^{1-1/p})\). Young's inequality gives strong convergence
to zero on tensors with normal factor in \(L^1\cap L^p\), hence
on all of \(L^p\) by density and uniform boundedness. Iterating
over the lines proves the assertion.

\paragraph{Angular charts and one-sided expansions.}
After an orthogonal change of frequency coordinates, an arc compactly contained in an open semicircle is represented by
\[
 \xi=(rv,r),\qquad r>0,\quad v\in J,
\]
where \(J\subset\R\) is a bounded interval. The unit direction is \((v,1)/\sqrt{1+v^2}\); for a positively one-homogeneous real phase \(u\) the chart expression is \(u(rv,r)=r h(v)\), with \(h(v)=u(v,1)\). The phase in this chart is related to its circle value by multiplication by \(\sqrt{1+v^2}\), a strictly positive analytic factor. Consequently sign, boundedness, and divergence to \(+\infty\) are unchanged on such arcs. We use a finite cover by charts of this type.

On each regular arc the root \(z\) of \(P(T,v,1)\) and its conjugate
are algebraic over \(\C(v)\), since \(\overline z\) solves the
coefficientwise conjugate equation. Thus the real part and the
damping, \((z+\overline z)/2\) and \((\overline z-z)/(2i)\), are
algebraic as well. Clearing denominators and multiplying by conjugate
polynomials gives real polynomial relations. The same argument over
\(\C(\xi_1,\xi_2)\), followed by taking the product over the finitely
many sheets, gives a relation in the full frequency variables. For a
degree-one phase \(u\), substituting \((r u(\xi),r\xi)\) shows that
each homogeneous component vanishes separately. We may therefore
retain any nonzero component.

Let \(v=v_0+\sigma h\) with \(h>0\) and \(\sigma\in\{-1,1\}\).
By the convergent Newton--Puiseux theorem, a nonzero real analytic
algebraic function on this side has the form
\[
 h^{j/e}H(h^{1/e}),\qquad j\in\mathbb Z,\quad e\in\mathbb N,\quad
 H\text{ analytic near }0,\quad H(0)\ne0.
\]
We take \(h^{1/e}\) to be the positive real root~\cite[Chapter 2]{Wall}.
Each one-sided limit
exists in the extended real line. A divergent nonnegative function
tends to \(+\infty\) at a power rate. The chain rule gives polynomial
bounds in \(h^{-1}\) for each derivative as \(h\downarrow0\).
Semialgebraic monotonicity gives a finite partition of each chart
interval into intervals of monotonicity. We also use the
Tarski--Seidenberg theorem, which says that projections of
semialgebraic sets are semialgebraic~\cite{BCR}. These facts apply to
complex selections by treating their real and imaginary coordinates
separately.

\begin{lemma}[Cutting angular intervals]\label{real:lem:cut}
Let \(1<p<\infty\). The Fourier multiplier by the indicator of any sector that is the intersection of finitely many half-planes through the origin is bounded on \(L^p(\R^2)\). If \(F\) has bounded variation on a bounded interval \(J\), then multiplication in frequency by
\[
 \ind_{\{r>0,\ v\in J\}}F(v),\qquad v=\xi_1/\xi_2,\quad r=\xi_2,
\]
has operator norm at most \(C_p(\|F\|_\infty+\Var_J F)\), where
\(\Var_J F\) denotes total variation and \(C_p\) is independent of \(J\).
\end{lemma}

\begin{proof}
The indicator of a half-plane is, after rotation, the one-dimensional positive-frequency projection acting in the first spatial variable. Its \(L^p\) bound follows from the classical \(L^p\) boundedness of the Hilbert transform and Fubini. Products of these commuting operators give the sector assertion. Extend \(F\) by zero outside \(J\); the distributional derivative of the extension is a finite complex measure \(\mu\) on \(\R\) of total variation at most \(\Var_J F+2\|F\|_\infty\). Almost everywhere the extension equals \(\int\ind_{\{v>s\}}\,d\mu(s)\). On \(r>0\), the condition \(v>s\) is the half-plane \(\xi_1>s\xi_2\). Integrating the uniform \(L^p\) norm bound of the intersection with \(\{\xi_2>0\}\) against \(|\mu|\) proves the assertion. The integral identity can first be tested against Schwartz functions by Fubini, and then extends to \(L^p\).
\end{proof}

\begin{lemma}[Uniform forward damping on an angular chart]\label{real:lem:damping}
Let \(h:J\to[0,\infty)\) be measurable and monotone on each member of a finite partition of a bounded interval \(J\). Let \(\rho\in C_c^\infty((0,\infty))\) be a smooth normalized radial cutoff in the coordinate \(\xi_2/N\). For \(t\in I\) and \(N\ge2\), the symbol
\begin{equation}\label{real:eq:damper}
 \ind_{\{r>0,\ v\in J\}}\rho(r/N)e^{-tr h(v)}
\end{equation}
has a uniform \(L^p\) multiplier bound, \(1<p<\infty\). If \(h\) is bounded, the same assertion with \(e^{+tr h(v)}\) holds for each fixed \(N\), uniformly in \(t\in I\).
\end{lemma}

\begin{proof}
Put \(u=r/N\). Choose \(R>0\) large enough that \(\supp\rho\subset(0,R)\), and fix \(\zeta\in C_c^\infty((0,R))\) with \(\zeta=1\) on \(\supp\rho\). For \(y\ge0\) and \(k\in\mathbb Z\), set
\[
 c_k(y)=\frac{1}{R}\int_0^R \rho(u)e^{-uy}e^{-2\pi iku/R}\,du.
\]
For any integer \(L\ge0\), integration by parts \(L\) times in \(u\), both for \(c_k\) and for \(c_k'\), shows
\[
 |c_k(y)|+|c_k'(y)|
 \le C_L(1+|k|)^{-L}(1+y)^L e^{-c y}
 \qquad(y\ge0)
\]
for some \(c>0\), since the supports of \(\rho\) and its derivatives stay away from zero. For \(k=0\) use the integral directly. Thus \(\sup |c_k|+\int_0^\infty |c_k'|\le C'_L(1+|k|)^{-L}\). If \(h\) has \(M\) intervals of monotonicity, composition with \(v\mapsto tNh(v)\) bounds the variation of \(c_k(tNh(v))\) on each by this integral. The jumps between the intervals add at most \(2(M-1)\sup|c_k|\). Lemma~\ref{real:lem:cut} bounds the angular multiplier for each coefficient. The Fourier expansion in \(u\) represents \eqref{real:eq:damper} as the sum of these angular multipliers composed with
\(\zeta(r/N)e^{2\pi ikr/(RN)}\). The latter is the composition of a uniformly bounded smooth one-dimensional multiplier and a translation. Taking \(L=2\) proves absolute convergence in operator norm, uniformly in \(t,N\). Fourier series convergence also gives the original symbol almost everywhere. For the inverse direction apply the same argument with \(e^{uy}\) in the definition of \(c_k\); only \(0\le y\le 2N\sup h\) is needed, on which the same integration-by-parts bounds hold with constants depending on \(N,\sup h\). This proves the inverse assertion.
\end{proof}

\begin{lemma}[A diverging damper suppresses a pole]\label{real:lem:pole_damp}
Assume a chart ends at \(v_0\) on one side. Suppose its real phase and damping are \(r\alpha(v)\) and \(r\beta(v)\), respectively, where \(\alpha,\beta\) are real analytic algebraic functions on a one-sided interval and \(\beta(v)\to+\infty\) at the endpoint. On a sufficiently small fixed angular subinterval adjacent to that endpoint, the operators \eqref{real:eq:T} restricted to the subinterval are uniformly bounded on spatial \(L^p\) for \(1<p<\infty\), \(t\in I\), \(N\ge2\).
\end{lemma}

\begin{proof}
Write \(h=|v-v_0|\). After decreasing the interval, a Puiseux expansion gives constants \(\gamma>0\), \(c_0>0\) such that \(\beta(v)\ge c_0 h^{-\gamma}\); all derivatives of \(\alpha,\beta\) of each fixed finite order are bounded by a constant times some power of \(h^{-1}\). Use the normalized frequency \(\eta=\xi/N=(u v,u)\) on the support of the annular cutoff. Since \(v\) is bounded and \(1/2<|\eta|<2\), \(u\) has a positive lower bound there. Multiply \(\chi(\eta)e^{-tNu(\beta(v)+i\alpha(v))}\) by a smooth angular cutoff equal to one on the desired subinterval and vanishing before the far end of the analytic interval. Extend this smooth-side expression by zero across \(v=v_0\). In the chart any normalized frequency derivative of order at most \(j\) on the side is bounded by
\[
 C_j(1+N)^{j}(1+h^{-1})^{K_j}e^{-c_1 N h^{-\gamma}}
\]
for some \(K_j\ge0,\ c_1>0\), independent of \(t,N\). The exponential bounds each such expression uniformly and makes it tend to zero as \(h\downarrow0\). Indeed a polynomial in \(N,h^{-1}\) is bounded by a polynomial in \(Nh^{-\gamma}\) on this fixed interval, and each power of that quantity times its negative exponential is bounded and tends to zero. Thus the zero extension has uniformly bounded derivatives of every fixed order and fixed compact support. Its inverse Fourier transform has uniformly bounded \(L^1\) norm: using \((1-\Delta_\eta)^2\) under Fourier inversion gives a pointwise majorant \(C(1+|x|^2)^{-2}\), which is integrable in dimension two. Dilation preserves the \(L^1\) norm of the kernel. Finally, restriction to the exact angular subinterval is a sector projection covered by Lemma~\ref{real:lem:cut}. This proves the bound.
\end{proof}

\section{Proof of the real selection classification}\label{real:sec:selected}

\subsection{The smooth planar estimate}

For a scalar symbol \(a\), write \(a(D)f=\mathcal F^{-1}(a\widehat f)\).
We use \(e^{-it\Psi(D)}\) for the Fourier multiplier with symbol
\(e^{-it\Psi}\) on the frequency support under consideration.

\begin{lemma}[Uniform estimate on a curved planar patch]\label{real:lem:smooth}
Let \(\Psi(\eta)=\eta_2 Q(\eta_1/\eta_2)\) for \(\eta_2>0\),
with \(Q\) smooth and real-valued on an open interval.
Suppose the support of \(b_0\in C_c^\infty(\R^2)\) lies where
\(\eta_2\in[c,C]\subset(0,\infty)\) and \(u=\eta_1/\eta_2\)
lies in a fixed compact subinterval. Assume \(|Q''|\ge c_0>0\)
on a neighborhood of the angular support. Then, for \(M\ge1\),
\(2\le p<\infty\), and \(\eps>0\),
\begin{equation}\label{real:eq:smooth}
 \|e^{-it\Psi(D)} b_0(D/M)F\|_{L^p(I\times\R^2)}
 \le C_{p,\eps} M^{\sigma_\R(p)+\eps}\|F\|_{L^p(\R^2)} .
\end{equation}
The constant is uniform for common supports, neighborhoods,
curvature lower bounds and bounds on the derivatives of \(Q,b_0\)
of sufficiently many orders.
\end{lemma}

\begin{proof}
Let \(\varphi(x,t,\eta)=x\cdot\eta-t\Psi(\eta)\). Its mixed
derivative matrix in \(x,\eta\) is the identity. The surface
\(\nabla_{x,t}\varphi=(\eta,-\Psi(\eta))\) has unit normal
\((\nabla\Psi,1)/(1+|\nabla\Psi|^2)^{1/2}\). Its normal
Hessian is \(-(1+|\nabla\Psi|^2)^{-1/2}D_\eta^2\Psi\), where
\[
 D_\eta^2\Psi
  =\frac{Q''(u)}{\eta_2}
     \begin{pmatrix}1&-u\\-u&u^2\end{pmatrix}.
\]
It has rank one, with its nonzero eigenvalue bounded away from
zero on the normalized frequency support. These are the mixed-rank
and cinematic curvature hypotheses in dimension \(2+1\).

For the quantitative version, use a finite cover by small frequency
patches and rotate and dilate each frequency center to \((0,1)\).
In these coordinates let \(v_*=\nabla\Psi(\eta_*)\) and let
\(\lambda_*\) be the signed nonzero eigenvalue of
\(-D^2_\eta\Psi(\eta_*)\). The changes
\[
 x'=x-tv_*,\qquad t'=\lambda_* t,\qquad
 \Psi_*(\eta)=\frac{\Psi(\eta)-v_*\cdot\eta}{\lambda_*}
\]
give the phase \(x'\cdot\eta-t'\Psi_*(\eta)\).
At the center the normal is vertical and the nonzero normal
eigenvalue is \(1\). The lower bound on \(|\lambda_*|\) and the
common derivative bounds give uniform neighborhoods on which this
eigenvalue lies in \([1/2,2]\). All changes of variables have bounded
Jacobians and inverses. After a fixed subdivision of the bounded
spacetime support into small patches, these are the uniform phase
and amplitude conditions of~\cite[Section 2.2]{GLMX}.

Write \(T_M F=e^{-it\Psi(D)} b_0(D/M)F\). To apply the scaled
\(L^4\) estimate, take \(\omega\in C_c^\infty(\R^2\times\R)\) equal
to one on a reference unit spatial square \(B\) and the time
interval \(I\). Set \(F_M(Y)=F(Y/M)\). Homogeneity gives
\[
 (\omega T_MF)(X/M,S/M)
  =\frac1{(2\pi)^2}
    \int e^{iM\varphi(X/M,S/M,\eta)}
       \omega(X/M,S/M)b_0(\eta)\widehat F_M(\eta)\,d\eta .
\]
The right-hand side has \(L^4(dX\,dS)\) norm at most
\(C_\eps M^{1/4+\eps}\|F_M\|_4\) by the scaled form of
the theorem of Gao, Liu, Miao and Xi~\cite[Theorem 1.4 and
equations (1.13)--(1.15)]{GLMX}. The input norm acquires the factor
\(M^{2/4}\), and returning to \((x,t)\) gives the factor
\(M^{-3/4}\). Thus
\begin{equation}\label{real:eq:local-smooth}
 \|\ind_B T_MF\|_{L^4(I\times\R^2)}
 \le C_\eps M^\eps\|F\|_4 .
\end{equation}
Translation invariance gives this estimate on all translates of \(B\).

To sum over a lattice tiling by such squares, let
\(R_*=4\sup_{\supp b_0}|\nabla_\eta\Psi|+2\), or take a common larger
value for the family, and let \(B^*=\{y:\operatorname{dist}(y,B)\le
R_*\}\). The kernel of \(T_M\) at time \(t\) is
\[
 K_{M,t}(x)=\frac{M^2}{(2\pi)^2}
     \int e^{iM(x\cdot\eta-t\Psi(\eta))}b_0(\eta)\,d\eta .
\]
For \(|x|\ge R_*\) one has
\(|x-t\nabla_\eta\Psi|\ge |x|/2\).
Integration by parts \(J\) times gives
\(|K_{M,t}(x)|\le C_J M^{2-J}|x|^{-J}\) there.
The kernel \(C_J M^{2-J}|x|^{-J}\ind_{\{|x|\ge R_*\}}\) has
\(L^1\) norm \(O(M^{2-J})\) for \(J>2\). For \(x\in B\) its
convolution with \(|F|\) dominates \(|T_M(\ind_{(B^*)^c}F)(t,x)|\).
Taking the norm over the whole tiling and using Young's inequality
bounds this term. For the near term, \eqref{real:eq:local-smooth} gives
\[
 \sum_B \|\ind_B T_M(\ind_{B^*}F)\|_{L^4(I\times\R^2)}^4
 \le C_\eps M^{4\eps}\sum_B\|\ind_{B^*}F\|_4^4
 \le C'_\eps M^{4\eps}\|F\|_4^4 .
\]
The last step uses bounded overlap of the \(B^*\). This proves
the global \(L^4\) estimate.

Plancherel gives the uniform \(L^2\) bound. For the fixed-time
\(L^\infty\) bound use \(O(M^{1/2})\) angular pieces of width
\(\ell=M^{-1/2}\). At the center \(u_*\) of a piece, subtract the
affine tangent to \(Q\), which translates its kernel. In the full
frequency variable \(\zeta\), use the linear coordinates
\[
 s=\zeta_2/M,\qquad w=(\zeta_1-u_*\zeta_2)/(M\ell),\qquad v=w/s .
\]
The residual phase at time \(t\) has the factor
\[
 tMs\bigl[Q(u_*+\ell v)-Q(u_*)-\ell vQ'(u_*)\bigr]
 =tMs\ell^2 v^2\int_0^1(1-\theta)Q''(u_*+\theta\ell v)\,d\theta .
\]
On each rescaled support, \(s\in[c,C]\), \(v\) is bounded and
\(M\ell^2=1\). The rescaled symbol has fixed compact support and
uniform derivative bounds. For any such symbol \(m\),
\[
 |\check m(x)|\le C(1+|x|^2)^{-2}
                 \|(1-\Delta)^2m\|_1 .
\]
The inverse linear change preserves the \(L^1\) norm of the kernel.
Thus each piece has an \(L^1\) kernel bound independent of \(M,t\),
and \(\|T_M\|_{L^\infty_x\to L^\infty_{t,x}}\lesssim M^{1/2}\).
Interpolating \(L^2\) with \(L^4\) gives exponent
\((2-4/p)\eps\) for \(2\le p\le4\). Interpolating \(L^4\) with
\(L^\infty\) gives \((1-4/p)/2+4\eps/p\) for \(4\le p<\infty\).
Both bounds imply \eqref{real:eq:smooth}.
\end{proof}

\subsection{Bounded real algebraic phases}\label{real:sec:bounded}

\begin{lemma}[Bounded real phases]\label{real:lem:bounded}
Let \(\psi\) be a real, positively one-homogeneous semialgebraic
root of a nonzero real homogeneous polynomial, defined on the cone
over an open subset of \(\Sone\) of finite complement. If its angular
root is bounded, then \(\LS(\psi)\) holds.
\end{lemma}

\begin{proof}
Use the angular charts of Section~\ref{real:sec:prelim} and
write \(\psi(rv,r)=r g(v)\) on a chart. Add the zeros of \(g''\)
on every nonaffine analytic component to the finite exceptional
set. There are finitely many such zeros because \(g''\) is
semialgebraic, and analyticity makes its zeros isolated on a
nonaffine component. We may split the angular support of each
smooth annular cutoff into finitely many smooth patches near and
away from this set, treating the two sides of each exceptional
point separately. Away from the exceptional points, affine pieces
give translations and nonaffine pieces are covered by
Lemma~\ref{real:lem:smooth}.

At an exceptional point \(v=a\) and a side \(h=\sigma(v-a)>0\),
boundedness gives only nonnegative Puiseux exponents. Remove the
constant and linear terms, writing their sum as an affine
function \(l(v)\), whose coefficients can depend on the side.
If the residual is nonzero, then
\[
 g(a+\sigma h)-l(a+\sigma h)
    =h^\kappa H(h^{1/e}),\qquad
 H(0)\ne0,\quad\kappa>0,\quad\kappa\ne1 .
\]
At an isolated zero of \(g''\) inside an analytic component this
is the Taylor expansion with \(e=1\).
Take a smooth normalized cutoff \(b_a\) supported in the chart
\(r>0\) near \(v=a\), with \(|v-a|<d_0\) for a sufficiently small
\(d_0>0\). The estimate for the subtracted affine term follows from
the multiplier
\[
 e^{-itL(D)}\Pi_{a,\sigma}\,b_a(D/N),\qquad
 L(\xi)=\xi_2 l(\xi_1/\xi_2),\qquad
 \widehat{\Pi_{a,\sigma}f}(\xi)
  =\ind_{\{\sigma(\xi_1-a\xi_2)>0\}}\widehat f(\xi).
\]
Here \(L\) is linear, and \(\Pi_{a,\sigma}\) is bounded by
Lemma~\ref{real:lem:cut}. If the residual is zero this proves the
whole estimate on the side.

For the residual, fix a smooth nonincreasing \(\vartheta\) on
\([0,\infty)\), equal to one on \([0,1]\) and vanishing on
\([2,\infty)\). Take
\(\rho(u)=\vartheta(u)-\vartheta(2u)\) for \(u>0\), extended by
zero for \(u\le0\). Then \(\rho\) is nonnegative and supported
in \([1/2,2]\), and
\[
 \sum_{d=d_0 2^{-j},\ j\ge0}\rho(h/d)=\vartheta(h/d_0)=1
 \qquad (0<h\le d_0).
\]
On one such layer use the linear change \(\eta=A_d\xi\) given by
\[
 \eta_2=d^\kappa\xi_2,\qquad
 \eta_1=\sigma d^{\kappa-1}(\xi_1-a\xi_2),\qquad M=Nd^\kappa.
\]
It gives \(u=\eta_1/\eta_2=h/d\) and the exact phase identity
\[
 \psi(\xi)-L(\xi)=\Psi_d(\eta),\qquad
 \Psi_d(\eta)=\eta_2 Q_d(u),\qquad Q_d(u)=u^\kappa H((du)^{1/e}).
\]
On a fixed neighborhood of \([1/2,2]\), \(Q_d\) converges in
every fixed \(C^k\) norm to \(H(0)u^\kappa\). Its limiting
second derivative is \(H(0)\kappa(\kappa-1)u^{\kappa-2}\), which
gives a uniform curvature lower bound when \(d_0\) is small.
In the variable \(z=\eta/M\) the cutoff is
\[
 b_d(z)=b_a(a z_2+\sigma d z_1,z_2)\,\rho(z_1/z_2).
\]
It is supported in a fixed compact set with \(z_2\) bounded
away from zero, and its derivatives of all fixed orders are
uniform in \(d\).

Removing the spatial translation from \(L\) and writing \(x=A_d^T X\)
gives the difference operator on this layer as
\[
  \bigl(e^{-it\Psi_d(D)}-\mathrm{Id}\bigr)b_d(D/M)F_d(X),
  \qquad F_d(X)=f(A_d^TX).
\]
Indeed \(\widehat F_d(\eta)=|\det A_d|^{-1}\widehat f(A_d^{-1}\eta)\).
Both input and output spatial \(L^p\) norms gain the same
factor \(|\det A_d|^{1/p}\) in the \(x\) variables.
For \(M\ge1\), Lemma~\ref{real:lem:smooth} and the smooth cutoff
bound give \(C M^{\sigma_\R(p)+\eps}\) for the norm of this
difference. For \(M<1\) the normalized symbol is
\[
 (e^{-itM\Psi_d(z)}-1)b_d(z)
 =-itM\Psi_d(z)b_d(z)\int_0^1 e^{-i\theta tM\Psi_d(z)}\,d\theta .
\]
It has \(C^4\) norm \(O(M)\) on fixed compact support, uniformly
in \(t\in I\). The inverse Fourier transform has \(L^1\) norm
\(O(M)\) by the kernel bound in Lemma~\ref{real:lem:smooth}.
This gives the low-frequency difference bound.

With \(\nu=\sigma_\R(p)+\eps>0\) the two geometric sums are
\[
 \sum_{Nd^\kappa\ge1}(Nd^\kappa)^\nu
   \le \frac{(Nd_0^\kappa)^\nu}{1-2^{-\kappa\nu}},
 \qquad
 \sum_{Nd^\kappa<1}Nd^\kappa\le \frac1{1-2^{-\kappa}} .
\]
They give \(C N^\nu\) for the sum of the differences. For Schwartz
data the layer sum agrees with the difference multiplier by
dominated convergence in the Fourier integral. Adding the affine
term once on each side and summing the finitely many patches proves
\eqref{real:eq:LS}.
\end{proof}

\subsection{Proof of Theorem~\ref{real:thm:phi}}

\begin{proof}[Sufficiency]
Assume (1) and (2). By the one-sided expansions of
Section~\ref{real:sec:prelim}, there are only finitely many sides
on which \(|a|\to\infty\). On each, (2) forces \(b\to+\infty\).
Choose disjoint intervals on these sides, small enough for
Lemma~\ref{real:lem:pole_damp} to give uniform spatial \(L^p\)
bounds. These also give the required spacetime bounds since \(|I|=1\).

On the remaining directions the real part is bounded, since all
one-sided divergences lie in the intervals just removed. Let
\(\widetilde a\) agree with \(a\) on these remaining directions and
use the zero value on the omitted intervals. Its degree-one
extension \(\psi(\xi)=|\xi|\widetilde a(\xi/|\xi|)\) is real and
semialgebraic. By Section~\ref{real:sec:prelim}, the degree-one
extension of \(a\) satisfies a nonzero real homogeneous polynomial
relation \(Q(s,\xi)=0\) with time frequency \(s\). Then
\(sQ(s,\xi)\) vanishes at \(s=\psi(\xi)\), including where
\(\psi=0\). Lemma~\ref{real:lem:bounded} gives \(\LS(\psi)\).

Cover the remaining directions by finitely many disjoint angular
intervals, up to endpoints, each compactly contained in an open
semicircle. In a chart the damping is \(r\beta(v)\), where
\(\beta\ge0\) is piecewise monotone by semialgebraicity.
Choose \(\rho\in C_c^\infty((0,\infty))\) with \(\rho(r/N)=1\)
on the part of \(\supp\chi(\cdot/N)\) in this interval. This is
possible since \(r/N\) stays in a fixed compact subset of
\((0,\infty)\). Apply the sector multiplier \eqref{real:eq:damper}
with \(h=\beta\) to \(T^\psi_{\chi,N}f(t,\cdot)\).
Lemma~\ref{real:lem:damping} bounds it uniformly in \(t,N\).
Integration in \(t\) and summation over the intervals give
\eqref{real:eq:LS}.
\end{proof}

\begin{proof}[Necessity]
If \(b<0\) at a regular direction, by continuity there is an open subarc where \(b\leq-c\) for some \(c>0\). Choose a smooth annular cutoff equal to one on a compact annular patch in this subarc. For each \(N\), choose nonzero smooth Fourier data supported in the dilate of the patch by \(N\). On its support the damping in the exponential of \eqref{real:eq:T} is negative and has magnitude at least \(cN/2\). For every \(t\in I\), Plancherel gives
\[
 \|T^\phi_{\chi,N}f(t,\cdot)\|_2\ge e^{cN/2}\|f\|_2.
\]
Integrating over \(I\) contradicts \eqref{real:eq:LS} at \(p=2\) as \(N\to\infty\). This proves (1).

Now assume (1) but not (2). There is a sequence of regular directions with bounded \(b\) and \(|a|\to\infty\). Passing to a subsequence, these directions approach an endpoint from one of the finitely many analytic sides. The one-sided expansions show that the real part has a pole on that side and that the damping has a finite limit there. Work in an angular chart \(\xi=(rv,r)\) with this endpoint \(v=v_0\), and write the degree-one extensions of the real part and damping as \(r\alpha(v)\) and \(r\beta(v)\). By decreasing the chart interval on the side \(v=v_0+\sigma h\), \(0<h<h_0\), we may suppose that \(\beta\) is bounded. There exist \(\lambda>0\), a positive integer \(e\), and a real analytic \(H\) near zero with \(H(0)\ne0\) such that
\begin{equation}\label{real:eq:pole}
 \alpha(v_0+\sigma h)=h^{-\lambda}H(h^{1/e}),\qquad 0<h<h_0 .
\end{equation}

Fix \(N_0=2\). Choose a smooth annular cutoff \(\chi\) with \(\chi(\xi/N_0)=1\) on a small rectangle in \((r,v)\) coordinates about some \((r_*,v_0)\), \(r_*>0\), with \(N_0/2<r_*\sqrt{1+v_0^2}<2N_0\). On the side we may undo the damping by a uniformly bounded spatial \(L^p\) multiplier for each \(t\), by the inverse assertion of Lemma~\ref{real:lem:damping}. Use a sector cutoff to the chosen side and a radial cutoff equal to one on the rectangle's radial interval. If \eqref{real:eq:LS} held, it would follow that
\begin{equation}\label{real:eq:pole_est}
 \|e^{-it r\alpha(v)(D)}f\|_{L^p(I\times\R^2)}
       \le C_p\|f\|_p
\end{equation}
for all data Fourier supported in that rectangle on the chosen side. Here \(e^{-it r\alpha(v)(D)}\) denotes the multiplier of symbol \(e^{-it r\alpha(v)}\) in the coordinates \(\xi=(rv,r)\); the symbol outside the rectangle is irrelevant for these data. The constant \(N_0^{\sigma_{\R}(p)+\varepsilon}\) is fixed.

We give a direct contradiction for every \(p>4\), which suffices for a statement about the full range of exponents. Let \(0<\delta<h_0/2\) and define the invertible linear map
\[
 A_\delta(\eta)=\big(v_0\eta_2+\sigma\delta\eta_1,\eta_2\big),
 \qquad \eta=(\eta_1,\eta_2)\in\R^2 .
\]
For \(\eta=(ru,r)\) with \(1<u<2\) and \(r\) in a sufficiently small fixed open interval \(J_r\) about \(r_*\), \(A_\delta\eta\) lies in the rectangle when \(\delta\) is small. Set
\[
 M=\delta^{-\lambda},\qquad
 Q_\delta(u)=u^{-\lambda}H((\delta u)^{1/e}),\qquad
 \Psi_\delta(ru,r)=r Q_\delta(u).
\]
Then \(r\alpha(v_0+\sigma\delta u)=M\Psi_\delta(ru,r)\). The functions \(Q_\delta\) converge in \(C^2([1,2])\) to \(H(0)u^{-\lambda}\): every positive-order derivative on this compact interval of \(H((\delta u)^{1/e})-H(0)\) is \(O(\delta^{1/e})\), and the same bound holds for the functions themselves. In particular \(|Q_\delta''|\ge c_2>0\) for all sufficiently small \(\delta\), since the limiting second derivative is \(H(0)\lambda(\lambda+1)u^{-\lambda-2}\). Changing frequency by \(A_\delta\) gives the same bound \eqref{real:eq:pole_est} for the multiplier \(e^{-itM\Psi_\delta(\eta)}\) on the fixed region \(\eta=(ru,r)\), \(r\in J_r\), \(1<u<2\). In fact, if \(f(x)=F(A_\delta^{\mathsf T}x)\) with \({}^{\mathsf T}\) denoting transpose, the spatial norms on both sides are multiplied by \(|\det A_\delta|^{-1/p}\), which cancels.

Take \(t_*=3/2\), and choose a nonzero, nonnegative \(\vartheta\in C_c^\infty(\R^2)\) supported in that fixed region. Set
\[
 \widehat F_\delta(\eta)=e^{it_*M\Psi_\delta(\eta)}\vartheta(\eta).
\]
By Plancherel \(\|F_\delta\|_2\) is bounded independently of \(\delta\). Fourier inversion writes \(F_\delta(x)\) as an integral in \(r,u\) with phase
\(r[x_1u+x_2+t_*M Q_\delta(u)]\) and amplitude \(r\vartheta(ru,r)/(2\pi)^2\), because the Jacobian in \(\eta=(ru,r)\) is \(r\). The second derivative in \(u\) has magnitude at least \(c_3 M\) uniformly in \(x,r\) on the support. The one-dimensional second derivative form of van der Corput's estimate~\cite[Chapter VIII]{Stein} bounds the integral in \(u\) by \(C M^{-1/2}\) times the sum of the amplitude supremum and the \(L^1\) norm of its first derivative, uniformly in \(r\); these amplitude norms are bounded since the support and amplitude are fixed. Integration in \(r\) gives \(\|F_\delta\|_\infty\le C M^{-1/2}\). Hence
\[
 \|F_\delta\|_p
 \le \|F_\delta\|_2^{2/p}\|F_\delta\|_\infty^{1-2/p}
 \le C M^{-1/2+1/p}.
\]
For \(|t-t_*|\le c_4/M\) and \(|x|\le c_4\), the phase
\(x\cdot\eta-(t-t_*)M\Psi_\delta(\eta)\) is uniformly small on
\(\supp\vartheta\) if \(c_4>0\) is small. Since \(\vartheta\ge0\),
the evolved function is bounded below in modulus by a positive
constant there. Its spacetime \(L^p\) norm is at least
\(c_5M^{-1/p}\), so the norm ratio grows at least as
\(M^{1/2-2/p}\), contradicting \eqref{real:eq:pole_est} for \(p>4\).

At \(p=4\) we use stationary phase on a larger range of time
offsets. Choose the preceding cutoff in the product form
\(\vartheta(ru,r)=\theta(u)\rho_0(r)\), where \(\theta,\rho_0\)
are smooth, compactly supported and nonnegative, \(\rho_0\not\equiv0\),
and \(\theta=1\) near a closed interval \(J_0\subset(1,2)\) of
positive length. The input bound gives \(\|F_\delta\|_4^4\le C M^{-1}\).
Let \(s=t-t_*>0\). Evaluate the evolved function at
\[
 x_1=Ms Q_\delta'(u_0),\qquad
 x_2=Ms\{Q_\delta(u_0)-u_0Q_\delta'(u_0)\}+z,
 \qquad u_0\in J_0,\quad |z|\le z_0 .
\]
The exponential in the inverse Fourier integral is the product of \(e^{irz}\) and
\[
 \exp\!\big(iMrs[Q_\delta(u_0)+Q_\delta'(u_0)(u-u_0)-Q_\delta(u)]\big).
\]
Its angular phase has its only stationary point at \(u_0\), with critical value zero and second derivative \(-Q_\delta''(u_0)\). The uniqueness follows from the strict monotonicity of \(Q_\delta'\) on \([1,2]\). All fixed derivatives of \(Q_\delta\) are bounded uniformly there, by \eqref{real:eq:pole} and the chain rule, and \(|Q_\delta''|\ge c_2\). The one-dimensional stationary phase formula~\cite[Chapter VIII]{Stein} thus gives the value of the integral as
\[
 c_6 \frac{e^{-i\pi\,\operatorname{sgn}(Q_\delta''(u_0))/4}}
               {(Ms)^{1/2}|Q_\delta''(u_0)|^{1/2}}
           \int_{J_r} e^{irz} r^{1/2}\rho_0(r)\,dr
      +O((Ms)^{-3/2}),
\]
with \(c_6>0\) depending only on the Fourier normalization; \(\operatorname{sgn}\) is the sign of a nonzero real number. For uniformity of the remainder, the stationary point stays in a fixed compact interval inside the region where \(\theta=1\); there the phase has a smooth quadratic coordinate with derivatives controlled by the uniform curvature and derivative bounds. On the rest of the compact support its first derivative is bounded away from zero after exclusion of a fixed neighborhood of the stationary point. The usual stationary phase expansion in the former region and integration by parts in the latter give the uniform remainder. Also \(r\) stays in a fixed compact subset of \((0,\infty)\), so the remainder can be integrated in \(r\) with the displayed order. By taking \(z_0>0\) small, the real part of the radial integral is bounded below by \(\frac12\int r^{1/2}\rho_0(r)\,dr>0\). For \(C_0/M\le s\le1/4\) and a sufficiently large fixed \(C_0\), the remainder is less than half the main term in magnitude. In this region the evolved function has absolute value at least \(c_7(Ms)^{-1/2}\).

For fixed \(s>0\) the displayed map \((u_0,z)\mapsto(x_1,x_2)\) is injective because \(x_1\) is strictly monotone in \(u_0\) and \(x_2\) is then a translation in \(z\). Its absolute Jacobian is \(Ms|Q_\delta''(u_0)|\). The fourth power of the spacetime norm is consequently at least
\[
 c_8 \int_{C_0/M}^{1/4} (Ms)^{-2}(Ms)\,ds
     =c_8 M^{-1}\log\!\big(M/(4C_0)\big),
\]
where the factor from the fixed \((u_0,z)\)-rectangle was absorbed into \(c_8>0\). Division by \(\|F_\delta\|_4^4\) proves divergence. Therefore the critical estimate also fails at the fixed original frequency \(N_0\). We have proved (2) and completed the selection theorem.
\end{proof}

\section{Proof of the real polynomial classification}\label{real:sec:polynomial}

We first record the geometric facts needed to pass from a statement about a single selection to an existence theorem.

\begin{lemma}[Finite roots and oriented endpoints]\label{real:lem:fibers}
Assume \(m\ge1\).
\begin{enumerate}
 \item For \(x\in U_P\), the fiber of \(\mathcal G_P\) over \(x\) consists exactly of the finite stable roots over the direction \(x\), in \((a,b)\) coordinates. A stable root is one with \(b\ge0\).
 \item Let \(x\in X_P\setminus U_P\) be an oriented endpoint. On a sufficiently short open arc on its side, the stable incidence set is a union of finitely many graphs of semialgebraic functions, each real analytic in real and imaginary coordinates. Each graph has a unique extended limit in \(\overline{\R}\times\overline{\R}_+\) at \(x\). The fiber of \(\mathcal G_P\) at \(x\) consists exactly of those limits other than points with \(a=\pm\infty\) and \(b<+\infty\).
\end{enumerate}
\end{lemma}

\begin{proof}
For (1), a neighborhood of \(x\) has \(|p_m|\) bounded below by a positive constant. For the monic polynomial \(P/p_m\), the elementary root bound is
\[
 |z|\leq 1+\max_{j<m}|p_j/p_m|.
\]
Indeed, with \(M_0=\max_{j<m}|p_j/p_m|\), a root of modulus \(R>1+M_0\) would satisfy \(R^m\le M_0\sum_{j=0}^{m-1}R^j<R^m\). The bound makes both coordinates uniformly finite on the neighborhood. Thus every point of the closure above \(x\) is finite, and continuity of \(P(a-ib,\omega)\) and \(b\ge0\) imply it is a stable root there. Conversely each such root is already in \(\mathcal Z_P^-\).

For (2), over each interior direction on the side, \(p_m\ne0\) and there are at most \(m\) distinct complex roots. A real semialgebraic coordinate on the open arc identifies this incidence with a semialgebraic set over an interval; this follows by taking real and imaginary parts of \(P=0\) and retaining \(b\ge0\). Semialgebraic cell decomposition over the base interval gives, after discarding finitely many parameter values, finitely many semialgebraic graphs: a fiber contains no interval, so every cell over an open base interval is a graph. Refine the decomposition so that both coordinates of each graph are analytic on its open base intervals, by the one-variable algebraic facts above. Choosing the interval sufficiently close to the endpoint removes all of the finitely many intervening parameter values. Each graph has unique one-sided extended limits in both coordinates, either by monotonicity or by its Puiseux expansion. Any convergent sequence in the compactified incidence above this side eventually uses, along a subsequence, a fixed one of these finitely many graphs. Conversely, the extended limit of every such graph belongs to the closure. A neighborhood of \(x\) in \(X_P\) includes only this side, so a limit from the other side of the same original direction is not relevant. Removing \(\mathcal B\) now gives exactly the stated fiber.
\end{proof}

\begin{proof}[Proof of Theorem~\ref{real:thm:P}]
If \(m=0\), the existence of a full selection would require the nonzero homogeneous polynomial \(P(\xi)\) to vanish on a cofinite set of directions. This is impossible, because its zero set on the circle is finite (or empty for a nonzero constant).

Suppose \(m\ge1\) and first let \(P\) be a real locally smoothing polynomial. Choose a successful full selection and apply Theorem~\ref{real:thm:phi}. It gives points of \(\mathcal G_P\) over all its regular directions in \(U_P\). For any omitted direction of \(U_P\), approach it through regular directions. Lemma~\ref{real:lem:fibers}(1) and its local root bound show that some subsequence has a finite limit that gives a point of \(\mathcal G_P\). For an oriented endpoint \(x\in X_P\setminus U_P\), approach the endpoint along the chosen side, within the regular directions. The extended limit of the selected graph exists. If it had infinite real part and finite damping, it would contradict condition (2) of Theorem~\ref{real:thm:phi}. Thus this limit remains in \(\mathcal G_P\). This proves surjectivity in both the cut and uncut cases.

Conversely, suppose \(\pi_P(\mathcal G_P)=X_P\).
At each oriented endpoint choose a surviving limit and the stable
branch realizing it, as in Lemma~\ref{real:lem:fibers}(2).
Take these one-sided intervals disjoint. On the remaining directions
in \(U_P\) choose the lexicographically least \((b,a)\) among the stable roots.
The fibers are finite and nonempty by Lemma~\ref{real:lem:fibers}(1),
and the choice is semialgebraic by Tarski--Seidenberg. This rule
also covers the entire circle when there are no cuts. Extend the
resulting angular root by positive homogeneity.

Fix \(0\le B<\infty\). Each chosen branch has a finite limit
of \(a\) or satisfies \(b\to+\infty\). At each endpoint we can
therefore choose a one-sided neighborhood on which either \(a\)
is bounded or \(b>B\). The complement of these neighborhoods is
a compact subset of \(U_P\), where the elementary root bound is
uniform. Thus \(a\) is bounded on \(\{b\le B\}\), and
Theorem~\ref{real:thm:phi} gives \(\LS(\phi)\).
\end{proof}

\section{Real examples and consequences}\label{real:sec:examples}

\paragraph{Nonvanishing leading coefficient.}
If \(m\ge1\) and \(p_m\) has no zeros on \(\Sone\), all characteristic roots are uniformly bounded on \(\Sone\) by the root bound. Theorem~\ref{real:thm:P} then reduces to the requirement that every direction have a root in the closed lower half-plane, and Theorem~\ref{real:thm:phi} says that every stable semialgebraic selection works. This includes the standard wave symbol \(\tau^2-|\xi|^2\), with both roots \(\pm|\xi|\), and \(\tau^2+|\xi|^2\), with the forward Poisson root \(-i|\xi|\). By contrast, \((\tau-i\xi_2)^2\) has no stable root on the open upper frequency semicircle, so it is not a real locally smoothing polynomial.

\paragraph{A real-part pole with diverging damping.}
Consider the homogeneous polynomial
\[
 P_{+}(\tau,\xi)=(\xi_2\tau-\xi_1^2)^2+\xi_1^4 .
\]
For \(\xi_2\ne0\) its roots are \((1\pm i)\xi_1^2/\xi_2\). A stable selection is
\[
 \phi_{+}(\xi)=\frac{\xi_1^2}{\xi_2}
                    -i\frac{\xi_1^2}{|\xi_2|}.
\]
The two terms are positively one-homogeneous and semialgebraic. The real part diverges at each of the two directions \(\xi_2=0\) on the unit circle, but the damping is its absolute value and diverges on both sides. Condition (2) holds with \(A_B=B\). Hence \(P_+\) is a real locally smoothing polynomial.

\paragraph{A real-part pole with bounded damping.}
For
\[
 P_{-}(\tau,\xi)=(\xi_2\tau-\xi_1^2)^2+\xi_2^2|\xi|^2
\]
and \(\xi_2\ne0\), the unique stable root is
\(\phi_{-}(\xi)=\xi_1^2/\xi_2-i|\xi|\).
It exists at every direction outside the zeros of the leading time coefficient, but its damping on \(\Sone\) is identically one. Its real part diverges at each oriented endpoint. Theorem~\ref{real:thm:phi} rules out the only stable selection; equivalently all these endpoint fibers are deleted in \(\mathcal G_{P_-}\). Thus stable fiber coverage over the uncut ordinary directions alone does not suffice.

\paragraph{Choice of root versus existence of a root.}
For \(P=\tau(\xi_2\tau-\xi_1^2)\), the zero root satisfies \(\LS\), whereas the real root \(\xi_1^2/\xi_2\) fails. A semialgebraic selection may use the latter on any finite union of arcs that stays away from the two pole directions while using the zero root near those directions. It satisfies \(\LS\) by Theorem~\ref{real:thm:phi}, including when it jumps between distinct finite roots at the arc boundaries. This example distinguishes the two classifications.

\paragraph{An algebraic decision procedure.}
For coefficients specified by exact real algebraic data, the projection criterion is decidable by real quantifier elimination. To see this, represent the cut arcs in finitely many semialgebraic real coordinate charts and use the two compactification coordinates \(a/(1+|a|)\) and \(b/(1+b)\). The stable incidence is semialgebraic, and membership in its closure in the indicated compact space is the assertion that every positive-radius neighborhood meets the incidence. This is a first-order condition over the reals in the chosen coordinates. Deleting \(\mathcal B\) removes the points whose first compactified root coordinate is \(1\) or \(-1\) while the second is less than \(1\). Surjectivity is then a universally quantified base point followed by an existentially quantified pair of root coordinates. Tarski--Seidenberg reduces this finite formula to a quantifier-free test. This describes decidability; it does not assert a low computational cost. The geometric criterion itself applies without the restriction to algebraic coefficients.

\section{Finite temporal roots and bounded algebraic selections}
\label{sec:algebra}

Write
\[
 P(\tau,\zeta)=G(\zeta)Q(\tau,\zeta),\qquad
 Q(\tau,\zeta)=\sum_{j=0}^{m}c_j(\zeta)\tau^j,
 \qquad \zeta=(\zeta_1,\zeta_2)\in\C^2,
\]
where \(G\) is the greatest common divisor of the coefficients of \(P\)
as a polynomial in \(\tau\). Thus
\begin{equation}
 \gcd(c_0,\ldots,c_m)=1.
 \label{eq:primitive-coefficients}
\end{equation}
All greatest common divisors are understood up to a nonzero constant.
We assume throughout this section that \(m\geq1\). The nonzero
coefficients \(c_j\) are homogeneous, although their degrees can differ.

Removing \(G\) removes exactly the components of the characteristic set
that lie over a single projective frequency direction. This operation is
necessary in the finite-root criterion. For example,
\[
 P(\tau,\zeta)=\zeta_1(\zeta_1\tau-\zeta_2^2)
\]
vanishes for every \(\tau\) when \(\zeta_1=0\), whereas its only root away
from this direction is \(\zeta_2^2/\zeta_1\). The primitive polynomial is
\(Q=\zeta_1\tau-\zeta_2^2\), which correctly has no finite root over
\([0:1]\).

\begin{proposition}[Bounded selections with flat cuts]
\label{prop:selection}
The following conditions are equivalent.
\begin{enumerate}
\item \(\gcd(c_1,\ldots,c_m)=1\).
\item For every \(\zeta\in\C^2\setminus\{0\}\), the polynomial
      \(Q(\,\cdot\,,\zeta)\) has a finite complex root.
\item There are finitely many real linear hyperplanes
      \(H_1,\ldots,H_N\subset\C^2\simeq\R^4\) and a semialgebraic root
      selection \(\Phi\) on their complement such that
      \[
       Q(\Phi(\zeta),\zeta)=0,\qquad
       \Phi(r\zeta)=r\Phi(\zeta)\quad(r>0),\qquad
       |\Phi(\zeta)|\leq C|\zeta|.
      \]
      On each open chamber of the hyperplane arrangement, \(\Phi\) is
      a single-valued holomorphic function.
\end{enumerate}
Moreover, the existence of any root selection of \(Q\) on a full-measure conic
set satisfying \(|\Phi(\zeta)|\leq C|\zeta|\), without continuity or
semialgebraicity assumptions, already implies condition~\(2\).
\end{proposition}

\begin{proof}
We first compare the coefficient and fiber conditions. If all the
\(c_j\) vanished at a nonzero vector \(\zeta_0\), the linear polynomial
whose zero set is the complex line \(\C\zeta_0\) would divide every
\(c_j\). Indeed, after a complex linear change of coordinates taking
\(\zeta_0\) to \((0,1)\), a homogeneous binary polynomial vanishing at
\((0,1)\) is divisible by \(\zeta_1\). This contradicts
\eqref{eq:primitive-coefficients}. Consequently,
\[
 c_1(\zeta_0)=\cdots=c_m(\zeta_0)=0
 \quad\Longrightarrow\quad c_0(\zeta_0)\ne0.
\]
At such a direction \(Q(\,\cdot\,,\zeta_0)\) is a nonzero constant and
has no root. At every other direction it is a nonconstant polynomial,
so the fundamental theorem of algebra supplies a root.

Homogeneous binary polynomials over \(\C\) factor into homogeneous
linear factors. Thus \(c_1,\ldots,c_m\) have a common projective zero
if and only if they have a common nonconstant factor. This proves the
equivalence of conditions \(1\) and \(2\).

We next construct the selection in condition \(3\). A useful uniform
bound follows directly from the coefficients. Set
\[
 \mu=\min_{\omega\in S^3}\max_{1\leq j\leq m}|c_j(\omega)|>0,
 \qquad B=\max_{\omega\in S^3}|c_0(\omega)|.
\]
If \(c_0(\omega)=0\), zero is a root. Otherwise, writing the polynomial
of actual degree \(n\leq m\) in the form
\[
 Q(\tau,\omega)=c_0(\omega)
       \prod_{k=1}^{n}\left(1-\frac{\tau}{r_k}\right),
\]
and putting \(r=\min_k|r_k|\), we obtain, when \(r>1\),
\[
 |c_j(\omega)|
 \leq B\binom mj r^{-j}\leq 2^mB/r.
\]
Hence every unit direction has a root of modulus at most
\[
 M_0=\max\{1,2^mB/\mu\}.
\]
This bound is only used to locate bounded root clusters. We do not
partition frequency space according to which root has smallest
modulus.

Let \(Q_{\mathrm{sf}}\) be the product of the distinct irreducible
factors of \(Q\). It has the same root set and has no irreducible factor
depending only on \(\zeta\). As a polynomial over \(\C(\zeta)\), it is
square-free. If \(b_{\mathrm{lead}}\) denotes its leading coefficient
in \(\tau\), then
\[
 \Delta(\zeta)
 =b_{\mathrm{lead}}(\zeta)
       \operatorname{Disc}_{\tau}Q_{\mathrm{sf}}(\zeta)
\]
is a nonzero homogeneous polynomial. The discriminant of a polynomial
of degree one is taken to be \(1\). Thus \(\Delta^{-1}(0)\) is a finite
union of complex lines. Include each of these lines in a real linear
hyperplane.

For each \(\omega\in S^3\), choose
\[
 R_\omega\in(M_0,M_0+1)
\]
such that \(Q_{\mathrm{sf}}(\,\cdot\,,\omega)\) has no root on
\(|\tau|=R_\omega\). The disk contains at least one root. Rouch\'e's
theorem supplies a spherical neighborhood \(U_\omega\) on which the
number of roots in that disk, counted with multiplicity, is a fixed
positive integer. Choose a finite subcover \(U_1,\ldots,U_J\), and let
\(\lambda>0\) be a Lebesgue number for this cover.

We may add finitely many real linear hyperplanes so that every
spherical chamber has diameter less than \(\lambda\). Here is a direct
construction. Take a finite \(\lambda/4\)-net of unit normal vectors.
If \(u,v\in S^3\) and \(|u-v|\geq\lambda\), then
\[
 n=\frac{u-v}{|u-v|},\qquad
 n\cdot u=\frac{|u-v|}{2},\qquad
 n\cdot v=-\frac{|u-v|}{2}.
\]
A normal vector within \(\lambda/4\) of \(n\) still strictly separates
\(u\) and \(v\). They therefore cannot belong to the same chamber of
the resulting arrangement. In particular, for every open chamber
\(C\), there is an index \(j(C)\) such that
\[
 C\cap S^3\subset U_{j(C)}.
\]

The chamber \(C\) is a convex open subset of \(\C^2\), and hence is
simply connected. It avoids \(\Delta^{-1}(0)\). The projection
\[
 \{(\tau,\zeta):Q_{\mathrm{sf}}(\tau,\zeta)=0,\ \zeta\in C\}
       \longrightarrow C
\]
is therefore a finite unramified covering. It is a trivial covering,
and its sheets are holomorphic root functions on \(C\).

At a unit point of \(C\), select a sheet whose root belongs to
\(|\tau|<R_{j(C)}\). The spherical section \(C\cap S^3\) is connected:
the straight segment between any two of its points can be normalized
to a spherical path, and it does not pass through the origin.
Continuation along this path cannot cross
\(|\tau|=R_{j(C)}\), since that circle is root-free throughout
\(U_{j(C)}\). The selected sheet \(\Phi_C\) consequently satisfies
\[
 |\Phi_C(\omega)|<R_{j(C)}<M_0+1
 \qquad(\omega\in C\cap S^3).
\]

Homogeneity follows without a further choice. For fixed \(\zeta\in C\),
the continuous function
\[
 r\longmapsto \frac{\Phi_C(r\zeta)}r,\qquad r>0,
\]
takes its values in the fixed finite root set of
\(Q_{\mathrm{sf}}(\,\cdot\,,\zeta)\), so it is constant. The graph of
each sheet is a connected component of a semialgebraic incidence
set; the semialgebraic connected-component theorem therefore makes
each sheet semialgebraic; see \cite{BCR} for these standard
semialgebraic facts. Pasting the selected sheets over the finitely
many chambers proves condition \(3\), with \(C=M_0+1\) in its norm
bound.

Finally, suppose a bounded root selection of \(Q\) is given on a
full-measure conic set. For an arbitrary \(\zeta_0\ne0\), choose
\(\zeta_n\) in its domain tending to \(\zeta_0\). The bound
\(|\Phi(\zeta_n)|\le C|\zeta_n|\) makes the root values bounded, so a
subsequence converges to a finite \(\tau_0\). Continuity gives
\(Q(\tau_0,\zeta_0)=0\). This proves both the converse
implication and the last assertion.
\end{proof}

The flatness of the cuts has an analytic consequence that will be
used repeatedly.

\begin{lemma}[Chamber projections]
\label{lem:chamber-projections}
Let \(C\subset\R^4\) be a chamber formed by \(N\) real linear
hyperplanes. The Fourier projection \(\Pi_C\) with symbol
\(\mathbf 1_C\) is bounded on \(L^p(\R^4)\) for \(1<p<\infty\), with
norm at most \(C_p^N\). The same bound holds after any invertible real
linear change of frequency coordinates.
\end{lemma}

\begin{proof}
After an orthogonal change of variables, the projection onto a real
half-space is a one-dimensional half-line Fourier projection tensored
with the identity in the other three variables. Its \(L^p\) bound
follows from the one-dimensional Hilbert transform and Fubini's
theorem, uniformly in the normal direction. The chamber indicator is
a product of at most \(N\) such half-space indicators. The associated
projections commute, and their operator norms multiply. A linear
change of frequency coordinates again produces half-spaces; the
physical-space Jacobian also cancels between the two sides of the
operator norm.
\end{proof}

\subsection{An elementary convergent Puiseux lemma}

We record the precise one-variable algebraic fact needed below. Its
convergence follows from finite monodromy and removable singularities,
so no formal-series argument is involved.

\begin{lemma}[Convergent fractional-power expansions]
\label{lemma:puiseux}
Let \(F(\tau,w)\) be a nonzero polynomial in \(\tau\) whose coefficients
are holomorphic near \(w=0\), and suppose its generic degree in
\(\tau\) is positive. After shrinking a punctured disk
\(0<|w|<r\), its distinct roots admit, on each fixed simply connected
sector in that disk, convergent expansions
\begin{equation}
 g(w)=\sum_{\ell=\ell_0}^{\infty}b_\ell w^{\ell/e}
 \label{eq:convergent-puiseux}
\end{equation}
for an integer \(e\geq1\), with only finitely many negative powers.
The zero root is allowed.

If a nonzero branch is bounded along a sequence tending to zero in
the sector, its first nonzero exponent is nonnegative. If
\(F(\tau,0)\) is a nonzero constant, every branch has a strictly
negative first exponent.

After deleting the constant term and the term of exponent one, any
nonzero remainder can be written
\[
 h(w)=c w^\alpha\bigl(1+O(w^{1/e})\bigr),
 \qquad c\ne0,\quad \alpha\in\mathbb Q\setminus\{0,1\}.
\]
For a bounded branch, \(\alpha>0\). On any compact annular sector
strictly inside the chosen sector,
\[
 \delta^{-\alpha}h(\delta u)\longrightarrow cu^\alpha
 \qquad(\delta\downarrow0,\ \delta>0)
\]
together with every fixed number of derivatives, uniformly on a
slightly larger neighborhood of that compact set.
\end{lemma}

\begin{proof}
First pass to the square-free part over the field of meromorphic germs
at zero. Its coefficients are meromorphic germs; multiplying by a
common denominator gives holomorphic coefficients without changing
the roots for \(w\ne0\). The leading coefficient and discriminant of
the resulting polynomial are not identically zero. Shrink \(r\) so
that neither vanishes on \(0<|w|<r\).

If the number of distinct roots is \(n\), those roots form an
unramified \(n\)-sheeted covering of the punctured disk. Analytic
continuation around the origin acts by a permutation of the \(n\)
roots. Choose \(e\) divisible by the order of this permutation;
\(e=n!\) is sufficient. After the substitution \(w=v^e\), every root
is a single-valued holomorphic function \(H(v)\) on a punctured
\(v\)-disk.

Let the leading coefficient have a zero of order \(k\geq0\) at zero.
The remaining coefficients are bounded on a sufficiently small
closed disk. The elementary polynomial root bound
\[
 |\tau|\leq1+\max_{j<n}|a_j(w)/a_n(w)|
\]
therefore yields
\[
 |H(v)|\leq C|v|^{-ek}.
\]
The bounded holomorphic function \(v^{ek}H(v)\) has a removable
singularity at zero. Thus \(H\) is meromorphic there and has a
convergent Laurent series with finitely many negative powers.
Choosing \(v=w^{1/e}\) on the prescribed sector gives
\eqref{eq:convergent-puiseux}.

If a negative leading power were present, its nonzero leading
coefficient would force the modulus to tend to infinity along every
sequence in the sector approaching zero. This proves the boundedness
assertion. If \(F(\tau,0)\) is a nonzero constant and a branch had a
finite limiting value, continuity would produce a root of that
constant polynomial, which is impossible.

Deleting the coefficients of exponents zero and one gives the stated
leading term whenever the remainder is nonzero. Factoring out that
term leaves a convergent power series in \(w^{1/e}\) with nonzero
constant coefficient. Positive real dilation preserves the selected
branch of the fractional power. Uniform convergence on a slightly
larger annular sector, followed by Cauchy's estimates, proves the
derivative convergence.
\end{proof}

\section{A reverse square function estimate for complex cones}
\label{sec:reverse}

We prove the estimate needed for a nondegenerate holomorphic branch.  Both
the angular variable and the radial variable in this section are complex.
Thus the cone has real dimension four and lies in
\(\C^3\simeq\R^6\).  All Fourier transforms use the pairing
\(\operatorname{Re}(x\cdot\omega)\), where the dot product is complex
bilinear.
The proof follows the two-scale energy framework for cone square
functions developed in \cite{GWZ,Schippa}.  The overlap estimates,
thin-slice starting estimate, and rescaling needed for a complex radial
variable are established explicitly below.

\subsection{The model and admissible decompositions}

Put
\[
 Q_0=[-1/2,1/2]+i[-1/2,1/2],\qquad C_*=3.
\]
We consider the class \(\mathcal G\) of functions holomorphic on
\(D(0,100)\) and satisfying
\begin{equation}
 g(0)=g'(0)=0,\qquad
 \sup_{D(0,100)}|g''-2|\le\eta_0,
 \label{rev:class}
\end{equation}
where \(\eta_0>0\) is a sufficiently small fixed constant.  Fix a
compact set \(H\subset\{1/2<|h|<2\}\).  The model cone and its vertical
neighborhood are
\begin{align}
 C_g(H)&=\{(hw,hg(w),h):w\in C_*Q_0,\ h\in H\},
 \notag\\
 C_{g,R}(H;C_v)&=
 \{(a,b,h):h\in H,\ a/h\in C_*Q_0,
       \ |b-hg(a/h)|\le C_vR^{-1}\}.
 \label{rev:vertical-neighborhood}
\end{align}
Here \(C_v\ge1\) is fixed throughout the argument. Constants may depend
on \(C_v\), but not on \(R\) or \(g\).
On the common base
\(\mathcal K_H=\{(a,h):h\in H,\ a/h\in C_*Q_0\}\), the function
\(\varphi_g(a,h)=hg(a/h)\) is uniformly Lipschitz. Indeed,
\[
 \left|\frac a h-\frac{a'}{h'}\right|
 \le \frac{|a-a'|}{|h|}+\frac{|a'|\,|h-h'|}{|h|\,|h'|},
\]
and \(g,g'\) are bounded on the convex angular set \(C_*Q_0\).
For points \((a,b,h)\) with \((a,h)\in\mathcal K_H\), this gives
\[
 \operatorname{dist}((a,b,h),C_g(H))
 \le |b-\varphi_g(a,h)|
 \lesssim \operatorname{dist}((a,b,h),C_g(H)).
\]
For the last inequality, compare with any point
\((a',\varphi_g(a',h'),h')\) on the graph and then take the infimum.
We use the vertical neighborhood \eqref{rev:vertical-neighborhood} in the proof.

For the proof we take \(R=4^N\).  Let \(\mathcal T_s\) denote the dyadic
subdivision of \(Q_0\) into squares of side length \(s\), and let
\(w_\theta\) denote the center of an angular square \(\theta\).  A fine
cap at scale \(R\) is
\begin{equation}
 \Theta_{\theta,R}(H)=
 \{(a,b,h):h\in H,\ a/h\in C_*\theta,
             \ |b-hg(a/h)|\le C_vR^{-1}\},
 \qquad \theta\in\mathcal T_{R^{-1/2}}.
 \label{rev:fine-cap}
\end{equation}
An admissible decomposition is any finite family of Schwartz functions
such that
\begin{equation}
 F=\sum_{\theta\in\mathcal T_{R^{-1/2}}}F_\theta,
 \qquad \supp\widehat F_\theta\subset\Theta_{\theta,R}(H).
 \label{rev:admissible}
\end{equation}
No particular choice of Fourier partition is imposed.  At every coarser
dyadic angular scale we use the same tree and set
\begin{equation}
 F_\nu=\sum_{\theta\subset\nu}F_\theta.
 \label{rev:coarse-function}
\end{equation}
The fixed enlargement of the caps is part of this definition.  Indeed,
\(C_*\theta\subset C_*\nu\) whenever \(\theta\subset\nu\) are dyadic
squares.  To see this in one coordinate, if the child and parent have
lengths \(l\le L\), the distance of their centers is at most
\((L-l)/2\); hence the enlarged child is contained in the enlarged
parent because
\((L-l)/2+C_*l/2\le C_*L/2\).  Consequently grouping and rescaling do
not increase the enlargement factor.

\begin{theorem}[Reverse square function estimate]
\label{thm:reverse}
There is an \(\eta_0>0\) for which the following holds.  For every
\(\eps>0\), every \(g\in\mathcal G\), and every admissible
decomposition \eqref{rev:admissible},
\begin{equation}
 \|F\|_{L^4(\R^6)}
 \le C_\eps R^\eps
 \left\|\left(\sum_\theta|F_\theta|^2\right)^{1/2}
              \right\|_{L^4(\R^6)}.
 \label{rev:main-estimate}
\end{equation}
The constant is uniform over \(g\in\mathcal G\), and may depend on the
fixed set \(H\), \(C_v\), and \(C_*\).
\end{theorem}

For general \(R\ge1\), one may take fine squares of side \(l=R^{-1/2}\)
centered in \(Q_0\), with at most a fixed number of centers in every
disk of radius \(l\). In \eqref{rev:fine-cap} the angular support is in
the tripled fine square, and its vertical thickness is \(C_v/R\).
The same estimate holds, with the constant also depending on the
bound on the number of centers. For \(R\ge16\), let
\(R_{\mathrm d}\le R<4R_{\mathrm d}\), where \(R_{\mathrm d}\) is a power of four,
and use the coarser parameter \(R_1=R_{\mathrm d}/4\).  Its angular width
\(L=R_1^{-1/2}\) satisfies \(2l\le L<4l\).
Assign each fine cap to a coarse square containing its center. In
each real coordinate, its tripled angular support lies
within distance
\[
 L/2+3l/2\le5L/4<3L/2
\]
of the coarse center.  Thus the enlarged supports remain within the
same factor \(C_*=3\).  The original vertical thickness \(C_v/R\) is
at most \(C_v/R_1\).  Only a bounded number of fine caps are
assigned to each coarse square, so
\( |\sum_{j=1}^m z_j|^2\le m\sum_{j=1}^m|z_j|^2 \)
transfers \eqref{rev:main-estimate} to the original scale.  The bounded
range \(R<16\) follows directly from the same inequality.

\subsection{Physical boxes and energies}

For \(w\in C_*Q_0\), write
\begin{equation}
 c(w)=(w,g(w),1),\qquad c'(w)=(1,g'(w),0),\qquad e_2=(0,1,0).
 \label{rev:frame}
\end{equation}
The complex determinant of the matrix with these columns is one.  If
\(\tau\in\mathcal T_s\), define
\[
 U_{\tau,R}=\left\{x\in\C^3:
 \begin{array}{l}
 x\cdot c(w_\tau)\in Rs^2Q_0,\\
 x\cdot c'(w_\tau)\in RsQ_0,\\
 x\cdot e_2\in RQ_0
 \end{array}\right\}.
\]
Each displayed complex scale represents two real dimensions.  Thus
\[
 |U_{\tau,R}|=R^6s^6.
\]
In particular the finest boxes have volume \(R^3\), and the coarsest
boxes have volume \(R^6\).

Writing \(U_{\tau,R}=B_{\tau,R}[-1/2,1/2]^6\), we use the tiling
\(B_{\tau,R}(k+[-1/2,1/2]^6)\), \(k\in\mathbb Z^6\).  The notation
\(U\parallel U_{\tau,R}\) refers to this tiling.  Define
\begin{align*}
 G_R&=\sum_{\theta\in\mathcal T_{R^{-1/2}}}|F_\theta|^2,
 &D_R(F)&=\int_{\R^6}G_R^2,\\
 W_R(F)&=
 \sum_{\substack{R^{-1/2}\le s\le1\\s\text{ dyadic}}}
 \ \sum_{\tau\in\mathcal T_s}
 \ \sum_{U\parallel U_{\tau,R}}
 |U|^{-1}
 \left(\int_U\sum_{\theta\subset\tau}|F_\theta|^2\right)^2.
\end{align*}
For \(r=4^j\), \(1\le r\le R\), let \(B_r\) range over the standard
tiling by cubes of side length \(r\), and put
\begin{equation}
 A_r(F)=\sum_{B_r}|B_r|^{-1}
 \left(\int_{B_r}
       \sum_{\nu\in\mathcal T_{r^{-1/2}}}|F_\nu|^2\right)^2.
 \label{rev:two-scale-energy}
\end{equation}
The groups in \eqref{rev:two-scale-energy} are formed as in
\eqref{rev:coarse-function}. As \(r\) runs from \(1\) to \(R\),
the integrand on each cube changes from \(|F|^2\) to \(G_R\).
Thus \(A_r\) connects the sum of the pieces to their square function.
The energy \(W_R\) averages the contributions of the fine pieces
over boxes adapted to each angular scale.

To see how the three energies enter the proof, fix \(\gamma>0\)
and first restrict the radial variable \(h\) to a disk of radius
\(K^{-1}\) centered in \(H\), with \(K=K(\gamma)\) large and
independent of \(R\). On this disk we will prove
\[
 \|F\|_4^4
 \lesssim A_1(F)
 \lesssim_\gamma R^\gamma W_R(F)
 \lesssim_\gamma R^\gamma\log(2R)\,D_R(F).
\]
The first inequality follows from localization at unit scale.
For the last, Cauchy--Schwarz on each box bounds the contribution
of each angular scale by \(D_R(F)\). The middle inequality is the
case \(r=1\) of the estimate
\[
 A_r(F)\lesssim_\gamma (R/r)^\gamma W_R(F),
 \qquad 1\le r\le R,\quad r,R\text{ powers of four}.
\]
We prove this estimate by induction on \(R/r\), uniformly in
\(g\in\mathcal G\) and the center of the disk. The boxes in \(W_R\)
are chosen so that the induction can be iterated. At an intermediate
scale \(\rho\), rescaling a cap of width \(s\) turns its contribution
to \(W_\rho\) into \(A_{s^2\rho}\) for the rescaled pieces, up to
a Jacobian factor that cancels in the estimate
(Proposition~\ref{rev:two-scale-recurrence}). A finite partition
in \(h\) then gives Theorem~\ref{thm:reverse} on \(H\).

Both starting estimates, for \(R\le K\) and for \(r\ge\sqrt R\),
give \(A_r\lesssim D_R\). To start the induction with \(W_R\) on
the right, we first need the reverse comparison \(D_R\lesssim W_R\). It holds on the full radial set
and will also be used in Section~\ref{sec:propagation} to transfer
the spacetime energy to the initial data.

\subsection{The diagonal envelope inequality}

\begin{proposition}[Diagonal envelope inequality]
\label{prop:diagonal}
For every admissible decomposition,
\begin{equation}
 D_R(F)\le C W_R(F).
 \label{rev:diagonal-bound}
\end{equation}
The constant is uniform over \(g\in\mathcal G\) and \(R\).
\end{proposition}

We first record the geometric facts used in the proof.  Put
\(\delta=R^{-1}\).  For a frequency difference
\(\omega=(a,b,h)\), define
\[
 \ell_w=a-hw,\qquad
 E_w=b-hg(w)-\ell_wg'(w).
\]
Then
\begin{equation}
 \omega=hc(w)+\ell_wc'(w)+E_we_2,
 \qquad \frac{dE_w}{dw}=-\ell_wg''(w).
 \label{rev:error-identity}
\end{equation}
Taylor's formula and the cap support give a fixed constant \(c_0\) such
that
\begin{equation}
 \omega\in\supp\widehat{|F_\theta|^2}
 \quad\Longrightarrow\quad
 |h|\le c_0,\quad
 |\ell_{w_\theta}|\le c_0\sqrt\delta,\quad
 |E_{w_\theta}|\le c_0\delta.
 \label{rev:fine-difference-support}
\end{equation}
For example, the error of a single frequency point in the frame at
\(w_\theta\) is its vertical error plus
\(h[g(w)-g(w_\theta)-(w-w_\theta)g'(w_\theta)]\), which is
\(O(\delta)\).  Subtracting two such points proves
\eqref{rev:fine-difference-support}.  The constant \(c_0\) may depend
on the fixed thickness \(C_v\).

Choose a fixed \(C_0>c_0\), sufficiently large, and fix a closed disk
\(D_1\Subset D(0,100)\) containing \(Q_0\) in its interior. For dyadic
\(\sqrt\delta\le\sigma\le1\), set
\begin{align*}
 P_\sigma(w)&=
 \{\omega:|h|\le C_0\sigma^2,
     \ |\ell_w|\le C_0\sqrt\delta\,\sigma,
     \ |E_w|\le C_0\delta\},\\
 \mathcal P_\sigma&=\bigcup_{w\in D_1}P_\sigma(w).
\end{align*}
These sets are nested.  Define
\[
 \Omega_\sigma=\mathcal P_\sigma\setminus\mathcal P_{\sigma/2}
 \quad(\sigma>\sqrt\delta),\qquad
 \Omega_{\sqrt\delta}=\mathcal P_{\sqrt\delta}.
\]
After increasing \(C_0\) once, the disjoint shells cover
\(\supp\widehat G_R\).  The last definition includes the entire lowest
frequency region.

\begin{lemma}[Coarse regrouping]
\label{rev:regrouping}
Put \(A=\sqrt\delta\,\sigma\).  If
\(\omega\in\mathcal P_\sigma\) and \(|E_w|\le c_0\delta\), where
\(w\in D_1\), then \(|\ell_w|\le C_1A\), for a fixed \(C_1\).
\end{lemma}

\begin{proof}
There is a \(v\in D_1\) with
\(|\ell_v|\le C_0A\), \(|E_v|\le C_0\delta\), and
\(|h|\le C_0\sigma^2\).  Set \(d=w-v\).  Integrating
\eqref{rev:error-identity} along the segment and using
\eqref{rev:class}, we obtain
\begin{equation}
 E_w-E_v=-2\ell_vd+hd^2+\mathcal R,
 \qquad
 |\mathcal R|\le C\eta_0
       (|\ell_v||d|+|h||d|^2).
 \label{rev:regroup-expansion}
\end{equation}
If \(|\ell_w|\) exceeded a sufficiently large fixed multiple of
\(A\), then \(\ell_w=\ell_v-hd\) would imply
\(|hd|\gg|\ell_v|\).  For sufficiently small \(\eta_0\), the term
\(hd^2\) would dominate the other terms in
\eqref{rev:regroup-expansion}.  It would follow that
\(|h||d|^2\lesssim\delta\), and hence
\[
 |hd|^2\lesssim |h|\delta
       \lesssim\sigma^2\delta=A^2,
\]
a contradiction.
\end{proof}

\begin{lemma}[Overlap at the ends]
\label{rev:end-overlap}
Fix \(0<c<C\).  If \(\eta_0\) is sufficiently small, the set
\begin{equation}
 \{w\in D_1:|E_w|\le c_0\delta,
                  \ cA\le|\ell_w|\le CA\}
 \label{rev:end-set}
\end{equation}
is contained in the union of at most two disks of radius
\(M\delta/A\).  The constant \(M\) depends only on the fixed
constants in the statement.
\end{lemma}

\begin{proof}
For \(v,w\in D_1\), the same integration gives
\[
 E_w-E_v=-(\ell_w+\ell_v)(w-v)+\mathcal E,
 \qquad
 |\mathcal E|\le\eta_0(|\ell_w|+|\ell_v|)|w-v|.
\]
If both points belong to \eqref{rev:end-set} and
\(|w-v|\ge M\delta/A\), then
\[
 |\ell_w+\ell_v|
 \le (2c_0/M+2C\eta_0)A=:\alpha A.
\]
Three pairwise separated points would therefore satisfy this bound for
each pair.  But
\[
 2\ell_1=(\ell_1+\ell_2)+(\ell_1+\ell_3)-(\ell_2+\ell_3)
\]
would imply \(|\ell_1|\le3\alpha A/2<cA\), if first \(M\) is large
and then \(\eta_0\) is small.  A maximal separated subset consequently
has at most two points, and its disks cover \eqref{rev:end-set}.
\end{proof}

\begin{lemma}[Localization to a tiling]
\label{rev:tiling-localization}
Let \(U=B[-1/2,1/2]^6\), let \(U_k=B(k+[-1/2,1/2]^6)\), and suppose
\[
 |k_U(x)|\le C_M|U|^{-1}(1+|B^{-1}x|)^{-M}
\]
for some fixed \(M>12\).  For every nonnegative \(H\),
\[
 \|k_U*H\|_2^2
 \lesssim\sum_k|U|^{-1}\left(\int_{U_k}H\right)^2.
\]
Furthermore, replacing the integrals over \(U_k\) by integrals against
\(w_k(y)=(1+|B^{-1}y-k|)^{-M}\) gives an equivalent summed energy.
\end{lemma}

\begin{proof}
For \(x\in U_k\),
\[
 |k_U*H(x)|\lesssim |U|^{-1}\int w_kH.
\]
After squaring and integrating over the tiling, it remains to bound
the summed weighted energy
\[
 \sum_k|U|^{-1}\left(\int w_kH\right)^2.
\]
Write \(m_j=\int_{U_j}H\).  Then
\[
 \int w_kH\lesssim\sum_j(1+|j-k|)^{-M}m_j.
\]
The discrete convolution kernel belongs to \(\ell^1(\mathbb Z^6)\).
Young's inequality on \(\ell^2\) proves the required upper bound.
The reverse comparison of the weighted and unweighted summed energies
follows from \(w_k\gtrsim1\) on \(U_k\).
\end{proof}

\begin{proof}[Proof of Proposition~\ref{prop:diagonal}]
For a shell \(\Omega_\sigma\), put
\(A=\sqrt\delta\,\sigma\) and
\(\rho=\sqrt\delta/\sigma\).  Group fine squares into their dyadic
parents \(\tau\in\mathcal T_\rho\), and set
\[
 H_\tau=\sum_{\theta\subset\tau}|F_\theta|^2.
\]
Fix \(\omega\in\Omega_\sigma\).  If
\(\widehat H_\tau(\omega)\ne0\), at least one fine term in that group
has nonzero Fourier transform at \(\omega\).  By
\eqref{rev:fine-difference-support} and
Lemma~\ref{rev:regrouping}, its center satisfies
\(|E_{w_\theta}|\le c_0\delta\) and
\(|\ell_{w_\theta}|\le C_1A\).

If \(|h|\ge C_0\sigma^2/4\), all such centers lie in a disk of radius
\(O(\rho)\) about \(a/h\).  If
\(|h|<C_0\sigma^2/4\) and \(\sigma>\sqrt\delta\), the definition of
the shell forces
\(|\ell_{w_\theta}|>C_0A/2\); otherwise the same center would show
that \(\omega\in\mathcal P_{\sigma/2}\).  Lemma~\ref{rev:end-overlap}
then places all contributing centers in at most two disks of radius
\(O(\rho)\).  In either case only a bounded number of parent squares
can contribute.  At the lowest scale \(\rho=1\), there is only one
parent square and no lower bound on \(\ell\) is required.

Let \(w_\tau\) be a parent center.  On
\(\Omega_\sigma\cap\supp\widehat H_\tau\),
\begin{equation}
 |h|\lesssim\sigma^2,\qquad
 |\ell_{w_\tau}|\lesssim A,\qquad
 |E_{w_\tau}|\lesssim\delta.
 \label{rev:coarse-filter-support}
\end{equation}
Indeed, moving from a contributing fine center to \(w_\tau\) changes
\(\ell\) by \(O(\sigma^2\rho)=O(A)\), and changes \(E\) by
\(O(A\rho+\sigma^2\rho^2)=O(\delta)\).

Choose a smooth multiplier \(\psi_{\tau,\sigma}\) equal to one on
\eqref{rev:coarse-filter-support} and supported in a fixed dilation of
that plank.  It can be a product of fixed cutoffs in the three complex
linear coordinates
\[
 h/\sigma^2,\qquad \ell_{w_\tau}/A,\qquad E_{w_\tau}/\delta.
\]
Cauchy--Schwarz over the bounded number of actually contributing
groups yields
\begin{equation}
 \int_{\Omega_\sigma}|\widehat G_R|^2
 \lesssim\sum_{\tau\in\mathcal T_\rho}
       \|\psi_{\tau,\sigma}\widehat H_\tau\|_2^2.
 \label{rev:filtered-plancherel}
\end{equation}
This argument does not require bounded overlap of arbitrary enlarged
filter supports.

The inverse Fourier transform of \(\psi_{\tau,\sigma}\) satisfies the
kernel bound in Lemma~\ref{rev:tiling-localization} for a box whose
three complex scales are
\[
 \sigma^{-2},\qquad A^{-1},\qquad\delta^{-1}.
\]
With \(s=\rho\), these are exactly \(Rs^2,Rs,R\).  The determinant of
the frame \eqref{rev:frame} is one, so the box has volume
\[
 \sigma^{-4}A^{-2}\delta^{-2}
       =R^3\sigma^{-6}=R^6s^6.
\]
Apply Lemma~\ref{rev:tiling-localization} to each nonnegative
\(H_\tau\), and sum \eqref{rev:filtered-plancherel} over the disjoint
shells.  Plancherel gives \eqref{rev:diagonal-bound}.
\end{proof}

\subsection{The thin complex radial starting estimate}

Choose a fixed \(K_H\ge16\) so large that every disk of radius
\(K_H^{-1}\) centered in \(H\) is contained in
\(\{1/2<|h|<2\}\).  For \(K\ge K_H\), consider a radial disk
\[
 H_K(h_0)=\{h:|h-h_0|\le K^{-1}\},\qquad h_0\in H.
\]
All these disks lie in a fixed compact annulus away from zero.  We first
prove a square function estimate for a complex curve.

\begin{lemma}[Complex curve biorthogonality]
\label{rev:curve-biorthogonality}
Suppose \(g\) satisfies \eqref{rev:class}.  Let Schwartz functions \(V_\theta\)
have Fourier supports whose projections onto two complex coordinates
lie in
\[
 \{(\alpha,\beta):\alpha\in C'\theta,
                   \ |\beta-g(\alpha)|\le C'\delta\},
\]
where the squares \(\theta\) have side length \(\sqrt\delta\), their
centers form the corresponding grid in \(Q_0\), all first coordinates
belong to \(D(0,4)\), and \(C'\) is fixed.  Additional Fourier
coordinates are permitted.
Then
\[
 \left\|\sum_\theta V_\theta\right\|_4^4
       \lesssim\int\left(\sum_\theta|V_\theta|^2\right)^2.
\]
\end{lemma}

\begin{proof}
Consider four first coordinates with
\(\alpha_1+\alpha_2=\alpha_3+\alpha_4=A\).  Put
\(c=A/2\), \(z=\alpha_1-c\), and \(v=\alpha_3-c\).  The even
holomorphic function
\(g(c+z)+g(c-z)-2g(c)\) can be written as \(H_c(z^2)\).  Here
\(|c|<4\) and \(|z|,|v|<8\).  The even Taylor series at \(c\)
defines \(H_c\) on \(D(0,100)\): the corresponding values of the
square root have modulus less than \(10\), well within the analytic
domain of \(g(c+\cdot)\).  This disk contains \(z^2\), \(v^2\), and
the entire segment between them.  The identity
\[
 H_c'(z^2)
 =\frac{g'(c+z)-g'(c-z)}{2z}
 =\int_0^1g''(c+(2t-1)z)\,dt
\]
extends continuously to \(z=0\).  Thus \(|H_c'-2|\le\eta_0\) on the
relevant disk.  Integration along the segment gives
\begin{equation}
 |g(\alpha_1)+g(\alpha_2)-g(\alpha_3)-g(\alpha_4)|
 \ge(2-\eta_0)
        |(\alpha_1-\alpha_3)(\alpha_1-\alpha_4)|.
 \label{rev:pair-factor-bound}
\end{equation}

If two pairs of projected caps have intersecting Minkowski sums, choose
points from both pairs giving the same output.  Their first coordinates
have the displayed sum relation, and their second coordinates show that
the left side of \eqref{rev:pair-factor-bound} is \(O(\delta)\).
Consequently one member of the second pair is within
\(O(\sqrt\delta)\) of the first member of the first pair, and the other
member is correspondingly close to its partner.  At a fixed output
frequency there are therefore only a bounded number of unordered cap
pairs.  Bounded overlap of the projected sums implies the same property
for sums in the full Fourier space.  Plancherel now yields
\[
 \left\|\left(\sum_\theta V_\theta\right)^2\right\|_2^2
 \lesssim\sum_{\theta,\theta'}\|V_\theta V_{\theta'}\|_2^2
 =\int\left(\sum_\theta|V_\theta|^2\right)^2.
\]
\end{proof}

\begin{proposition}[Thin radial starting estimate]
\label{rev:thin-start}
If the radial support lies in \(H_K(h_0)\), then
\[
 A_r(F)\le C W_R(F),\qquad 1\le r\le R\le K.
\]
The constant is independent of \(K,h_0,r,R\).
\end{proposition}

\begin{proof}
Write \(\alpha=a/h_0\), \(\beta=b/h_0\), and \(\lambda=h/h_0\).
Then \(\lambda=1+O(K^{-1})\), and the support condition gives
\[
 \alpha=\lambda w,\qquad
 \beta=\lambda g(w)+O(C_vR^{-1}).
\]
On the fixed angular region, \(g\) and \(g'\) are uniformly bounded.
Hence
\[
 |\lambda g(\alpha/\lambda)-g(\alpha)|\lesssim K^{-1}\le R^{-1}.
\]
The projection to \((\alpha,\beta)\) lies in a fixed multiple of the
\(R^{-1}\)-neighborhood of the complex graph \(\beta=g(\alpha)\).
Each original fine cap projects to the corresponding curve cap with
angular width \(O(R^{-1/2})\).  Lemma~\ref{rev:curve-biorthogonality}
therefore gives
\begin{equation}
 \|F\|_4^4\lesssim D_R(F).
 \label{rev:thin-reverse}
\end{equation}
The estimate is obtained in the full Fourier space, since bounded
overlap already holds after projection.

For a coarser angular partition
\(\nu\in\mathcal T_{r^{-1/2}}\), assign independent Rademacher signs
\(\epsilon_\nu\), and apply \eqref{rev:thin-reverse} to
\(F^\epsilon=\sum_\nu\epsilon_\nu F_\nu\).  Its fine components are
\(\epsilon_{\nu(\theta)}F_\theta\), with unchanged moduli.  Thus
\[
 \mathbb E\|F^\epsilon\|_4^4\lesssim D_R(F).
\]
Pointwise Jensen's inequality, together with
\(\mathbb E|F^\epsilon|^2=\sum_\nu|F_\nu|^2\), implies
\[
 \int\left(\sum_\nu|F_\nu|^2\right)^2
       \le\mathbb E\|F^\epsilon\|_4^4.
\]
Cauchy--Schwarz on each cube in \eqref{rev:two-scale-energy} bounds
\(A_r\) by the last integral.  Proposition~\ref{prop:diagonal} finishes
the proof.
\end{proof}

\subsection{The large spatial scale estimate}

\begin{proposition}[Large scale starting estimate]
\label{rev:large-start}
For every admissible decomposition,
\begin{equation}
 A_r(F)\le C D_R(F)\le C W_R(F),
                    \qquad \sqrt R\le r\le R.
 \label{rev:large-start-bound}
\end{equation}
\end{proposition}

\begin{proof}
Choose a fixed Schwartz function \(\phi\) whose Fourier transform is
supported in a sufficiently small ball and such that \(|\phi|\ge1\)
on the unit six-dimensional cube.  For a cube \(B\) of side length
\(r\), centered at \(x_B\), set
\(\phi_B(x)=\phi((x-x_B)/r)\).  Then
\[
 \sum_B|\phi_B|^2\lesssim1,\qquad
 \int|\phi_B|^2\lesssim r^6.
\]
Multiplication by \(\phi_B\) expands a Fourier support by
\(O(r^{-1})\).  Since \(r^{-1}\le R^{-1/2}\), the expanded fine caps
have bounded overlap.  For completeness, on the fixed annulus in
\((a,h)\), the map \((a,h)\mapsto a/h\) is uniformly Lipschitz.
An expansion of size \(O(r^{-1})\) therefore enlarges the angular
region by at most \(O(R^{-1/2})\), while the angular centers have that
spacing.  The support of \(\widehat\phi\) can be chosen small enough
that the expanded radial annulus still stays away from zero.

For each coarse group \(\nu\), Plancherel and this bounded overlap give
\[
 \int_B|F_\nu|^2
 \le\|\phi_BF_\nu\|_2^2
 \lesssim\sum_{\theta\subset\nu}\|\phi_BF_\theta\|_2^2.
\]
Sum over \(\nu\).  Cauchy--Schwarz and the integral bound for
\(|\phi_B|^2\) yield
\[
 |B|^{-1}\left(\int_B\sum_\nu|F_\nu|^2\right)^2
       \lesssim\int|\phi_B|^2G_R^2.
\]
Summing over \(B\) proves the first inequality in
\eqref{rev:large-start-bound}; the second is
Proposition~\ref{prop:diagonal}.
\end{proof}

\subsection{Exact complex rescaling}

Let \(S_K(r,R)\) be the least constant such that
\begin{equation}
 A_r(F)\le S_K(r,R)W_R(F)
 \label{rev:definition-S}
\end{equation}
for every \(g\in\mathcal G\), every disk \(H_K(h_0)\), and every
admissible nested decomposition with the fixed cap enlargement \(C_*\)
and the fixed vertical thickness constant \(C_v\), with \(H\)
replaced by \(H_K(h_0)\). These disks all lie in one fixed compact
annulus. To see that \(S_K(r,R)\) is finite, observe that there
are \(O(R)\) fine squares, so pointwise Cauchy--Schwarz in each coarse
group gives \(A_r\lesssim R^2D_R\), and
Proposition~\ref{prop:diagonal} then gives
\(S_K(r,R)\lesssim R^2\).  The two starting estimates state that
\begin{equation}
 S_K(r,R)\le C_b
 \quad\text{if either }R\le K\text{ or }r\ge\sqrt R.
 \label{rev:starting-constants}
\end{equation}

For \(\tau\in\mathcal T_s\), write \(w_0=w_\tau\) and define the
complex linear map
\begin{equation}
 L_{w_0,s}(a,b,h)=
 \left(
 \frac{a-w_0h}{s},\quad
 \frac{b-g'(w_0)a+[w_0g'(w_0)-g(w_0)]h}{s^2},\quad h
 \right),
 \label{rev:linear-rescaling}
\end{equation}
and the new function
\[
 g_s(u)=\frac{g(w_0+su)-g(w_0)-su g'(w_0)}{s^2}.
\]
We have
\(g_s(0)=g_s'(0)=0\) and
\(g_s''(u)=g''(w_0+su)\).  If \(s\le1/2\), then
\(w_0+sD(0,100)\subset D(0,100)\).  If \(s=1\), the only parent is
\(Q_0\), with center zero.  Hence the class \(\mathcal G\) is closed
under all rescalings used below.  The angular transformation
\(u=(w-w_0)/s\) maps the dyadic subtree of \(\tau\) to the dyadic tree
of \(Q_0\), including the fixed dilations \(C_*\theta\).

\begin{lemma}[Thickness and physical boxes under rescaling]
\label{rev:rescaling-properties}
Under \eqref{rev:linear-rescaling},
\begin{equation}
 b_{\rm new}-h g_s(a_{\rm new}/h)
       =s^{-2}[b-hg(a/h)].
 \label{rev:exact-vertical-error}
\end{equation}
Thus a vertical thickness \(C_v/R\) becomes precisely
\(C_v/(s^2R)\), with the same \(C_v\), and the radial disk
\(H_K(h_0)\) is unchanged.  Moreover,
\begin{equation}
 |\det_{\R}L_{w_0,s}|=s^{-6}.
 \label{rev:real-jacobian}
\end{equation}
For \(x=L_{w_0,s}^{T}y\), the box \(U_{\tau,r_2}\) becomes a
standard six-dimensional cube of side length \(s^2r_2\).  A subcap
\(\tau'\subset\tau\) of width \(s\sigma\) has its box
\(U_{\tau',R}\) mapped to the envelope box of width \(\sigma\) and
parameter \(s^2R\) for \(g_s\).  The associated tilings are preserved.
\end{lemma}

\begin{proof}
Substitution proves \eqref{rev:exact-vertical-error}, and the complex
determinant of \(L_{w_0,s}\) is \(s^{-3}\), proving
\eqref{rev:real-jacobian}.  For \(w=w_0+su\), direct calculation gives
\[
 L_{w_0,s}c_g(w)=c_{g_s}(u),\qquad
 L_{w_0,s}c'_g(w)=s^{-1}c'_{g_s}(u),\qquad
 L_{w_0,s}e_2=s^{-2}e_2.
\]
Here the superscript \(T\) denotes the transpose for the complex
bilinear pairing, so \(x\cdot v=y\cdot L_{w_0,s}v\).  The three
complex physical coordinates therefore transform by factors
\(1,s,s^2\).  The lengths \((Rs^2\sigma^2,Rs\sigma,R)\) become
\((s^2R\sigma^2,s^2R\sigma,s^2R)\), as asserted.  At the center of
the parent, \(g_s(0)=g_s'(0)=0\), and the frame is a permutation of
the coordinate frame.  The image of \(U_{\tau,r_2}\) is consequently
a standard cube.  Defining the tilings by their frame matrices as above
shows that their integer lattices transform to the corresponding
integer lattices.
\end{proof}

If \(\widetilde F(y)=F(L_{w_0,s}^{T}y)\), then \(dx=s^{-6}dy\).
In particular each energy term transforms according to
\begin{equation}
 |U|^{-1}\left(\int_U H\right)^2
 =s^{-6}|\widetilde U|^{-1}
             \left(\int_{\widetilde U}\widetilde H\right)^2.
 \label{rev:energy-jacobian}
\end{equation}
The same factor occurs on both sides of an application of
\eqref{rev:definition-S}; there is no additional power of \(s\).

\begin{proposition}[Two-scale recurrence]
\label{rev:two-scale-recurrence}
For powers of four \(1\le r_1\le r_2\le r_3\),
\begin{equation}
 S_K(r_1,r_3)
 \le C\log(2r_2)S_K(r_1,r_2)
       \max_{\substack{r_2^{-1/2}\le s\le1\\s\text{ dyadic}}}
             S_K(s^2r_2,s^2r_3).
 \label{rev:recurrence}
\end{equation}
\end{proposition}

\begin{proof}
Start with an admissible fine decomposition at scale \(r_3\), and
group it to angular width \(r_2^{-1/2}\).  Its vertical thickness is
at most \(C_v/r_2\), and its grouped supports remain in the allowed
fixed dilations.  Apply \(S_K(r_1,r_2)\).  The contribution of a parent
\(\tau\in\mathcal T_s\) to the resulting right side is
\begin{equation}
 \sum_{U\parallel U_{\tau,r_2}}|U|^{-1}
 \left(\int_U
  \sum_{\substack{\theta_2\subset\tau\\d(\theta_2)=r_2^{-1/2}}}
           |F_{\theta_2}|^2\right)^2.
 \label{rev:intermediate-energy}
\end{equation}
Rescale \(F_\tau\) by \(L_{w_\tau,s}\).  Its fine support has
parameter \(s^2r_3\), its radial disk is the same, and its grouped
angular scale is \((s^2r_2)^{-1/2}\).  By
Lemma~\ref{rev:rescaling-properties} and
\eqref{rev:energy-jacobian}, \eqref{rev:intermediate-energy} is
\(s^{-6}\) times the new \(A_{s^2r_2}\).  Apply
\(S_K(s^2r_2,s^2r_3)\) and pull the resulting envelope terms back.
The Jacobian factor cancels, and the terms are exactly the original
envelope terms belonging to subcaps \(\tau'\subset\tau\) with
\(r_3^{-1/2}\le d(\tau')\le s\).

Each final dyadic subcap has only one parent at a fixed intermediate
scale.  There are \(O(\log(2r_2))\) intermediate scales.  Counting these
parents and taking the maximum of the rescaled constants proves
\eqref{rev:recurrence}.
\end{proof}

All support constants in this recurrence are fixed.  The error identity
\eqref{rev:exact-vertical-error} preserves \(C_v\) exactly, and coarse
grouping preserves \(C_*\).  The diagonal filters and the local
\(L^2\) cutoffs have already been eliminated in the corresponding
energy inequalities.  Each application of the recurrence therefore
takes the original grouped cap functions as its input, with the same
vertical thickness and angular enlargement constants.

\subsection{Induction on the ratio of scales}

\begin{proposition}
\label{rev:ratio-induction}
For every \(\gamma>0\), there is a fixed \(K=K(\gamma)\), which may be
taken to be a power of sixteen, such that
\begin{equation}
 S_K(r,R)\le C_\gamma(R/r)^\gamma,
                    \qquad 1\le r\le R.
 \label{rev:ratio-bound}
\end{equation}
\end{proposition}

\begin{proof}
Choose \(K\ge K_H\) below and induct on the discrete ratio \(q=R/r\).
If \(r\ge\sqrt R\), \eqref{rev:starting-constants} applies.  If
\(q\le\sqrt K\) and \(r<\sqrt R\), then
\(\sqrt R<R/r\le\sqrt K\), so \(R<K\), and the same starting
estimate applies.  These are the base cases.

Now suppose \(q>\sqrt K\) and \(r\le\sqrt R\).  If
\(r\le\sqrt K\), choose \(r_2=\sqrt K\,r\).  This is a power of
four, satisfies \(r_2\le K\), and is at most \(R\).  The recurrence,
the thin starting estimate, and induction at ratio \(q/\sqrt K\)
give
\[
 S_K(r,R)
 \le CC_b\log(2K)C_\gamma
             \left(\frac{R}{\sqrt K\,r}\right)^\gamma.
\]
Choose \(K\) so that
\(CC_b\log(2K)K^{-\gamma/2}\le1\).

If \(r>\sqrt K\), choose \(r_2=r^2\le R\).  The large scale starting
estimate and the recurrence yield
\[
 S_K(r,R)
 \le CC_b\log(2r)C_\gamma
                    \left(\frac{R}{r^2}\right)^\gamma.
\]
Increasing \(K\) if necessary ensures
\(CC_b\log(2r)r^{-\gamma}\le1\) for every \(r\ge\sqrt K\).
The induction closes in both cases.  The chosen \(K\) depends on
\(\gamma\) and fixed model constants, and remains fixed as \(R\)
tends to infinity.
\end{proof}

\subsection{Completion of the reverse square function estimate}

\begin{proof}[Proof of Theorem~\ref{thm:reverse}]
First suppose that the radial support lies in a disk
\(H_K(h_0)\), with \(K\) chosen in
Proposition~\ref{rev:ratio-induction}.  Since \(\widehat F\) is
supported in a fixed bounded frequency region, choose a Schwartz kernel
\(\kappa\) whose Fourier transform equals one on that region.  The
identity \(F=\kappa*F\) and Cauchy--Schwarz give
\[
 |F|^2\le\|\kappa\|_1\,(|\kappa|*|F|^2).
\]
Apply the localization argument of
Lemma~\ref{rev:tiling-localization} at unit scale to
\(H=|F|^2\).  This proves
\begin{equation}
 \|F\|_4^4\lesssim A_1(F).
 \label{rev:unit-localization}
\end{equation}
For the opposite end of the argument, put
\(H_\tau=\sum_{\theta\subset\tau}|F_\theta|^2\).  Cauchy--Schwarz
on each envelope box gives
\[
 |U|^{-1}\left(\int_U H_\tau\right)^2\le\int_U H_\tau^2.
\]
At one angular scale the groups are disjoint as index sets, so
\(\sum_\tau H_\tau^2\le G_R^2\).  Summing over the tilings and the
dyadic scales yields
\begin{equation}
 W_R(F)\lesssim\log(2R)D_R(F).
 \label{rev:envelope-upper-bound}
\end{equation}
Combining \eqref{rev:unit-localization},
\eqref{rev:ratio-bound}, and \eqref{rev:envelope-upper-bound},
\[
 \|F\|_4^4\lesssim_\gamma R^\gamma\log(2R)D_R(F).
\]
Choose \(\gamma\) sufficiently small in terms of the desired
\(\eps\), absorb the logarithm into another small power, and take
fourth roots.  This proves \eqref{rev:main-estimate} for thin radial
support.

To remove the restriction, cover the fixed compact radial set \(H\) by
\(O(K^2)\) disks of radius \(K^{-1}\), and take a smooth partition
\(\sum_j\chi_j(h)=1\) on \(H\), subordinate to these disks.  It can
be chosen so that each \(\chi_j\) is a translate and dilation of a
function from a bounded family of smooth compactly supported functions.
Consequently its inverse Fourier transform in the two real radial
coordinates has uniformly bounded \(L^1\) norm.  Put
\[
 F_j=\chi_j(D_h)F,\qquad
 F_{j,\theta}=\chi_j(D_h)F_\theta.
\]
These are admissible thin radial decompositions.  Minkowski's inequality
in \(\ell^2\), followed by the \(L^1\) convolution bound, gives
\[
 \left\|\left(\sum_\theta|F_{j,\theta}|^2\right)^{1/2}\right\|_4
 \lesssim
 \left\|\left(\sum_\theta|F_\theta|^2\right)^{1/2}\right\|_4.
\]
Apply the thin estimate to each \(F_j\) and sum by the triangle
inequality.  The number of pieces depends on \(K(\eps)\), but not on
\(R\), and is absorbed into \(C_\eps\).  This completes the proof.
\end{proof}

\section{The propagation square function}
\label{sec:propagation}

We work with the real Fourier pairing
\[
 \langle x,\zeta\rangle=\operatorname{Re}(x_1\zeta_1+x_2\zeta_2),
 \qquad x,\zeta\in\C^2.
\]
In normalized frequency variables write \(\zeta=(a,h)=(hw,h)\).
The normalized radial support lies in a fixed compact set
\(K\Subset\C\setminus\{0\}\), and the angular support is compactly
contained in \(\operatorname{int}Q_0\).
We use the phase class \eqref{rev:class}; its larger holomorphic
domain gives uniform higher derivative bounds on the supports.
Affine terms in \(g\) give spatial translations at each time.

For the radial reduction, take a fixed smooth partition of unity on
\(K\) with supports in compact disks \(K_i\). Choose fixed
\(\lambda_i>0\) so that \(\lambda_i^{-1}K_i\) lies in a compact
\(H_i\subset\{1/2<|h|<2\}\). On the \(i\)-th piece the frequency
change \(\zeta=\lambda_i\eta\) preserves the angular tree and replaces
\((x,t)\) by \((\lambda_i x,\lambda_i t)\), since
\(\phi_g(\lambda_i\eta)=\lambda_i\phi_g(\eta)\).
The transformed time disk is \(\lambda_i D\). The fourth power of
the spacetime norm has the factor \(\lambda_i^{-6}\), and that of
\(f(\,\cdot\,/\lambda_i)\) has the factor \(\lambda_i^4\).
Both are fixed. For a square function the contributions of the
radial pieces are combined by the triangle inequality in \(\ell^2\)
and \(L^4\). We may thus use \(K=H\) in the analysis below.
Section~\ref{sec:normalization} treats general compact angular supports.

Set
\[
 \phi_g(a,h)=h g(a/h),\qquad
 U_g(t)f(x)=(2\pi)^{-4}\int_{\C^2}
 e^{i\operatorname{Re}(x_1a+x_2h-t\phi_g(a,h))}
 \widehat f(a,h)\,dA(a)\,dA(h),
\]
where the frequency support is restricted to the chart just described.
Here and below \(dA\) denotes planar Lebesgue measure. For each
original scale \(R\ge2\), choose the power of four \(L\) with
\[
 L\le R<4L.
\]
Let \(P_{\theta,R}\) be a smooth angular decomposition of the
annular cutoff, indexed by the fine dyadic squares
\(\theta\in\mathcal T_{L^{-1/2}}\) of Section~\ref{sec:reverse}.
Its symbol has the form \(p_{\theta,R}(\zeta/R)\), where the
normalized radial support is in \(K\) and the angular support is in
\(C_*\theta\). We require uniform bounds on the derivatives of
\(p_{\theta,R}(w_\theta h+L^{-1/2}u,h)\) in \((u,h)\).
One can obtain these symbols by multiplying the normalized cutoff
by an angular partition of unity from translates and dilates of
a fixed bump, supported in the tripled squares. The angular width
is \(L^{-1/2}\asymp R^{-1/2}\).
Write \(P_\theta\) for the normalized multiplier of symbol
\(p_{\theta,R}(\eta)\). All coarse groups are nested parents in the
same dyadic tree. After the frequency change \(\zeta=R\eta\), the
target time set is \(RD\), contained in
\(\{|t|\le C_D L\}\) for \(C_D=4(1+\sup_{t\in D}|t|)\).

\begin{theorem}[Propagation square function]
\label{thm:propagation}
For every fixed bounded disk \(D\subset\C\),
\begin{equation}
 \left\|
 \left(\sum_\theta|U_g(t)P_{\theta,R}f|^2\right)^{1/2}
 \right\|_{L^4(\C^2\times D)}
 \le C\,[\log(2+R)]^{1/2}\|f\|_{L^4(\C^2)}.
 \label{eq:propagation-square}
\end{equation}
The constant is uniform over the normalized phase class and over cutoff
families with fixed support and symbol bounds.
\end{theorem}

The proof uses Proposition~\ref{prop:diagonal}, but does not use the
reverse square function estimate.  We first establish the required
estimate for the initial angular decomposition.

\subsection{The initial angular square function}

\begin{lemma}[Equal-scale frequency blocks]
\label{lemma:equal-scale-blocks}
Let \(0<\delta\le1\), and let \(T_j\) be smooth Fourier multipliers on
\(\R^4\).  Suppose that each symbol is supported in a ball of radius
\(C_0\delta\), that every cube of side \(\delta\) contains at most
\(C_0\) support centers, and that the symbols have uniform derivatives
after dilation by \(\delta\).  Then
\begin{equation}
 \left\|\left(\sum_j|T_j f|^2\right)^{1/2}\right\|_4
 \le C\|f\|_4.
 \label{eq:equal-scale-blocks}
\end{equation}
Only a fixed finite number of the normalized symbol bounds is needed.
\end{lemma}

\begin{proof}
We first prove the assertion for translates of one symbol on the unit
lattice.  Let \(\psi\in C_c^\infty(\R^4)\), put
\(L=\check\psi\), and define
\[
 \widehat{\Delta_kf}(\xi)=\psi(\xi-k)\widehat f(\xi),
 \qquad k\in\mathbb Z^4.
\]
For fixed \(x\), the values
\[
 \Delta_kf(x)=\int_{\R^4}e^{ik\cdot y}L(y)f(x-y)\,dy
\]
are, up to the fixed Fourier normalization, the Fourier coefficients of
the periodic function
\[
 G_x(y)=\sum_{n\in\mathbb Z^4}
 L(y+2\pi n)f(x-y-2\pi n),\qquad y\in[0,2\pi]^4.
\]
Since \(L\) is Schwartz,
\[
 \sup_{y\in[0,2\pi]^4}\sum_n|L(y+2\pi n)|<\infty.
\]
Parseval's identity and Cauchy--Schwarz in the summation over \(n\)
give
\[
 \sum_k|\Delta_kf(x)|^2
 \le C\int_{\R^4}|L(y)|\,|f(x-y)|^2\,dy.
\]
Taking the \(L^2\) norm of this inequality and applying Young's
inequality proves \eqref{eq:equal-scale-blocks} for these multipliers.
Dilation proves the corresponding statement for a lattice of mesh
\(\delta\).

For the stated symbol family, assign each support center to a lattice
cube of side \(\delta\).  There are only boundedly many assigned
symbols per cube.  Choose a fixed enlarged cube and a fixed cutoff
equal to one on the supports of the assigned normalized symbols.
Expand each normalized symbol in a Fourier series in that cube.
The coefficients satisfy
\[
 |c_{j,m}|\le C_N(1+|m|)^{-N}
\]
uniformly in \(j\).  A Fourier-series term is a lattice projection
followed by a translation common to all lattice cubes and multiplication
by a constant of modulus one.  Minkowski's inequality, the bounded
number of assignments per cube, and the summability of the coefficients
reduce the general case to the lattice case.
\end{proof}

\begin{lemma}[Initial angular square function]
\label{lemma:initial-square}
Let \(P_\theta\) be a smooth angular decomposition of width
\(0<\delta\le1\), with normalized radial support \(h\in K\).
Then
\begin{equation}
 \int_{\C^2}\left(\sum_\theta|P_\theta f|^2\right)^2
 \le C\log(2/\delta)\,\|f\|_4^4.
 \label{eq:initial-square}
\end{equation}
The constant is uniform for cutoff families with the support and symbol
bounds specified above.
\end{lemma}

\begin{proof}
If \(\delta\ge1/2\), only boundedly many angular pieces occur, and
their uniformly integrable kernels prove the assertion directly.
We may therefore assume \(\delta<1/2\).
Write \(f_\theta=P_\theta f\).  We first consider two angular regions
\(\Gamma_1,\Gamma_2\) separated by a fixed positive distance.  If
\(\theta_i\subset\Gamma_i\) have centers \(w_i\), then
\( |w_1-w_2|\ge c>0\).
Subdivide the complex radial variable \(h\) into smooth squares of side
\(\delta\), and write
\[
 f_{\theta_i}=\sum_\kappa f_{\theta_i,\kappa}.
\]
Each resulting frequency block has diameter \(O(\delta)\) in
\(\C^2\).  For fixed \(\theta_1,\theta_2\), the map
\begin{equation}
 (h_1,h_2)\longmapsto
 h_1(w_1,1)+h_2(w_2,1)
 \label{eq:complex-radial-sum-map}
\end{equation}
is a complex linear isomorphism.  Its complex determinant is
\(w_1-w_2\), and its inverse is uniformly bounded.  Thus the Fourier
supports of
\(f_{\theta_1,\kappa_1}f_{\theta_2,\kappa_2}\), as the radial squares
vary, have bounded overlap.  Plancherel's identity yields
\[
 \|f_{\theta_1}f_{\theta_2}\|_2^2
 \le C\sum_{\kappa_1,\kappa_2}
 \|f_{\theta_1,\kappa_1}f_{\theta_2,\kappa_2}\|_2^2.
\]
The determinant in \eqref{eq:complex-radial-sum-map} accounts for both
real dimensions of the radial variable.

The centers of all blocks \((\theta,\kappa)\) have bounded
multiplicity at scale \(\delta\): different radial squares are
separated in the \(h\) coordinate, and, within one radial square,
\(|h|\) is bounded below, so separated angular centers give separated
\(a\) coordinates.  Their normalized symbols have uniform derivatives.
Lemma~\ref{lemma:equal-scale-blocks}, followed by H\"older's inequality,
therefore gives
\begin{align}
 &\int
 \left(\sum_{\theta\subset\Gamma_1}|f_\theta|^2\right)
 \left(\sum_{\theta'\subset\Gamma_2}|f_{\theta'}|^2\right)
 \nonumber\\
 &\qquad\le C
 \left\|\left(\sum_{\theta\subset\Gamma_1,\kappa}
 |f_{\theta,\kappa}|^2\right)^{1/2}\right\|_4^2
 \left\|\left(\sum_{\theta'\subset\Gamma_2,\kappa'}
 |f_{\theta',\kappa'}|^2\right)^{1/2}\right\|_4^2
 \nonumber\\
 &\qquad\le C\|P_{\Gamma_1}f\|_4^2\|P_{\Gamma_2}f\|_4^2.
 \label{eq:transverse-initial-square}
\end{align}
Here \(P_{\Gamma_i}\) is a smooth enlarged angular cutoff equal to
one on every fine support assigned to \(\Gamma_i\).

We now perform a Whitney decomposition in the two real angular
coordinates.  Pairs whose fine supports are at distance \(O(\delta)\)
are assigned to the near-diagonal part.  All other pairs are grouped
at dyadic separation scales \(\nu\), \(\delta\lesssim\nu\lesssim1\),
into pairs of angular boxes of diameter \(O(\nu)\) and separation
comparable to \(\nu\).  A fixed subdivision, if necessary, ensures
that the original fine supports in a paired pair of boxes remain
separated by \(c\nu\).  The enlarged auxiliary cutoffs
\(P_\Gamma\) need not be disjoint; they have bounded overlap at each
scale.  Transversality is applied to the original fine supports, not
to an arbitrarily enlarged support of \(P_\Gamma\).

For a pair at scale \(\nu\), the complex linear change
\[
 a'=\nu^{-1}(a-w_0h),\qquad h'=h
\]
reduces the angular separation to unit size.  The fine angular width
becomes \(\delta/\nu\), while the radial support remains in \(K\).
The spatial Jacobian occurs identically on the two sides of
\eqref{eq:transverse-initial-square}, so that estimate has the same
constant at every scale.

At each fixed scale we also have
\begin{equation}
 \sum_\Gamma\|P_\Gamma f\|_4^4\le C\|f\|_4^4.
 \label{eq:coarse-l4-sum}
\end{equation}
Indeed, bounded frequency overlap gives the
\(L^2\to L^2(\ell^2)\) bound.  In the coordinates
\(a-w_\Gamma h=\nu u\), the multiplier symbols have fixed compact
support and uniform derivatives.  Their kernels consequently have
uniform \(L^1\) norms, giving the
\(L^\infty\to L^\infty(\ell^\infty)\) bound.  Interpolation proves
\eqref{eq:coarse-l4-sum}.
Each coarse box has only boundedly many Whitney partners.
Applying Cauchy--Schwarz to the sum of
\(\|P_{\Gamma_1}f\|_4^2\|P_{\Gamma_2}f\|_4^2\) and using
\eqref{eq:coarse-l4-sum} bounds each separation scale by
\(C\|f\|_4^4\).  The near-diagonal part has the same bound, since
each fine support has only boundedly many neighbors.  Summing the
\(O(\log(2/\delta))\) scales proves \eqref{eq:initial-square}.
\end{proof}

\subsection{Single-sector propagation kernels}

Use normalized frequencies and put \(\delta=L^{-1/2}\).
For a fine angular center \(w_\theta\), put
\[
 v_\theta=
 \bigl(g'(w_\theta),\ g(w_\theta)-w_\theta g'(w_\theta)\bigr).
\]

\begin{lemma}[Single-sector kernel]
\label{lemma:propagation-kernel}
Let \(f_\theta=P_\theta f\).  There is a kernel \(K_{\theta,t}\) such
that
\[
 U_g(t)f_\theta(x)
 =(K_{\theta,t}*f_\theta)(x-tv_\theta).
\]
For every fixed \(N\), some fixed integer \(M_N\) satisfies
\begin{equation}
 |K_{\theta,t}(z)|
 \le C_N\left(1+\frac{|t|}{L}\right)^{M_N}
 L^{-1}
 \left(1+\frac{|z_1|}{\sqrt L}
              +|z_2+w_\theta z_1|\right)^{-N}.
 \label{eq:single-sector-kernel}
\end{equation}
In particular, for \(|t|\le C_0L\) with fixed \(C_0\),
\begin{equation}
 |U_g(t)f_\theta(x)|^2
 \le C(L_\theta*|f_\theta|^2)(x-tv_\theta),
 \label{eq:positive-propagation-kernel}
\end{equation}
where \(L_\theta\ge0\) has uniformly bounded integral and has widths
\(\sqrt L\) and \(1\) in the complex coordinates
\((z_1,z_2+w_\theta z_1)\).  For arbitrary \(t\), the right-hand
side may be multiplied by a fixed power of \(1+|t|/L\).
\end{lemma}

\begin{proof}
Use a slightly enlarged smooth cutoff equal to one on the support of
\(\widehat f_\theta\), and write
\(a=w_\theta h+\delta u\).  Taylor's formula gives
\begin{align*}
 \phi_g(a,h)-v_\theta\cdot(a,h)
 &=h\bigl[g(w_\theta+\delta u/h)-g(w_\theta)
                 -g'(w_\theta)\delta u/h\bigr]\\
 &=\delta^2 B_{\theta,\delta}(u,h).
\end{align*}
Every fixed derivative of \(B_{\theta,\delta}\) is uniformly bounded.
After this normalization the remaining oscillatory factor has the
form \(e^{-i\operatorname{Re}((t/L)B_{\theta,\delta})}\), whose
fixed-order derivatives grow at most polynomially in \(1+|t|/L\).
In the variables \((u,h)\) the inverse Fourier phase is
\(\operatorname{Re}(\delta z_1u+(z_2+w_\theta z_1)h)\).
Integrating by parts in these variables proves
\eqref{eq:single-sector-kernel}.  The real Jacobian of
\((u,h)\mapsto(w_\theta h+\delta u,h)\) is
\(\delta^2=L^{-1}\), which gives the prefactor in that estimate.
For every fixed moment order \(N\), we may take an even envelope
\(L_\theta\) with uniformly bounded integral against
\[
 \left(1+\frac{|u_1|}{\sqrt L}+|u_2+w_\theta u_1|\right)^N .
\]
Indeed, take the decay order in \eqref{eq:single-sector-kernel} larger
than \(N+4\) and remove its time factor. Cauchy--Schwarz in the
convolution gives \eqref{eq:positive-propagation-kernel}, with a factor
\((1+|t|/L)^M\) for arbitrary time and some fixed \(M\).
\end{proof}

\subsection{Transfer of wave-envelope energy to the initial data}

For a parent \(\tau\) of angular width \(L^{-1/2}\le s\le1\), use
the complex coordinates
\[
 q_1=x_1-tg'(w_\tau),\qquad
 q_2=x_2+w_\tau x_1-tg(w_\tau).
\]
In the tiling \(U\parallel U_{\tau,L}\), the widths in
\((t,q_1,q_2)\) are \(L,Ls,Ls^2\). Write
\((t_U,a_U,b_U)\) for the center of \(U\), with the time centers
\(t_U=Lk\), \(k\in\mathbb Z^2\), identifying a complex coordinate with
two real coordinates. Let \(V=V_{\tau,U}\) have widths \(Ls,Ls^2\)
about \((a_U,b_U)\) in the coordinates \((y_1,y_2+w_\tau y_1)\).
The linear shears have real determinant of modulus one. Hence
\begin{equation}
 |V|\asymp L^4s^6,\qquad |U|\asymp L^2|V|.
 \label{eq:propagation-box-volumes}
\end{equation}
For each fixed \(k\), the spatial boxes \(V\) form a tiling.

For \(\theta\subset\tau\), Taylor's formula gives
\begin{align}
 g'(w_\theta)-g'(w_\tau)&=O(s),\label{eq:velocity-first}\\
 g(w_\theta)+(w_\tau-w_\theta)g'(w_\theta)-g(w_\tau)
 &=O(s^2).\label{eq:velocity-second}
\end{align}
Define the scaled distances
\[
 d_{U,t}(x)=\frac{|q_1-a_U|}{Ls}+\frac{|q_2-b_U|}{Ls^2},
 \qquad
 d_V(y)=\frac{|y_1-a_U|}{Ls}
       +\frac{|y_2+w_\tau y_1-b_U|}{Ls^2}.
\]
At \(x=y+tv_\theta+u\), the differences between \(q_1,q_2\) and
\(y_1,y_2+w_\tau y_1\) are respectively \(u_1,u_2+w_\tau u_1\) plus
\(t\) times the two terms in \eqref{eq:velocity-first}--\eqref{eq:velocity-second}.
Since \(s\ge L^{-1/2}\) and \(|w_\tau-w_\theta|\lesssim s\),
\[
 \frac{|u_1|}{Ls}+\frac{|u_2+w_\tau u_1|}{Ls^2}
 \lesssim d_\theta(u),\qquad
 d_\theta(u)=\frac{|u_1|}{\sqrt L}+|u_2+w_\theta u_1|.
\]
The triangle inequality now yields
\[
 d_V(y)\lesssim d_{U,t}(y+tv_\theta+u)+d_\theta(u)+|t|/L .
\]
Fix \(N>6\) and let \(w_V(y)=(1+d_V(y))^{-N}\).
The moment bound in Lemma~\ref{lemma:propagation-kernel} gives
\[
 \begin{aligned}
 \int L_\theta(u)(1+d_{U,t}(y+tv_\theta+u))^{-N}\,du
 &\lesssim (1+|t|/L)^N w_V(y)
       \int L_\theta(u)(1+d_\theta(u))^N\,du\\
 &\lesssim (1+|t|/L)^N w_V(y).
 \end{aligned}
\]
In particular, for \(H_\tau=\sum_{\theta\subset\tau}|f_\theta|^2\),
\[
 \int_{U\cap\{|t|\le C_D L\}}\sum_{\theta\subset\tau}
      |U_g(t)f_\theta(x)|^2\,dx\,dA(t)
 \lesssim L^2\int w_V(y)H_\tau(y)\,dy.
\]
Indeed, on each spatial section of \(U\) the indicator is bounded
by a constant times \((1+d_{U,t}(x))^{-N}\).
Apply \eqref{eq:positive-propagation-kernel} with \(x=y+tv_\theta+u\)
and integrate in \(x,t\).

\begin{lemma}[Energy transfer with band-limited time cutoff]
\label{lemma:propagation-energy-transfer}
Choose \(\chi\in\mathcal S(\C)\) with compactly supported Fourier
transform, and put \(F_\theta(x,t)=\chi(t/L)U_g(t)f_\theta(x)\).
For every coarse \(\tau\),
\begin{equation}
 \sum_{U\parallel U_{\tau,L}}|U|^{-1}
 \left(\int w_U\sum_{\theta\subset\tau}|F_\theta|^2\right)^2
 \lesssim L^2\int_{\C^2}H_\tau^2,
 \label{eq:propagation-energy-transfer}
\end{equation}
where
\[
 w_U(x,t)=(1+|t-t_U|/L)^{-20}(1+d_{U,t}(x))^{-N}.
\]
The sum includes all time translates.
\end{lemma}

\begin{proof}
Use the preceding weighted kernel bound in
\eqref{eq:positive-propagation-kernel}, with its time growth factor
\((1+|t|/L)^M\). On \(t/L\in j+[0,1)^2\), Schwartz decay gives
\(|\chi(t/L)|^2(1+|t|/L)^{M+N}\lesssim(1+|j|)^{-20}\).
The time factor in \(w_U\) is bounded by a constant times
\((1+|j-k|)^{-20}\). Integrating in time, each grid cell has area
\(L^2\), so
\[
 \begin{aligned}
 \int w_U\sum_{\theta\subset\tau}|F_\theta|^2
 &\lesssim L^2d_k\int w_VH_\tau,\\
 d_k=\sum_{j\in\mathbb Z^2}(1+|j|)^{-20}(1+|j-k|)^{-20}
 &\lesssim(1+|k|)^{-20}.
 \end{aligned}
\]
For the last bound split the sum into \(|j|\ge|k|/2\) and
\(|j-k|\ge|k|/2\).
Since \(\int w_V\lesssim|V|\), weighted Cauchy--Schwarz gives
\[
 |V|^{-1}\left(\int w_VH_\tau\right)^2\lesssim\int w_VH_\tau^2.
\]
At each fixed \(k\) the \(V\)-weights sum to a bounded function.
This fact, \eqref{eq:propagation-box-volumes}, and
\(\sum_kd_k^2<\infty\) prove \eqref{eq:propagation-energy-transfer}.
\end{proof}

\subsection{Proof of Theorem~\ref{thm:propagation}}

\begin{proof}
Keep the frequency normalized and write \(f_\theta=P_\theta f\).
Choose the cutoff of Lemma~\ref{lemma:propagation-energy-transfer}
with \(\supp\widehat\chi\subset\{|b|\le C_v\}\) and
\(|\chi|\ge1\) on \(\{|u|\le C_D\}\).
To make this choice, dilate a band-limited Schwartz function
nonzero at the origin and multiply by a fixed constant.
Use the physical coordinates \((x_1,-t,x_2)\) paired with
\((a,b,h)\). Then
\[
 \widehat{F_\theta}(a,b,h)
   =L^2\widehat f_\theta(a,h)\,
          \widehat\chi\bigl(L(\phi_g(a,h)-b)\bigr).
\]
Thus the vertical thickness is at most \(C_v/L\), and the angular
and radial supports have not changed. For Schwartz data,
\(F_\theta\) is Schwartz: integrations by parts in the smooth
compact frequency support give spatial decay with polynomial
time growth, and \(\chi(t/L)\) absorbs each such power.
Proposition~\ref{prop:diagonal} applies. The weights are bounded
below on their respective boxes, and Lemma~\ref{lemma:propagation-energy-transfer}
gives
\begin{align*}
 \int_{\C^2\times\C}
       \left(\sum_\theta|F_\theta|^2\right)^2
 &\lesssim \sum_s\sum_\tau
       \sum_{U\parallel U_{\tau,L}}|U|^{-1}
       \left(\int w_U
                   \sum_{\theta\subset\tau}|F_\theta|^2\right)^2\\
 &\lesssim L^2\sum_s\sum_\tau\int H_\tau^2.
\end{align*}
At each scale the \(\tau\)-groups partition the indices \(\theta\),
so \(\sum_\tau H_\tau^2\le(\sum_\theta|f_\theta|^2)^2\).
There are \(O(\log(2+L))\) scales. Use Lemma~\ref{lemma:initial-square}
with angular width \(L^{-1/2}\) to obtain the whole-time estimate
\begin{equation}
 \int_{\C^2\times\C}
 \left(\sum_\theta
   |\chi(t/L)U_g(t)P_\theta f|^2\right)^2
 \lesssim L^2[\log(2+L)]^2\|f\|_4^4.
 \label{eq:propagation-weighted-long-time}
\end{equation}

For the original input at scale \(R\), put \(F(y)=f(y/R)\).
Then \(\|F\|_4^4=R^4\|f\|_4^4\) and, by homogeneity and the
definition of the normalized multipliers,
\[
 U_g(t)P_{\theta,R}f(x)=U_g(Rt)P_\theta F(Rx).
\]
The change \(y=Rx,\ t'=Rt\) has inverse spacetime Jacobian \(R^{-6}\).
On \(t'\in RD\), \(|\chi(t'/L)|\ge1\). Applying
\eqref{eq:propagation-weighted-long-time} to \(F\) now gives
the fourth power bound with factor
\(R^{-6}L^2R^4=(L/R)^2\le1\) and logarithm \(\log(2+L)\le\log(2+R)\).
Taking fourth roots proves \eqref{eq:propagation-square}.
\end{proof}

\section{Uniform local smoothing for nondegenerate holomorphic phases}
\label{sec:normalization}

The preceding estimates were proved for a normalized phase whose
second derivative is close to \(2\) on a fixed larger disk.  We now
record the uniform change of variables which removes this normalization.
We also allow smooth amplitudes depending on position and time; only
their normalized frequency derivatives are needed for the argument.

Let \(\Omega\subset\C\) be open and let \(E\Subset\Omega\) be a
fixed compact angular set.  Fix a neighborhood
\(\Omega_1\Subset\Omega\) of \(E\), and a compact normalized
frequency set
\[
 \mathcal K\Subset
 \{(\eta_1,\eta_2)\in\C^2:
       \eta_2\ne0,\ \eta_1/\eta_2\in\Omega\},
\]
whose angular projection is contained in \(E\).  In particular,
\(0<c\le|\eta_2|\le C\) on \(\mathcal K\).

\begin{theorem}[Uniform local smoothing]
\label{thm:local-smoothing}
Let \(\{g_\lambda\}_{\lambda\in\Lambda}\) be holomorphic on
\(\Omega\), and suppose that
\begin{equation}
 |g_\lambda''(w)|\ge\kappa>0\quad(w\in E),
 \qquad
 \sup_{w\in\Omega_1}
 \bigl(|g_\lambda''(w)|+|g_\lambda'''(w)|\bigr)\le M_0
 \label{eq:uniform-nondegeneracy}
\end{equation}
uniformly in \(\lambda\).
For \(R\ge1\), let \(b_{\lambda,R}(x,t,\eta)\) be measurable in
\((x,t)\), smooth in the four real frequency coordinates \(\eta\),
supported in \(\mathcal K\), and satisfy
\begin{equation}
 \sup_{\lambda,R,x,t}
 \max_{|\beta|\le10}
 |\partial_\eta^\beta b_{\lambda,R}(x,t,\eta)|\le B.
 \label{eq:uniform-amplitude-bounds}
\end{equation}
For every fixed bounded disk \(D\subset\C\) and every \(\eps>0\),
the operators
\[
 T_{\lambda,R}f(x,t)
 =(2\pi)^{-4}\int_{\C^2}
 e^{i\operatorname{Re}
 (x\cdot\zeta-t\zeta_2g_\lambda(\zeta_1/\zeta_2))}
 b_{\lambda,R}(x,t,\zeta/R)\widehat f(\zeta)\,d\zeta
\]
satisfy
\begin{equation}
 \|T_{\lambda,R}f\|_{L^4(\C^2\times D)}
 \le C_\eps R^\eps\|f\|_{L^4(\C^2)}.
 \label{eq:uniform-local-smoothing}
\end{equation}
The constant depends only on the fixed sets, their separation from
the relevant boundaries, \(\kappa,M_0,B,\eps\), and \(D\), and is
independent of \(\lambda\) and \(R\).  No bound on the affine part
of \(g_\lambda\) is required.
\end{theorem}

We first isolate the amplitude argument.

\begin{lemma}[Smooth amplitudes]
\label{lemma:uniform-amplitudes}
Suppose that a translation-invariant oscillatory propagator with a
fixed smooth normalized-frequency cutoff \(\chi_0\) satisfies an
\(L^4_x\to L^4_{x,t}\) bound with constant \(A_R\), on a fixed
time set.  The same bound, with constant \(CA_R\), holds after
replacing \(\chi_0\) by any amplitude satisfying
\eqref{eq:uniform-amplitude-bounds} and supported where
\(\chi_0=1\).  The constant is uniform over the amplitude family.
\end{lemma}

\begin{proof}
Choose a fixed large frequency cube whose interior contains the
support of \(\chi_0\).  Periodically extend the amplitude by zero
from a still smaller cube containing its support.  Its Fourier series
can be written
\[
 b(x,t,\eta)=\chi_0(\eta)
       \sum_{m\in\mathbb Z^4}c_m(x,t)e^{2\pi i m\cdot\eta/L}.
\]
Integration by parts in the frequency variables gives
\[
 \sup_{x,t}|c_m(x,t)|\le C B(1+|m|)^{-10}.
\]
The factor \(e^{2\pi i m\cdot\zeta/(LR)}\) is a translation of
the initial datum by a vector of length proportional to \(|m|/R\).
Such a translation preserves its \(L^4\) norm.  Multiplication by
\(c_m(x,t)\) costs only its supremum norm.  Minkowski's inequality
and the summability of \((1+|m|)^{-10}\) prove the assertion.
The proof uses no regularity of the coefficients in \(x\) or \(t\).
\end{proof}

\begin{proof}[Proof of Theorem~\ref{thm:local-smoothing}]
First use the normalized phase class and a fixed smooth frequency
cutoff. By the fixed radial reductions of Section~\ref{sec:propagation},
we may take the normalized radial support in \(H\).
For the original frequency scale \(R\), choose \(L\le R<4L\) as in
that section and let \(F(y)=f(y/R)\).
Use the time cutoff to form the functions
\[
 F_\theta(y,t')=\chi(t'/L)U_g(t')P_\theta F(y).
\]
They have the vertical thickness and angular support required by
Theorem~\ref{thm:reverse} at parameter \(L\).
The sum \(\sum_\theta P_\theta\) is the normalized frequency cutoff.
Since \(|\chi(t'/L)|\ge1\) on \(RD\),
Theorem~\ref{thm:reverse} and \eqref{eq:propagation-weighted-long-time}
give, for every \(\gamma>0\),
\[
 \begin{aligned}
 \left\|U_g(t')\sum_\theta P_\theta F
       \right\|_{L^4(\C^2\times RD)}^4
 &\le \left\|\sum_\theta F_\theta\right\|_{L^4(\C^2\times\C)}^4\\
 &\lesssim_\gamma L^{2+4\gamma}[\log(2+L)]^2\|F\|_4^4.
 \end{aligned}
\]
Here the reverse square function uses the whole-time norm on the
right of \eqref{eq:propagation-weighted-long-time}.
After changing back to space and time at frequency \(R\), the factor
\(R^{-6}R^4=R^{-2}\) cancels the \(L^2\) term up to \((L/R)^2\).
Choose \(\gamma<\eps\) and absorb the logarithm to get
\eqref{eq:uniform-local-smoothing} for the normalized phase class
and fixed cutoff.

We next normalize the general family.  Choose a fixed \(\rho>0\)
so small that, for every \(w_0\in E\),
\[
 w_0+\rho D(0,100)\subset\Omega_1,
 \qquad
 \frac{200\rho M_0}{\kappa}\le\eta_0,
\]
where \(\eta_0\) is the allowed perturbation size in
Theorem~\ref{thm:reverse}.  Cover \(E\) by finitely many disks
\(D(w_j,\rho/4)\), with \(w_j\in E\), and choose a fixed smooth
partition supported in \(D(w_j,\rho/2)\).  The number of patches
and all derivatives of this partition are independent of \(\lambda\).

For the \(j\)-th patch put
\[
 c_{\lambda j}=\tfrac12g_\lambda''(w_j),
 \qquad
 G_{\lambda j}(u)=
 \frac{g_\lambda(w_j+\rho u)-g_\lambda(w_j)
                  -\rho u g_\lambda'(w_j)}
      {c_{\lambda j}\rho^2}.
\]
Then
\[
 G_{\lambda j}(0)=G_{\lambda j}'(0)=0,
 \qquad
 \frac{\kappa}{2}\le|c_{\lambda j}|\le\frac{M_0}{2}.
\]
For \(|u|<100\), the segment from \(w_j\) to \(w_j+\rho u\)
lies in the disk on which the derivative bounds hold, and hence
\begin{align*}
 |G_{\lambda j}''(u)-2|
 &=2\left|\frac{g_\lambda''(w_j+\rho u)
                         -g_\lambda''(w_j)}
                        {g_\lambda''(w_j)}\right|\\
 &\le\frac{200\rho M_0}{\kappa}\le\eta_0.
\end{align*}
Thus every normalized function belongs to the same phase class.
Its higher derivatives on the angular support are uniformly bounded
by Cauchy's estimates on the larger disk.

Make the complex linear frequency change
\begin{equation}
 \zeta=A_j\eta,
 \qquad
 A_j\eta=(\rho\eta_1+w_j\eta_2,\eta_2).
 \label{eq:normalization-frequency-change}
\end{equation}
On the patch under consideration, \(\eta_1/\eta_2\) belongs to a
fixed small disk and \(|\eta_2|\asymp R\); in particular, the new
frequency is still comparable to \(R\), uniformly in all parameters.
The phase identity is exact:
\[
 \zeta_2g_\lambda(\zeta_1/\zeta_2)
 =\rho g_\lambda'(w_j)\eta_1+g_\lambda(w_j)\eta_2
   +c_{\lambda j}\rho^2\,
     \eta_2G_{\lambda j}(\eta_1/\eta_2).
\]
The first two terms produce the spatial translation
\[
 y=A_j^T x-t\bigl(\rho g_\lambda'(w_j),g_\lambda(w_j)\bigr).
\]
For each fixed \(t\), this is a translation following a fixed
invertible linear map.  The translation is harmless regardless of
the size of the affine coefficients.

Now set
\[
 t'=c_{\lambda j}\rho^2t.
\]
This is a real two-dimensional linear change with Jacobian
\(|c_{\lambda j}\rho^2|^2\).  All image disks
\(D'_{\lambda j}=c_{\lambda j}\rho^2D\) lie in a single fixed
bounded disk \(D_*\), since \(|c_{\lambda j}|\le M_0/2\).
The inverse time Jacobian in an \(L^4\) norm contributes at most
\[
 |c_{\lambda j}\rho^2|^{-1/2}
 \le(\kappa\rho^2/2)^{-1/2}.
\]
This is a uniform constant.  The spatial Jacobian from
\eqref{eq:normalization-frequency-change} occurs on both the input
and output sides and cancels.  More explicitly, if
\(f(x)=F(A_j^Tx)\), then
\(\|f\|_4=|\det_{\R}A_j|^{-1/4}\|F\|_4\), and the output
has exactly the same spatial factor.

The transformed amplitude has fixed compact normalized-frequency
support and uniform frequency derivatives: the matrices \(A_j\)
and their inverses are fixed, the patch cutoffs are fixed, and the
spatial translation and time change introduce no frequency-dependent
position variables.  Outside \(D'_{\lambda j}\) it may be extended
by zero in time.  This extension need not be smooth in time, which
is permitted in Lemma~\ref{lemma:uniform-amplitudes}.
Applying the normalized estimate on \(D_*\), then that lemma,
and finally undoing the changes of variables proves the required
bound on the \(j\)-th patch.  Summing over the fixed finite cover
proves \eqref{eq:uniform-local-smoothing} for \(R\ge2\).

For \(1\le R\le2\), subtract the same affine part and work on the
fixed normalized patches.  The remaining smooth compactly supported
frequency multiplier has a uniformly integrable kernel for bounded
time.  Lemma~\ref{lemma:uniform-amplitudes} again includes the stated
amplitudes.  This proves the remaining bounded-frequency range.
\end{proof}

\begin{remark}[Puiseux families]
\label{rem:puiseux-uniformity}
On a fixed compact annular subsector, the rescaled functions
\(g_\delta(u)=cu^\alpha H(\delta^{1/e}u^{1/e})\), with \(H\)
holomorphic near zero, \(H(0)=1\), \(c\ne0\), \(\alpha>0\) and
\(\alpha\ne1\), converge with all derivatives to \(cu^\alpha\).
Since its second derivative never vanishes there, the bounds
\eqref{eq:uniform-nondegeneracy} hold uniformly for small \(\delta\)
on a slightly larger subsector. This is the uniformity needed in
Section~\ref{sec:globalization}.
\end{remark}

\section{Global complex estimates for bounded algebraic selections}
\label{sec:globalization}

The uniformity in Theorem~\ref{thm:local-smoothing} allows us to pass
through ramification points and higher-order degeneracies. The
effective frequency on an angular annulus is essential in this
argument. At the smallest scales we subtract the identity before
summing the propagators.

\begin{theorem}[Global \(L^4\) estimate]
\label{thm:global-smoothing}
Let \(\Phi\) be a root selection of a homogeneous polynomial
\(P(\tau,\zeta_1,\zeta_2)\), defined outside finitely many real linear
hyperplanes in \(\C^2\). Suppose that \(\Phi\) is holomorphic on every
open chamber, is homogeneous under positive real dilations, and
satisfies
\begin{equation}
 |\Phi(\zeta)|\leq C|\zeta|.
 \label{eq:global-bounded-selection}
\end{equation}
Then, for every fixed bounded complex time disk \(D\), every
\(\chi\in C_c^\infty(\{1/2<|\zeta|<2\})\), every \(\eps>0\), and
\(R\geq2\),
\begin{equation}
 \left\|
  (2\pi)^{-4}\int_{\C^2}
    e^{i\operatorname{Re}(z\cdot\zeta-t\Phi(\zeta))}
       \chi(\zeta/R)\widehat f(\zeta)\,d\zeta
 \right\|_{L^4(\C^2\times D)}
 \leq C_{\Phi,\chi,D,\eps}R^\eps\|f\|_4.
 \label{eq:global-l4-estimate}
\end{equation}
The cutoff \(\chi\) need not avoid a ramification or degeneracy
direction.
\end{theorem}

\begin{proof}
We use the uniform conclusion of
Theorem~\ref{thm:local-smoothing} in the following form. Suppose a
family \(g_\lambda\) is holomorphic on a fixed neighborhood of a
compact angular set, has uniformly controlled holomorphic derivatives
there, and satisfies \(|g_\lambda''|\geq c>0\) on that set. For
smooth amplitudes supported in a fixed normalized compact frequency
set, with uniformly bounded required derivatives and with the second
complex frequency bounded away from zero, the theorem gives
\begin{equation}
 \left\|
  (2\pi)^{-4}\int_{\C^2}
   e^{i\operatorname{Re}
       (x\cdot\eta-t\eta_2g_\lambda(\eta_1/\eta_2))}
       b_\lambda(\eta/M)\widehat h(\eta)\,d\eta
 \right\|_{L^4(\C^2\times D)}
 \leq C_\eps M^\eps\|h\|_4,\qquad M\geq1.
 \label{eq:global-uniform-local-input}
\end{equation}
The constant is uniform in \(\lambda\). A fixed compact angular set
can be covered by finitely many small disks, so this formulation also
applies to compact annular sectors. Frequencies \(1\leq M\leq2\) are
covered by the uniform smooth-kernel bound.

\subsection*{The finite exceptional set}

Pass to the primitive square-free part of the polynomial. This does
not change its roots away from the removed spatial factors; the
identity for any holomorphic selected sheet extends across such
factors by continuity. The leading temporal coefficient and
discriminant determine finitely many directions in
\(\mathbb{CP}^1\). Away from these directions all roots are regular,
distinct, and of constant number.

We also include the directions at which a nonlinear root has
vanishing second angular derivative. Their finiteness has a direct
algebraic proof. In one projective chart, let an irreducible factor
be written as
\[
 F(g(w),w)=0.
\]
At a regular point \(F_\tau\ne0\), differentiation gives
\[
 g''=-\frac{\mathcal N}{F_\tau^3},\qquad
 \mathcal N
 =F_{ww}F_\tau^2-2F_{w\tau}F_wF_\tau+F_{\tau\tau}F_w^2.
\]
If \(F\) does not divide \(\mathcal N\), the two algebraic curves
have only finitely many intersection points. If \(F\) divides
\(\mathcal N\), a regular branch satisfies \(g''=0\), hence
\(g=A+Bw\) on an open set. Irreducibility forces \(F\) itself to be
that affine linear factor. Such a factor gives a complex linear
homogeneous phase and will be handled by translation.

Applying this argument in two projective frequency charts gives a
finite exceptional set \(\mathcal B\). It includes all ramification
and degree-drop directions and all zeros of the second derivative
of nonlinear regular sheets.

\subsection*{Refining only by real hyperplanes}

We refine the given hyperplane arrangement. For each
\(b\in\mathcal B\), choose unitary complex linear coordinates
\[
 \zeta_1=L_b(\zeta),\qquad \zeta_2=M_b(\zeta)
\]
so that the complex line representing \(b\) is \(L_b=0\). Add finitely
many real hyperplanes
\[
 \operatorname{Im}(e^{-i\theta_k}L_b)=0,\qquad
 \operatorname{Im}(e^{-i\theta_k}M_b)=0.
\]
Choose the angular mesh sufficiently fine that, on each new chamber,
\(\arg L_b\) and \(\arg M_b\) lie in fixed intervals of width less
than \(\pi/8\). Their difference, the argument of
\(w=L_b/M_b\), then lies in an interval of width less than \(\pi/4\).
The closure of that interval is contained in a slightly larger
single-valued Puiseux sector.

We can also add real hyperplanes to make all spherical chambers
arbitrarily small, using the finite-net construction in the proof of
Proposition~\ref{prop:selection}. Make them small enough that the
spherical closure of a chamber meets at most one exceptional complex
line. If it meets \(L_b=0\), the entire chamber is contained in the
chosen small Puiseux neighborhood of that line. Indeed, if
\(\omega_0\in S^3\cap\{L_b=0\}\) and
\(|\omega-\omega_0|\leq h\), the unitary coordinates give
\[
 |L_b(\omega)|\leq h,\qquad |M_b(\omega)|\geq1-h,
\]
and hence
\[
 |L_b(\omega)/M_b(\omega)|\leq h/(1-h).
\]
Distinct exceptional complex lines meet \(S^3\) in disjoint compact
circles, so a single sufficiently small diameter works for the whole
finite exceptional set.

All new chambers remain convex and connected. All sharp Fourier
projections still come from real hyperplanes and satisfy
Lemma~\ref{lem:chamber-projections}. The selection on a new chamber
is the restriction of its original holomorphic sheet.

Fix a chamber \(C\) whose spherical closure meets \(L_b=0\).
In the coordinates just chosen, all algebraic roots on its Puiseux
sector are
\begin{equation}
 \tau=\zeta_2g_j(w),\qquad w=\zeta_1/\zeta_2.
 \label{eq:global-puiseux-sheets}
\end{equation}
They are holomorphic on the entire chamber. Since there is no
ramification in its interior and \(C\) is connected, the selected
sheet must be one fixed member of
\eqref{eq:global-puiseux-sheets}. It cannot change its label with
\(w\) or with \(\arg\zeta_2\).

On this chamber \(|\zeta_2|\asymp|\zeta|\). Its spherical closure
meets \(w=0\), so the bound
\eqref{eq:global-bounded-selection} and
Lemma~\ref{lemma:puiseux} exclude every negative Puiseux power in the
selected \(g_j\). We have thus obtained a fixed bounded Puiseux
sheet, using only real hyperplane refinements. In particular, no
indicator of a curved argument cut has been introduced.

\subsection*{The first nonlinear Puiseux term}

Write the selected bounded branch as
\begin{equation}
 g(w)=A+Bw+h(w).
 \label{eq:global-affine-subtraction}
\end{equation}
Here \(A\) and \(B\) are respectively the coefficients of exponent
zero and exponent one in the complete Puiseux expansion. We delete
the exponent-one term even when it is not the first nonconstant
term. If \(h\) vanishes identically, the phase
\[
 L(\zeta)=A\zeta_2+B\zeta_1
\]
generates the translation \(z\mapsto z-t(B,A)\). The estimate follows
immediately from the smooth annular multiplier bound and
Lemma~\ref{lem:chamber-projections}.

Otherwise Lemma~\ref{lemma:puiseux} gives
\[
 h(w)=c w^\alpha\bigl(1+O(w^{1/e})\bigr),
 \qquad c\ne0,\quad \alpha>0,\quad \alpha\ne1.
\]
Define, for positive real \(\delta\),
\[
 g_\delta(u)=\delta^{-\alpha}h(\delta u).
\]
On a fixed compact annular sector, with a slightly larger
neighborhood,
\[
 g_\delta(u)\longrightarrow cu^\alpha
\]
together with every fixed number of derivatives. The second
derivative of the limit is
\[
 c\alpha(\alpha-1)u^{\alpha-2},
\]
which does not vanish there. Hence, for some sufficiently small fixed
\(\delta_0>0\), all \(0<\delta\leq\delta_0\) form a uniformly
nondegenerate holomorphic family to which
\eqref{eq:global-uniform-local-input} applies. A finite covering by
small angular disks, with a fixed smooth partition, is understood.

The choice of \(\delta_0\) can be made for the finitely many relevant
bounded Puiseux branches before the final hyperplane refinement. We
may therefore ensure that every chamber approaching the exceptional
line lies entirely in \(|w|<\delta_0\). At an ordinary zero of \(g''\)
the exponent is an integer at least \(3\); at a ramification point it
can be a positive nonintegral rational number. Both cases are
covered by the same argument. A regular nondegenerate branch has
\(\alpha=2\).

Smooth angular cutoffs used to extend amplitudes beyond a chamber
can be chosen to equal \(1\) on all its allowed arguments of \(w\)
and to be supported in the slightly larger Puiseux sector. These are
smooth cutoffs on an angular annulus. They do not switch the chosen
root, and they will disappear from the low-frequency baseline below.

\subsection*{Angular annuli and the effective frequency}

Let \(\beta\in C_c^\infty(\C)\) be radial, equal to \(1\) on
\(|u|\leq1\), and zero on \(|u|\geq2\). Put
\[
 \psi(u)=\beta(u)-\beta(2u),\qquad
 \delta_j=\delta_0\,2^{-j}.
\]
For \(w\ne0\), telescoping gives
\[
 \beta(w/\delta_0)=\sum_{j=0}^{\infty}\psi(w/\delta_j).
\]
The left side is \(1\) on \(C\), and the \(j\)-th summand is supported
where \(|w|\asymp\delta_j\).

Subtract \(L\) from \eqref{eq:global-affine-subtraction}. This is a
spatial translation for each \(t\), so it preserves the relevant
space-time norm. On the \(j\)-th angular annulus make the complex
linear frequency change
\begin{equation}
 \zeta_1=\delta_j\eta_1,\qquad \zeta_2=\eta_2.
 \label{eq:global-first-frequency-change}
\end{equation}
The nonlinear phase becomes exactly
\begin{equation}
 \zeta_2h(\zeta_1/\zeta_2)
 =\delta_j^\alpha\eta_2
       g_{\delta_j}(\eta_1/\eta_2).
 \label{eq:global-rescaled-phase}
\end{equation}
The original annulus \(|\zeta|\asymp R\), together with
\(|w|\asymp\delta_j\), gives
\[
 |\eta_2|\asymp R,\qquad |\eta|\asymp R.
\]
Apply a common frequency dilation
\[
 \kappa=\delta_j^\alpha\eta.
\]
Homogeneity turns \eqref{eq:global-rescaled-phase} into
\(\kappa_2g_{\delta_j}(\kappa_1/\kappa_2)\), and the frequency size is
now
\[
 M_j=R\delta_j^\alpha.
\]

In the coordinates \(\kappa/M_j\), the smooth amplitude contains
\[
 \chi(\delta_j\kappa_1/M_j,\kappa_2/M_j)
                     \psi(\kappa_1/\kappa_2).
\]
After the fixed smooth sector extensions and partitions described
above, it belongs to a uniformly bounded family of compactly
supported smooth symbols, and \(\kappa_2/M_j\) stays away from zero.
The spatial Jacobians of both frequency changes cancel between the
input and output \(L^4\) norms. The chamber projection is kept as an
input projection throughout. After either change it is still a
product of the same finite number of real half-space projections,
with a scale-independent bound.

\subsection*{The scales \(M_j\geq1\)}

Let \(T_j\) be the contribution of the \(j\)-th angular annulus from
the fixed chamber, after removal of the linear phase. Applying
\eqref{eq:global-uniform-local-input} to the preceding coordinates
gives
\[
 \|T_jf\|_{L^4_{z,t}}
 \leq C_\eps M_j^\eps\|\Pi_C f\|_4
 \leq C_\eps M_j^\eps\|f\|_4
 \qquad(M_j\geq1).
\]
Since \(\alpha>0\), the sum is geometric:
\begin{equation}
 \sum_{M_j\geq1}M_j^\eps
 \leq R^\eps\delta_0^{\alpha\eps}
             \sum_{j\geq0}2^{-j\alpha\eps}
 \leq C_{\alpha,\eps}R^\eps.
 \label{eq:global-high-scale-sum}
\end{equation}
Keeping \(M_j\), rather than replacing every scale by \(R\), is what
makes this summation immediate.

\subsection*{The scales \(M_j<1\)}

Let \(J\) be the first nonnegative integer with \(M_J<1\), taking
\(J=0\) if this already holds at the initial scale. Telescoping gives
\begin{equation}
 \sum_{j\geq J}\psi(w/\delta_j)=\beta(w/\delta_J)
 \quad\hbox{for almost every }w.
 \label{eq:global-low-cutoff}
\end{equation}
Write \(U_h(t)\) for the propagator with nonlinear phase
\(\zeta_2h(w)\). On the chosen chamber and with the common annular
cutoff understood, the low-frequency part has the exact
decomposition
\begin{equation}
 U_h(t)\beta(w/\delta_J)
 =\beta(w/\delta_J)
    +\sum_{j\geq J}(U_h(t)-I)\psi(w/\delta_j).
 \label{eq:global-low-difference}
\end{equation}
The identity initially holds on smooth compact Fourier data supported
away from \(w=0\); the norm convergence established next gives its
extension.

For the \(j\)-th difference term use only
\eqref{eq:global-first-frequency-change}, and then normalize by
\(\eta/R\). Its smooth symbol contains
\[
 e^{-i\operatorname{Re}
   \{tM_j\Psi_{g_{\delta_j}}(\eta/R)\}}-1,
 \qquad
 \Psi_{g_{\delta_j}}(\nu)=
       \nu_2g_{\delta_j}(\nu_1/\nu_2).
\]
All frequency derivatives of the required fixed orders are
\(O(M_j)\), uniformly in \(j\) and \(t\in D\), when \(M_j<1\).
For example, this follows directly by differentiating
\[
 e^{-is}-1=-is\int_0^1e^{-i\theta s}\,d\theta
\]
and using the uniform phase bounds on the fixed normalized support.

A fixed number of derivatives of a compactly supported smooth symbol
controls the \(L^1\) norm of its inverse Fourier transform. One may
use repeated integration by parts with \(1-\Delta\) in the four real
frequency variables. Dilation preserves the kernel \(L^1\) norm.
Together with Lemma~\ref{lem:chamber-projections}, this proves
\[
 \|(U_h(t)-I)\psi(w/\delta_j)\chi(\zeta/R)\Pi_C f\|_4
 \leq CM_j\|f\|_4,
 \qquad t\in D.
\]
Consequently the low-frequency series is absolutely summable in
operator norm:
\begin{equation}
 \sum_{j\geq J}M_j
 =\frac{M_J}{1-2^{-\alpha}}
 \leq C_\alpha.
 \label{eq:global-low-difference-sum}
\end{equation}
The same conclusion holds in the space-time norm, since \(D\) has
fixed finite measure.

It remains to control the single baseline in
\eqref{eq:global-low-difference}. Its symbol is
\begin{equation}
 \chi(\zeta/R)\,
     \beta\!\left(\frac{\zeta_1}{\delta_J\zeta_2}\right)
                       \mathbf 1_C(\zeta).
 \label{eq:global-baseline-symbol}
\end{equation}
Under \(\zeta_1=\delta_J\eta_1\), \(\zeta_2=\eta_2\), its smooth
part becomes
\[
 \chi(\delta_J\eta_1/R,\eta_2/R)\beta(\eta_1/\eta_2).
\]
On its support \(|\eta_2|\asymp R\) and \(|\eta_1|\lesssim R\).
It is therefore a uniformly smooth symbol on a fixed compact set
after normalization by \(R\), and its inverse Fourier kernel has a
uniform \(L^1\) bound. The remaining chamber projection is bounded
by Lemma~\ref{lem:chamber-projections}.

The auxiliary smooth argument cutoffs used on individual angular
annuli equal \(1\) on \(C\). In
\eqref{eq:global-low-cutoff}--\eqref{eq:global-baseline-symbol} they
can therefore be removed. In particular, the baseline has neither
a curved sharp cut nor a residual nonsmooth angular factor at
\(w=0\). This is why subtracting the identity before summation is
necessary: summing infinitely many separate \(O(1)\) low-scale
bounds would not suffice.

\subsection*{Chambers away from the exceptional directions}

If the spherical closure of a refined chamber misses all exceptional
complex lines, it is a compact set at positive distance from them.
The selected sheet can be treated in finitely many regular frequency
charts. Indeed, a sufficiently small ball about a boundary point
avoids the discriminant; its intersection with the convex chamber
is connected and therefore selects one of the regular local roots.
On each such chart a nonlinear selected root has second
angular derivative bounded away from zero. A fixed smooth partition
and \eqref{eq:global-uniform-local-input} give its \(R^\eps\) bound.
Linear sheets are again translations.

There are finitely many refined chambers and finitely many fixed
chart decompositions. Sum their estimates, using
\eqref{eq:global-high-scale-sum},
\eqref{eq:global-low-difference-sum}, and the baseline bound. This
proves \eqref{eq:global-l4-estimate}. The exceptional complex lines
and all real cutting hyperplanes have measure zero, while the bounds
above are uniform for smooth cutoffs crossing them. No avoidance
condition on \(\chi\) was used.
\end{proof}

\section{The full complex range of exponents for bounded selections}
\label{sec:bounded-range}

We first establish the fixed-time estimate needed above the critical
exponent. It is important that the final auxiliary exponent remain
finite, since the chamber projections are bounded on $L^q$ for
$1<q<\infty$.

\begin{lemma}[Finite-exponent fixed-time bounds]\label{lem:fixed-q}
Let $\Phi$ be a positively homogeneous algebraic root selection that is
holomorphic on the chambers of a finite real hyperplane arrangement and
satisfies $|\Phi(\zeta)|\le C|\zeta|$. Fix a bounded time disk $D$ and
$\chi\in C_c^\infty(\mathcal A_{\C})$. Then, for every $2<q<\infty$,
\begin{equation}\label{eq:global-fixed-q}
 \sup_{t\in D}\|T_{\Phi,R}^{\chi}f(\cdot,t)\|_{L^q(\C^2)}
 \le C_q R^{1-2/q}\|f\|_{L^q(\C^2)},\qquad R\ge2.
\end{equation}
\end{lemma}

\begin{proof}
Consider first a normalized, smooth nondegenerate chart at frequency
$M\ge1$. Divide its complex angular support into $O(M)$ caps of width
$M^{-1/2}$. After subtracting the linear phase on a cap and rescaling
the cap to a fixed frequency block, the multiplier and a fixed number
of its derivatives are uniformly bounded for $t\in D$. Its inverse
Fourier transform therefore has bounded $L^1$ norm. The cap sum gives
an $L^\infty$ operator bound $CM$, whereas Plancherel gives an $L^2$
operator bound $C$. Interpolation yields
\begin{equation}\label{eq:local-fixed-q}
 \sup_{t\in D}\|T_M f(\cdot,t)\|_q
 \le C_q M^{\beta_q}\|f\|_q,
 \qquad \beta_q=1-2/q>0.
\end{equation}
All constants are uniform for the normalized phase families from
Section~\ref{sec:normalization} and the frequency-dependent smooth
amplitudes used in Section~\ref{sec:globalization}. In this fixed-time
argument the amplitudes are independent of the spatial variable, as
required for the direct application of Plancherel. Affine phases give
translations and satisfy the estimate directly.

Apply the decomposition of Section~\ref{sec:globalization} to a fixed
chamber. In a Puiseux neighborhood, remove its affine phase and write
the effective scale as $M_j=R\delta_j^\alpha$, where
$\delta_j=\delta_0 2^{-j}$ and $\alpha>0$. The spatial changes of
variables have the same Jacobian in the input and output norms.
For $M_j\ge1$, \eqref{eq:local-fixed-q} gives
\[
 \sum_{M_j\ge1}M_j^{\beta_q}
 \le R^{\beta_q}\delta_0^{\alpha\beta_q}
       \sum_{j\ge0}2^{-j\alpha\beta_q}
 \le C_{\alpha,q}R^{\beta_q}.
\]
For the low layers, sum the common affine baseline once. The remaining
normalized symbols are $O(M_j)$ in the finite collection of smooth
seminorms that controls the inverse Fourier $L^1$ norm. Consequently
their operator norms are summable on every $L^q$, uniformly in $t$.
The single low-angular baseline has a uniformly bounded smooth kernel
after its anisotropic linear change of variables.

The chamber projection is applied to the initial datum. By
Lemma~\ref{lem:chamber-projections}, it is bounded on this fixed finite
$L^q$ space, uniformly under the changes of variables. A finite sum
over chambers and regular charts proves \eqref{eq:global-fixed-q}.
\end{proof}

\begin{theorem}[Local smoothing for bounded chamberwise holomorphic selections]
\label{thm:bounded-full-range}
Under the assumptions of Lemma~\ref{lem:fixed-q}, for every
$2\le p<\infty$, every $\eps>0$, every fixed bounded time disk $D$, and
every $\chi\in C_c^\infty(\mathcal A_{\C})$,
\begin{equation}\label{eq:bounded-full-range}
 \|T_{\Phi,R}^{\chi}f\|_{L^p(\C^2\times D)}
 \le C_{p,\eps}R^{\max\{0,1-4/p\}+\eps}\|f\|_p.
\end{equation}
\end{theorem}

\begin{proof}
Theorem~\ref{thm:global-smoothing} gives, for every $\eta>0$,
\begin{equation}\label{eq:global-critical-interpolation}
 \|T_{\Phi,R}^{\chi}f\|_{L^4(\C^2\times D)}
 \le C_\eta R^\eta\|f\|_4.
\end{equation}
The multiplier has modulus $|\chi(\zeta/R)|$, so Plancherel gives
\[
 \|T_{\Phi,R}^{\chi}f\|_{L^2(\C^2\times D)}
 \le |D|^{1/2}\|\chi\|_\infty\|f\|_2.
\]
Interpolation proves \eqref{eq:bounded-full-range} for $2\le p\le4$.

Suppose $4<p<\infty$ and choose a finite $q>p$. Integrating
\eqref{eq:global-fixed-q} over the bounded time disk gives the analogous
spacetime $L^q$ bound. Set
\[
 \frac1p=\frac{1-\vartheta}{4}+\frac{\vartheta}{q},
 \qquad \vartheta=\frac{q(p-4)}{p(q-4)}.
\]
Interpolation with \eqref{eq:global-critical-interpolation} gives a
frequency exponent
\begin{align*}
 (1-\vartheta)\eta+\vartheta(1-2/q)
 &= (1-\vartheta)\eta
    +\left(1-\frac4p\right)\left(1+\frac2{q-4}\right).
\end{align*}
Choose $q$ so large that $2(1-4/p)/(q-4)<\eps/2$, and then choose
$0<\eta<\eps/2$. The exponent is at most $1-4/p+\eps$, as required.

The estimates extend from smooth frequency-localized data by density.
Chamber projections are defined consistently on $L^2\cap L^p$.
The low Puiseux tails converge absolutely in the relevant operator
norms, and their sum agrees with the $L^2$ Fourier-multiplier limit.
Thus the bounds apply to the original operator across all chamber
boundaries and branch directions.
\end{proof}

\section{A fixed-frequency estimate forces flat switching}
\label{sec:flatness}

We identify \(\C^2\) with \(\R^4\) and use the real Fourier pairing
\(\operatorname{Re}(x\cdot\zeta)\).  Changing this pairing to the
usual Euclidean pairing amounts to a fixed orthogonal transformation.
Retain the cutoff \(\chi_*\) fixed in
\eqref{sel:fixed-cutoff}, and put \(D=\mathbb D\) and
\[
 a(\zeta)=\chi_*(\zeta/2).
\]
Thus
\[
 a\in C_c^\infty(\C^2\setminus\{0\})
 \quad\text{with}\quad
 a=1\ \text{on a neighborhood of }\{\zeta:|\zeta|=2\}.
\]
For a measurable selection \(\Phi\), defined almost everywhere, set
\[
 T_\Phi f(x,t)=T_{\Phi,2}^{\chi_*}f(x,t)
  =(2\pi)^{-4}\int_{\C^2}
   e^{i\operatorname{Re}(x\cdot\zeta-t\Phi(\zeta))}
   a(\zeta)\widehat f(\zeta)\,d\zeta .
\]
Values assigned on the exceptional null set do not affect this operator.

\begin{proposition}[Flat switching is necessary]
\label{prop:flatness}
Let \(P\in\C[\tau,\zeta_1,\zeta_2]\) be a nonzero homogeneous
polynomial.  Suppose that \(E\subset\C^2\setminus\{0\}\) is a
full-measure semialgebraic set invariant under positive real dilations,
and that \(\Phi:E\to\C\) is semialgebraic and satisfies
\[
 P(\Phi(\zeta),\zeta)=0,
 \qquad \Phi(r\zeta)=r\Phi(\zeta)
 \quad(r>0,\ \zeta\in E).
\]
Assume the single fixed-frequency bound
\begin{equation}
 \|T_\Phi f\|_{L^4(\C^2\times D)}
 \le C_*\|f\|_{L^4(\C^2)}
 \qquad(f\in\mathcal S(\C^2)).
 \label{flat:fixed-band-bound}
\end{equation}
Then there are finitely many real linear hyperplanes
\(H_1,\ldots,H_N\) through the origin such that, on each chamber
\(C\) of their complement, \(\Phi\) agrees almost everywhere with
a holomorphic algebraic root \(\Phi_C\) of \(P\).  Each
\(\Phi_C\) is semialgebraic and positively homogeneous of degree one.
No growth assumption on \(\Phi\) is required.
\end{proposition}

We first give the analytic ingredients.  At the exponent used here,
the obstruction to a curved switching boundary follows from the
elementary endpoint stationary-phase argument for a planar curved arc.
It does not require the full range of Fefferman's ball multiplier
theorem; see \cite{Fefferman} for that broader result.

\subsection{Time tests and restriction of multipliers}

\begin{lemma}[Time-test multipliers]
\label{flat:time-test}
Under \eqref{flat:fixed-band-bound}, every
\(\psi\in C_c^\infty(D)\) gives an \(L^4(\R^4)\) Fourier
multiplier
\begin{equation}
 m_\psi(\zeta)=a(\zeta)H_\psi(\Phi(\zeta)),
 \qquad
 H_\psi(z)=\int_D\psi(t)e^{-i\operatorname{Re}(tz)}\,dA(t),
 \label{flat:time-symbol}
\end{equation}
whose operator norm is at most
\(C_*\|\psi\|_{L^{4/3}(D)}\).  Given distinct numbers
\(z_1,z_2\in\C\), \(\psi\) can be chosen so that
\(H_\psi(z_1)\ne H_\psi(z_2)\).
\end{lemma}

\begin{proof}
H\"older's inequality in \(t\) gives
\[
 \left\|\int_D\psi(t)T_\Phi f(\cdot,t)\,dA(t)\right\|_4
 \le \|\psi\|_{4/3}\|T_\Phi f\|_{L^4(\C^2\times D)}.
\]
Fubini's theorem identifies the operator on the left with the
multiplier in \eqref{flat:time-symbol}.  This is justified directly
for Schwartz data, since \(a\widehat f\) is integrable and
the oscillatory factor has modulus one.

For the last assertion, put
\(e_j(t)=e^{-i\operatorname{Re}(tz_j)}\).  The functions \(e_1\)
and \(e_2\) cannot agree on a nonempty open subset of \(D\).
Choose a nonnegative, nonzero \(\rho\in C_c^\infty(D)\) and set
\[
 \psi(t)=\rho(t)\overline{e_1(t)-e_2(t)}.
\]
Then
\[
 H_\psi(z_1)-H_\psi(z_2)
  =\int_D\rho(t)|e_1(t)-e_2(t)|^2\,dA(t)>0.
\]
The function \(H_\psi\) is smooth in the two real coordinates of
\(z\); complex holomorphy of \(H_\psi\) is neither asserted nor
needed.
\end{proof}

We use the following elementary restriction principle in a form that
also applies to symbols with a jump across a hypersurface.

\begin{lemma}[Restriction to an affine plane]
\label{flat:restriction}
Let \(1<p<\infty\), and let
\(m\in L^\infty(\R^k\times\R^{n-k})\) be an \(L^p\)
Fourier multiplier.  Suppose that a bounded function \(m_0\) on
\(\R^k\) satisfies
\[
 m(\xi,\lambda\eta)\longrightarrow m_0(\xi)
 \quad\text{for almost every }(\xi,\eta),
 \qquad \lambda\downarrow0.
\]
Then \(m_0\) is an \(L^p(\R^k)\) multiplier and
\[
 \|T_{m_0}\|_{L^p(\R^k)\to L^p(\R^k)}
 \le \|T_m\|_{L^p(\R^n)\to L^p(\R^n)}.
\]
In particular, restriction is valid if a representative of \(m\)
is continuous at \((\xi,0)\) for almost every \(\xi\).
The same statement holds for any affine plane after translation and
rotation of the frequency variables.
\end{lemma}

\begin{proof}
The symbols \(m_\lambda(\xi,\eta)=m(\xi,\lambda\eta)\)
have the same multiplier norm as \(m\).  Indeed, conjugation by the
isometry
\[
 (\mathcal D_\lambda F)(x,y)
  =\lambda^{(n-k)/p}F(x,\lambda y)
\]
gives
\(T_{m_\lambda}=\mathcal D_\lambda^{-1}T_m\mathcal D_\lambda\).
Take \(f\in\mathcal S(\R^k)\) and a nonzero
\(a\in\mathcal S(\R^{n-k})\).  Dominated convergence in Fourier
inversion, applied to the integrable function
\(\widehat f(\xi)\widehat a(\eta)\), gives
\[
 T_{m_\lambda}(f\otimes a)(x,y)
 \longrightarrow (T_{m_0}f)(x)a(y)
\]
at every \((x,y)\).  Fatou's lemma and the uniform multiplier
bound therefore give
\[
 \|T_{m_0}f\|_p\|a\|_p
 \le \|T_m\|_{p\to p}\|f\|_p\|a\|_p.
\]
Cancel \(\|a\|_p\) and use density.  Frequency translations are
implemented by modulations, and orthogonal changes preserve the
\(L^p\) norm, which proves the affine version.
\end{proof}

\subsection{A curved jump is incompatible with the fixed-band bound}

\begin{lemma}[The planar curved-arc obstruction]
\label{flat:curved-arc}
Let \(S\) be a smooth embedded curve passing through \(\xi_0\in\R^2\),
with nonzero curvature at \(\xi_0\). Suppose there is a neighborhood
\(V\) of \(\xi_0\) in which \(S\) separates two open sides and
\(\Omega\cap V\) agrees almost everywhere with one of these sides.
If
\(\eta\in C_c^\infty(\R^2)\) is supported sufficiently near
\(\xi_0\) and equals one on a neighborhood of \(\xi_0\), then
\(\eta\mathbf 1_\Omega\) is not an \(L^4(\R^2)\) multiplier.
\end{lemma}

\begin{proof}
Translations and rotations put the curve in the form
\(\xi_2=\gamma(\xi_1)\), where \(\gamma\) is smooth and
\(\gamma''\) is bounded away from zero on a small interval.
We may take \(\Omega=\{\xi_2>\gamma(\xi_1)\}\) there;
the opposite side gives the same argument.  If the stated multiplier
were bounded, multiplication by a further smooth frequency cutoff
would preserve boundedness.  Choose real smooth cutoffs \(b,c\)
so that
\[
 a(\xi_1,\xi_2)
   =b(\xi_1)c(\xi_2-\gamma(\xi_1))
\]
is supported where \(\eta=1\), with \(c(0)>0\) and
\(b\) positive on a nonempty interval \(I\) compactly contained
in its support.  We would then have the real-valued \(L^4\)
multiplier
\[
 m(\xi_1,\xi_2)
   =a(\xi_1,\xi_2)\mathbf 1_{\{\xi_2>\gamma(\xi_1)\}}.
\]
By duality, it would also be bounded on \(L^{4/3}(\R^2)\).

Its inverse Fourier transform factors, up to a nonzero normalization
constant, as
\begin{equation}
 \check m(x,y)
  =\left(\int_0^\infty c(v)e^{iyv}\,dv\right)
    \left(\int_\R b(s)e^{i(xs+y\gamma(s))}\,ds\right).
 \label{flat:arc-factorization}
\end{equation}
Integration by parts in the first factor gives
\[
 \int_0^\infty c(v)e^{i\rho v}\,dv
   =-\frac{c(0)}{i\rho}+O(\rho^{-2}),
 \qquad \rho\longrightarrow+\infty.
\]
After shrinking \(I\), \(\gamma''\) has a fixed sign and
\(b\ge c_0>0\) on \(I\).  For \(s_0\in I\), one-dimensional
stationary phase, uniformly in \(s_0\), yields
\begin{align*}
 &\int_\R b(s)e^{i\rho(\gamma(s)-\gamma'(s_0)s)}\,ds\\
 &\qquad=
  \frac{(2\pi)^{1/2}b(s_0)}
       {\rho^{1/2}|\gamma''(s_0)|^{1/2}}
  e^{i\rho(\gamma(s_0)-s_0\gamma'(s_0))
        +i\pi\operatorname{sgn}(\gamma'')/4}
  +O(\rho^{-3/2}).
\end{align*}
There is only one stationary point, since \(\gamma'\) is strictly
monotone on the support of \(b\).  The displayed expansion is the
usual nondegenerate one-dimensional stationary-phase formula
\cite{Hormander}.  It and \eqref{flat:arc-factorization} imply
\[
 |\check m(-\rho\gamma'(s_0),\rho)|
  \ge c\rho^{-3/2}
 \quad(s_0\in I,\ \rho\ge\rho_0).
\]
The map
\[
 (s_0,\rho)\longmapsto(-\rho\gamma'(s_0),\rho)
\]
is injective and has Jacobian
\(\rho|\gamma''(s_0)|\).  Consequently,
\[
 \int_{\R^2}|\check m(x,y)|^{4/3}\,dx\,dy
  \ge c\int_I\int_{\rho_0}^\infty
       \rho^{-2}\rho\,d\rho\,ds_0=\infty.
\]
Choose a Schwartz function whose Fourier transform equals one on
the compact support of \(m\).  Applying \(T_m\) to it gives
\(\check m\), contradicting \(L^{4/3}\) boundedness.
\end{proof}

\begin{lemma}[Vanishing curvature of a genuine switch]
\label{flat:genuine-switch}
Assume \eqref{flat:fixed-band-bound}.  Let \(V\) be a neighborhood
of a point \(\zeta_0\) on which \(a=1\).  Suppose a smooth
hypersurface \(S\subset V\) separates \(V\) into two sides
\(V_+,V_-\), and that \(g_+,g_-\) are holomorphic on \(V\),
with
\[
 g_+(\zeta_0)\ne g_-(\zeta_0),
 \qquad
 \Phi=g_\pm\quad\text{almost everywhere on }V_\pm.
\]
Then the second fundamental form of \(S\) at \(\zeta_0\) vanishes.
\end{lemma}

\begin{proof}
Choose \(\psi\) in Lemma~\ref{flat:time-test} so that
\(H_\psi(g_+(\zeta_0))-H_\psi(g_-(\zeta_0))\ne0\).
After shrinking \(V\), the smooth function
\[
 \Delta(\zeta)=H_\psi(g_+(\zeta))-H_\psi(g_-(\zeta))
\]
has no zero there.  For a real cutoff
\(\eta\in C_c^\infty(V)\) equal to one near \(\zeta_0\),
the identity of symbols
\[
 \eta\mathbf 1_{V_+}
   =\frac{\eta}{\Delta}\,m_\psi
     -\frac{\eta H_\psi(g_-)}{\Delta}
\]
holds almost everywhere.  Both quotients on the right are smooth
and compactly supported, with zero extension outside \(V\), and
thus have integrable inverse Fourier transforms.  Lemma~
\ref{flat:time-test} shows that
\(\eta\mathbf 1_{V_+}\) is an \(L^4(\R^4)\) multiplier.

Suppose the second fundamental form is nonzero.  There is a tangent
vector \(v\) with nonzero normal curvature.  Intersect \(S\)
with the real two-plane through \(\zeta_0\) spanned by \(v\)
and a normal vector to \(S\).  This intersection is a smooth curve
with nonzero curvature.  In graph coordinates this simply restricts
\(\xi_4=F(\xi_1,\xi_2,\xi_3)\), with \(\nabla F(0)=0\),
to a direction for which the corresponding second derivative of
\(F\) is nonzero.  The representative
\(\eta\mathbf 1_{V_+}\) is continuous at every point of this
plane except on the curve.  Lemma~\ref{flat:restriction} therefore
makes its restriction an \(L^4(\R^2)\) multiplier.  This contradicts
Lemma~\ref{flat:curved-arc}.
\end{proof}

\subsection{From local flatness to finitely many chambers}

\begin{proof}[Proof of Proposition~\ref{prop:flatness}]
We first arrange that the algebraic roots are globally labeled on
convex conic regions.  Factor
\[
 P(\tau,\zeta)=G(\zeta)
   \prod_{\nu=1}^M Q_\nu(\tau,\zeta)^{e_\nu},
 \qquad Q_{\mathrm{sf}}=\prod_{\nu=1}^M Q_\nu,
\]
where the distinct irreducible \(Q_\nu\) have positive degree in
\(\tau\), and \(G\) contains the factors independent of
\(\tau\).  All these factors can be taken homogeneous.  There is
at least one factor of positive temporal degree: otherwise a
nonzero polynomial in \(\zeta\) would vanish on the full-measure
set \(E\), which is impossible.

Let \(a_{\mathrm{top}}\) be the leading temporal coefficient of
\(Q_{\mathrm{sf}}\), and let
\(\Delta=\operatorname{disc}_\tau(Q_{\mathrm{sf}})\), with
\(\Delta=1\) in temporal degree one.  The square-free property
over \(\C(\zeta_1,\zeta_2)\) implies \(\Delta\ne0\).
The nonzero polynomials \(G,a_{\mathrm{top}},\Delta\) are homogeneous in
\(\zeta\).  Their zero sets away from the origin form a finite
union \(B\) of complex lines, since a homogeneous polynomial in
two complex variables factors into linear forms.  Add one real
linear hyperplane containing each such line.  We also add an arbitrary
real linear hyperplane if necessary to ensure that the arrangement
is nonempty.

Each chamber \(C_0\) of this initial arrangement is an open convex
cone, avoids \(B\), and is simply connected.  Over \(C_0\), the
roots of \(Q_{\mathrm{sf}}\) form a finite unramified holomorphic
covering: the leading coefficient and discriminant never vanish.
Put \(m_{\mathrm{sf}}=\deg_\tau Q_{\mathrm{sf}}\). The covering is trivial,
so its roots have global distinct holomorphic labels
\[
 g_1,\ldots,g_{m_{\mathrm{sf}}}:C_0\longrightarrow\C.
\]
Their graphs are the connected components of the semialgebraic root
set over \(C_0\), and hence are semialgebraic.  In particular,
the functions \(g_j\) are semialgebraic.  They are positively
homogeneous.  Indeed, for fixed \(\zeta\in C_0\), the continuous
function
\[
 r\longmapsto r^{-1}g_j(r\zeta),\qquad r>0,
\]
takes values in the finite set of distinct roots over \(\zeta\).
Its value at \(r=1\) fixes it for every \(r>0\).

The sets
\[
 E_j=\{\zeta\in E\cap C_0:\Phi(\zeta)=g_j(\zeta)\}
\]
are therefore semialgebraic cones, and they partition
\(E\cap C_0\).  Take a finite smooth semialgebraic stratification
of the unit sphere compatible with all the sets
\(E_j\cap S^3\), for all initial chambers, and with the initial
hyperplanes.  We choose connected Nash strata and the frontier
property; these are standard forms of semialgebraic stratification
\cite{BCR}.  Taking positive cones over the strata gives a finite
smooth conic stratification of \(\R^4\setminus\{0\}\).
Every four-dimensional stratum is labeled by one of the roots
\(g_j\), because the omitted set has measure zero.  The radial
vector \(\zeta\) is tangent to every conic stratum at \(\zeta\).

Consider a connected three-dimensional stratum \(S\) inside an
initial chamber. At any point of \(S\), take a graph neighborhood
disjoint from the closures of all other strata of dimension at most
three, using finiteness and the frontier property. The complement of
\(S\) in this neighborhood has two connected open sides. Each side
lies in a four-dimensional stratum, and the two sides may lie in the
same stratum. The unordered pair of side labels is locally
constant along \(S\), and hence constant on this connected stratum.
Call \(S\) a genuine switching stratum when the two labels differ.
If they agree, the apparent boundary comes only from the chosen
stratification and the common holomorphic root extends across it.

Let \(S\) be a genuine switching stratum and let \(\zeta\in S\).
The point \(2\zeta/|\zeta|\) is also in \(S\).  At that point
\(a=1\) on a neighborhood, and the adjacent holomorphic
roots have distinct values because the discriminant has been excluded.
Lemma~\ref{flat:genuine-switch} makes the second fundamental form
zero there.  Since \(S\) is conic, dilation carries this conclusion
back to \(\zeta\).  Thus the second fundamental form vanishes at
every point of \(S\).

A connected smooth hypersurface with vanishing second fundamental
form is contained in an affine hyperplane.  For completeness, its
normal line is locally constant, hence constant on the connected
stratum.  A fixed normal vector \(n\) then satisfies
\(n\cdot d\gamma=0\) along every smooth path \(\gamma\) in
the stratum, so \(n\cdot\zeta\) is constant there.  Moreover,
the radial vector \(\zeta\) is tangent to \(S\), and therefore
\(n\cdot\zeta=0\).  The containing hyperplane consequently
passes through the origin.  Add one such hyperplane for each genuine
switching stratum.  There are finitely many strata, so the resulting
arrangement remains finite.

Let \(C\) be a chamber of the refined arrangement.  It is convex
and lies in one of the initial chambers \(C_0\).  Let \(Z\)
be the union, relative to \(C\), of the closures of the original
strata of dimension at most two.  It is a relatively closed
semialgebraic set of dimension at most two.  Every point of
\(C\setminus Z\) lies either in a four-dimensional stratum or
in a three-dimensional stratum that is not a genuine switch.
In both cases there is a neighborhood on which \(\Phi\) agrees
almost everywhere with one holomorphic root.  These local roots
agree on overlaps, since their continuous differences vanish almost
everywhere there.  They define a holomorphic root on
\(C\setminus Z\), whose label among the global distinct
\(g_1,\ldots,g_{m_{\mathrm{sf}}}\) is locally constant.

We record explicitly why the lower-dimensional residue cannot separate
the chamber.  Given \(u,v\in C\setminus Z\), consider
\[
 \mathcal R_u
   =\{u+s(z-u):z\in Z,\ s\ge1\},
 \qquad
 \mathcal R_v
   =\{v+s(z-v):z\in Z,\ s\ge1\}.
\]
These semialgebraic sets have dimension at most three.  Choose
\(y\in C\setminus(\mathcal R_u\cup\mathcal R_v\cup Z)\).
Convexity puts both segments \([u,y]\) and \([y,v]\) in \(C\).
Neither segment meets \(Z\): an intersection point would place
\(y\) in the corresponding set \(\mathcal R_u\) or
\(\mathcal R_v\).  Hence \(C\setminus Z\) is path connected.
Its locally constant root label is constant, say \(j(C)\).

Define \(\Phi_C=g_{j(C)}|_C\).  This is a holomorphic,
semialgebraic, positively homogeneous root on all of \(C\), and
it agrees with \(\Phi\) almost everywhere there.  All remaining
strata and all hyperplanes have measure zero, which proves the
proposition.
\end{proof}

\section{Poles on thin polyhedral chambers}
\label{sec:poles}

We use the fixed radial cutoff \(\chi_*\) from
\eqref{sel:fixed-cutoff}. In particular, it is equal to \(1\) when
\(3/4\leq|\eta|\leq5/4\), and the cutoff at the original frequency
\(R_0=2\) is \(\chi_*(\zeta/2)\), as in
\eqref{sel:fixed-band}. We prove that this fixed-band critical estimate
excludes a pole even when the selected sheet occupies a chamber that
approaches the pole direction through a shrinking range of radial
arguments. The proof also applies to any fixed bounded time disk \(D\)
with nonempty interior in place of \(\mathbb D\).

\begin{proposition}[Essential boundedness of a successful selection]
\label{prop:no-poles}
Let \(P(\tau,\zeta_1,\zeta_2)\) be a nonzero homogeneous polynomial
of positive temporal degree,
and let \(\Phi\) be a root selection on a full-measure conic set,
homogeneous under positive real dilations. Suppose that there is a
finite arrangement of real linear hyperplanes such that, on each
open chamber, \(\Phi\) agrees almost everywhere with a holomorphic
root of \(P\).

Let \(D\subset\C\) be a fixed bounded time disk with nonempty interior.
If
\begin{equation}
 \left\|
  (2\pi)^{-4}\int_{\C^2}
  e^{i\operatorname{Re}(z\cdot\zeta-t\Phi(\zeta))}
      \chi_*(\zeta/2)\widehat f(\zeta)\,d\zeta
 \right\|_{L^4(\C^2\times D)}
 \leq C_*\|f\|_{L^4(\C^2)}
 \label{pole:fixed-band-assumption}
\end{equation}
for all Schwartz functions \(f\), then
\begin{equation}
 \mathop{\rm ess\,sup}_{\zeta\ne0}
          \frac{|\Phi(\zeta)|}{|\zeta|}<\infty.
 \label{pole:essential-bound}
\end{equation}
Only the selected sheet is required to be considered; other roots of
\(P\) may remain finite at a direction where that sheet has a pole.
\end{proposition}

\begin{proof}
Changing \(\Phi\) on a null set does not affect
\eqref{pole:fixed-band-assumption}. We therefore use the holomorphic
representative on each chamber. These representatives retain positive
real homogeneity. For a fixed \(a>0\), the two holomorphic functions
\(\Phi(a\zeta)\) and \(a\Phi(\zeta)\) agree almost everywhere on the
chamber, and hence agree everywhere there. This holds for every
\(a>0\).
Continuity on an open chamber also shows that a pointwise failure of
a uniform bound there is an essential failure: every strict
superlevel set that is nonempty contains an open set.

\subsection*{An unbounded chamber contains a fixed Puiseux pole}

Write \(P=GQ\), where \(G\) is the greatest common divisor of the
temporal coefficients. Every chamberwise holomorphic representative
is a root of \(Q\): this is true on the open set \(G\ne0\), and the
identity extends to the chamber by continuity. Let \(Q_{\mathrm{sf}}\)
be its square-free part. The leading temporal
coefficient and discriminant of \(Q_{\mathrm{sf}}\)
are nonzero homogeneous binary polynomials, so their zeros determine
finitely many directions in \(\mathbb{CP}^1\).

Away from these directions, the elementary polynomial root bound
gives a uniform bound on the roots over compact frequency-direction
sets. Near any exceptional direction, choose unitary complex linear
coordinates
\[
 \zeta_1=L(\zeta),\qquad \zeta_2=M(\zeta)
\]
in which that direction is \(\zeta_1=0\), and put
\(w=\zeta_1/\zeta_2\). On a fixed simply connected punctured sector,
Lemma~\ref{lemma:puiseux} gives convergent Puiseux expansions for all
the algebraic roots.

Apply the real hyperplane refinement from
Section~\ref{sec:globalization} to these exceptional directions.
The refinement depends only on the exceptional lines and their
Puiseux neighborhoods, so it requires no bound on the selected
root. The spherical closure of each refined
chamber meets at most one exceptional line. If it meets \(L=0\),
the entire chamber lies in the corresponding Puiseux chart, with
\(\arg(L/M)\) confined to an interval of width less than \(\pi/4\)
strictly inside a single sector.

Suppose that \eqref{pole:essential-bound} fails. Since there are
finitely many refined chambers, one of their holomorphic
representatives is unbounded on its unit spherical section. Choose
a sequence in this chamber along which its modulus tends to
infinity, and take a limiting unit direction. The root bound forces
this limiting direction to be exceptional.

Denote the resulting chamber by \(C\), and use the unitary coordinates
associated with its exceptional line. On the whole of \(C\), all
roots are given by
\[
 \tau=\zeta_2g_j(\zeta_1/\zeta_2)
\]
for fixed Puiseux branches \(g_j\) on the chosen sector. The chamber
is connected and contains no discriminant point, so its selected
holomorphic root equals one fixed member of this list. Its
unboundedness forces that member to have a negative leading
exponent. Thus, on \(C\),
\begin{equation}
 \Phi(\zeta_1,\zeta_2)=\zeta_2g(\zeta_1/\zeta_2),\qquad
 g(w)=w^{-\lambda}H(w^{1/e}),
 \quad
 \lambda>0,\quad H(0)\ne0.
 \label{pole:selected-puiseux}
\end{equation}
All powers refer to one fixed branch on a sector slightly larger than
the set of arguments arising in \(C\).

After a positive real dilation of the limiting point, choose
\[
 \zeta_0=(0,r_0)\in\overline C,\qquad |r_0|=2.
\]
The initial unitary frequency change preserves the radial cutoff
\(\chi_*\), as well as the spatial Lebesgue norms, so it has not
changed the assumed estimate.

\subsection*{A product box in the polyhedral tangent cone}

The closure of \(C\) need not contain an open set of the exceptional
complex line. In particular, a fixed complex disk of radial
frequencies need not remain in \(C\) as \(w\to0\). We instead use a
radial disk of radius proportional to the angular scale.

Write
\[
 C=\{\zeta:\ell_\nu(\zeta)>0,\ 1\leq\nu\leq N\},
\]
where the \(\ell_\nu\) are real linear forms. Choose an interior vector
\(a=(a_1,a_2)\in C\) with \(a_1\ne0\), and set
\[
 u_*=\frac{a_1}{r_0},\qquad v_*=a_2.
\]
For every active inequality, namely every \(\nu\) such that
\(\ell_\nu(\zeta_0)=0\), we have
\[
 \ell_\nu(r_0u_*,v_*)=\ell_\nu(a)>0.
\]
Choose fixed small complex disks \(U\) about \(u_*\) and \(V\) about
\(v_*\), with compact closures, so that \(U\) stays away from zero and
\[
 \ell_\nu(r_0u,v)\geq c>0
 \quad
 ((u,v)\in\overline U\times\overline V)
\]
for every active inequality. There are uniform bounds for all the
other linear expressions on this compact product.

For \(\delta>0\), put
\[
 r=r_0+\delta v,\qquad
 \zeta=(\delta r u,r)
       =\zeta_0+\delta(r_0u,v)+\delta^2(vu,0).
\]
For active inequalities,
\[
 \ell_\nu(\zeta)\geq c\delta-C\delta^2>0
\]
when \(\delta\) is sufficiently small. For inactive inequalities the
positive constant \(\ell_\nu(\zeta_0)\) absorbs the terms of order
\(\delta\) and \(\delta^2\). Consequently there is \(\delta_1>0\)
such that
\begin{equation}
 (\delta(r_0+\delta v)u,r_0+\delta v)\in C
 \quad
 (0<\delta<\delta_1,\ (u,v)\in U\times V).
 \label{pole:uniform-tangent-membership}
\end{equation}
Shrink \(U\), if necessary, so that its closure lies strictly inside
the fixed Puiseux sector in \eqref{pole:selected-puiseux}.

Define
\[
 M=\delta^{-\lambda},\qquad
 Q_\delta(u)=\delta^\lambda g(\delta u)
           =u^{-\lambda}H((\delta u)^{1/e}).
\]
On \(U\) and a fixed slightly larger neighborhood,
\[
 Q_\delta\longrightarrow H(0)u^{-\lambda}
\]
together with every fixed number of derivatives. After reducing the
disk, for all small \(\delta\) we have
\begin{equation}
 0<c\leq|Q_\delta''(u)|\leq C,
 \qquad Q_\delta'\text{ is injective on a fixed larger disk}.
 \label{pole:uniform-curvature}
\end{equation}
The second assertion follows, for example, by arranging that a fixed
rotation of \(Q_\delta''\) has positive real part and integrating
along line segments.

Let \(A_\delta=\operatorname{diag}(\delta,1)\), and write
\(\eta=(ru,r)\). On the support described in
\eqref{pole:uniform-tangent-membership}, the exact phase identity is
\begin{equation}
 \Phi(A_\delta(ru,r))=r g(\delta u)
                    =M rQ_\delta(u).
 \label{pole:exact-phase-identity}
\end{equation}

\subsection*{Input data on the shrinking radial disk}

Choose \(t_*\in\operatorname{int}D\setminus\{0\}\) and \(s_0>0\) so
that \(t_*+\{|s|\leq s_0\}\subset D\). Choose nonnegative functions
\[
 \theta\in C_c^\infty(U),\qquad
 \rho\in C_c^\infty(V),\qquad \rho\not\equiv0,
\]
with \(\theta=1\) near a closed disk \(U_0\Subset U\) of positive
area. Put
\[
 \rho_\delta(r)=\rho((r-r_0)/\delta)
\]
and define the Schwartz function \(F_\delta\) by
\[
 \widehat F_\delta(ru,r)
   =e^{i\operatorname{Re}(t_*MrQ_\delta(u))}
                 \theta(u)\rho_\delta(r).
\]
The real Jacobian of \((u,r)\mapsto(ru,r)\) is \(|r|^2\).
On the support of \(\rho_\delta\), the quantity \(|r|\) is bounded
above and away from zero. Plancherel therefore gives
\begin{equation}
 \|F_\delta\|_2^2
 \lesssim
   \iint|\theta(u)|^2|\rho_\delta(r)|^2|r|^2\,dA(u)\,dA(r)
 \lesssim\delta^2.
 \label{pole:shrinking-input-l2}
\end{equation}

Fourier inversion writes \(F_\delta(z)\), up to a fixed positive
normalizing constant, as
\[
 \iint
 e^{i\operatorname{Re}\{r[z_1u+z_2+t_*M Q_\delta(u)]\}}
       \theta(u)\rho_\delta(r)|r|^2\,dA(u)\,dA(r).
\]
For fixed \(r\) the angular phase is
\(\operatorname{Re}\{Mt_*r[Q_\delta(u)-b u]\}\), with
\(b=-z_1/(t_*M)\). Its real Hessian has eigenvalues
\(\pm M|t_*rQ_\delta''(u)|\). To see the uniformity in \(b\), choose fixed
disks \(U',U''\) with \(\supp\theta\Subset U'\Subset U''\) in the
region of \eqref{pole:uniform-curvature}, where the rotated second
derivative has real part at least a positive constant. Line segment
integration there gives
\[
 |Q_\delta'(u)-Q_\delta'(v)|\ge c|u-v|
 \qquad (u,v\in\overline{U'}).
\]
If \(b\in Q_\delta'(U')\), its inverse image is the unique critical
point in \(U'\). The nondegenerate stationary-phase estimate is uniform
for critical points in \(\overline{U'}\), since the derivatives are
controlled on \(U''\) and \(|t_*r|\) is bounded above and away from zero.
If \(b\notin Q_\delta'(U')\), injectivity on \(U''\) gives
\(\partial Q_\delta'(U')=Q_\delta'(\partial U')\). Thus
\[
 \inf_{u\in\supp\theta}|Q_\delta'(u)-b|
 \ge c\,\operatorname{dist}(\supp\theta,\partial U').
\]
Integration by parts in \(u\) is uniform in this case. In either case
the angular integral is \(O(M^{-1})\), uniformly in \(z_1\), \(r\)
and small \(\delta\).

Crucially, \(r\) is only a parameter in this step. No derivative falls
on \(\rho_\delta\), and its derivatives of size \(\delta^{-1}\) or
larger play no role. Integration in \(r\) yields
\begin{equation}
 \|F_\delta\|_\infty
 \leq CM^{-1}\int\rho_\delta(r)|r|^2\,dA(r)
 \leq C\delta^2M^{-1}.
 \label{pole:shrinking-input-infinity}
\end{equation}
Combining \eqref{pole:shrinking-input-l2} and
\eqref{pole:shrinking-input-infinity}, we obtain
\begin{equation}
 \|F_\delta\|_4^4
 \leq \|F_\delta\|_\infty^2\|F_\delta\|_2^2
 \leq C\delta^6M^{-2}.
 \label{pole:shrinking-input-l4}
\end{equation}

\subsection*{The output and the expanding normal disk}

Write \(\Psi_\delta(ru,r)=rQ_\delta(u)\), and let
\[
 V_\delta(z,t)
 =(2\pi)^{-4}\int_{\C^2}
  e^{i\operatorname{Re}(z\cdot\eta-tM\Psi_\delta(\eta))}
                 \widehat F_\delta(\eta)\,d\eta.
\]
For \(s=t-t_*\), evaluate this function at
\begin{equation}
 \begin{split}
 z_1&=MsQ_\delta'(u_0),\\
 z_2&=Ms\{Q_\delta(u_0)-u_0Q_\delta'(u_0)\}+q,
 \qquad u_0\in U_0.
 \end{split}
 \label{pole:output-coordinates}
\end{equation}
The angular phase has its unique critical point at \(u=u_0\), and
the critical angular value is zero. The real Hessian has signature
zero. Consequently the two-dimensional stationary phase expansion
has a positive real leading coefficient and gives
\begin{equation}
 \begin{split}
 V_\delta(z,t_*+s)
 ={}&
 \frac{c_1}{M|s|\,|Q_\delta''(u_0)|}\,I_\delta(q)
       +E_\delta(s,u_0,q),\\
 I_\delta(q)={}&
       \int_\C e^{i\operatorname{Re}(rq)}
                         |r|\rho_\delta(r)\,dA(r),\\
 |E_\delta(s,u_0,q)|\leq{}&
       C\delta^2(M|s|)^{-2}.
 \end{split}
 \label{pole:output-main-term}
\end{equation}
Here \(c_1>0\), and the estimates are uniform in \(s/|s|\in S^1\),
in \(u_0\in U_0\), and in every \(q\in\C\), whenever \(M|s|\) is
sufficiently large.

To justify the stated uniformity, factor
\[
 Q_\delta(u)-Q_\delta(u_0)-Q_\delta'(u_0)(u-u_0)
       =(u-u_0)^2B_{\delta,u_0}(u).
\]
The holomorphic factor is nonzero on a uniform neighborhood, with
uniformly controlled derivatives. A square root provides a uniform
holomorphic Morse coordinate, while the complement is nonstationary.
The resulting angular remainder is bounded by
\(C(M|s|)^{-2}\) times \(\rho_\delta(r)\), with \(r\) again only a
parameter. Its radial integral is \(O(\delta^2)\). Moreover,
\(e^{i\operatorname{Re}(rq)}\) is independent of \(u\), so arbitrarily
large \(q\) does not affect any of these angular estimates.

Make the substitution \(r=r_0+\delta v\) in the radial leading term:
\begin{equation}
 I_\delta(q)
 =\delta^2e^{i\operatorname{Re}(r_0q)}
   \int_\C e^{i\operatorname{Re}(\delta vq)}
                       |r_0+\delta v|\rho(v)\,dA(v).
 \label{pole:radial-center-factor}
\end{equation}
Choose a fixed \(c_q>0\) so small that
\(|v|c_q\leq1/3\) on \(\supp\rho\). For
\(|q|\leq c_q/\delta\) and small \(\delta\),
\begin{equation}
 \operatorname{Re}
       \bigl(e^{-i\operatorname{Re}(r_0q)}I_\delta(q)\bigr)
 \geq
 \delta^2\cos(1/3)\frac{|r_0|}{2}
                  \int_\C\rho(v)\,dA(v)
 \geq c\delta^2.
 \label{pole:shrinking-radial-positivity}
\end{equation}
The unimodular centre factor in
\eqref{pole:radial-center-factor} must be removed before taking this
real part; it is not required to stay close to \(1\).

Equations \eqref{pole:output-main-term} and
\eqref{pole:shrinking-radial-positivity} imply, for a fixed sufficiently
large \(C_0\),
\begin{equation}
 |V_\delta(z,t_*+s)|
       \geq c\delta^2(M|s|)^{-1}
 \label{pole:shrinking-pointwise-lower}
\end{equation}
at all points \eqref{pole:output-coordinates} with
\[
 C_0/M\leq|s|\leq s_0,\qquad
 u_0\in U_0,\qquad |q|\leq c_q/\delta.
\]
The disk for \(q\) now has area comparable to \(\delta^{-2}\); this
exactly compensates for the shrinking radial-frequency support.

For fixed \(s\ne0\), the map
\((u_0,q)\mapsto(z_1,z_2)\) in
\eqref{pole:output-coordinates} is injective, since \(Q_\delta'\) is
injective. Its complex Jacobian is \(MsQ_\delta''(u_0)\), and hence
its real Jacobian is
\[
 M^2|s|^2|Q_\delta''(u_0)|^2.
\]
Using \eqref{pole:shrinking-pointwise-lower}, we obtain
\begin{align*}
 \int_{\C^2}|V_\delta(z,t_*+s)|^4\,dz
 &\geq
 c\,\delta^8(M|s|)^{-4}
          (M|s|)^2\delta^{-2}\\
 &=
 c\delta^6M^{-2}|s|^{-2}.
\end{align*}
Integration over the complex time annulus gives
\begin{equation}
 \begin{split}
 \|V_\delta\|_{L^4(\C^2\times D)}^4
 &\geq c\delta^6M^{-2}
        \int_{C_0/M\leq|s|\leq s_0}|s|^{-2}\,dA(s)\\
 &\geq c'\delta^6M^{-2}\log M
 \end{split}
 \label{pole:shrinking-output-l4}
\end{equation}
for all sufficiently small \(\delta\). The same factor \(\delta^6\)
appears in \eqref{pole:shrinking-input-l4} and
\eqref{pole:shrinking-output-l4}. Therefore
\begin{equation}
 \frac{\|V_\delta\|_{L^4_{z,t}}}{\|F_\delta\|_4}
       \geq c(\log M)^{1/4}\longrightarrow\infty.
 \label{pole:shrinking-ratio}
\end{equation}

\subsection*{Return to the one fixed original cutoff}

Define
\[
 f_\delta(z)=F_\delta(A_\delta^Tz),
 \qquad A_\delta=\operatorname{diag}(\delta,1).
\]
Since \(|\det_{\R}A_\delta|=\delta^2\),
\[
 \widehat f_\delta(\zeta)
    =\delta^{-2}\widehat F_\delta(A_\delta^{-1}\zeta),
 \qquad
 \|f_\delta\|_4=\delta^{-1/2}\|F_\delta\|_4.
\]
Its Fourier support lies in \(C\) by
\eqref{pole:uniform-tangent-membership}. By
\eqref{pole:exact-phase-identity}, the corresponding uncut evolution
satisfies
\[
 U_\Phi f_\delta(z,t)=V_\delta(A_\delta^Tz,t),
 \qquad
 \|U_\Phi f_\delta\|_{L^4_{z,t}}
    =\delta^{-1/2}\|V_\delta\|_{L^4_{z,t}}.
\]
The frequency-change factors again cancel in the ratio.

Every original frequency in this support has the form
\[
 \zeta=(\delta(r_0+\delta v)u,r_0+\delta v),
 \qquad (u,v)\in\supp\theta\times\supp\rho.
\]
It converges uniformly to \(\zeta_0=(0,r_0)\), whose norm is \(2\).
For all sufficiently small \(\delta\) it therefore satisfies
\[
 3/2\leq|\zeta|\leq5/2,\qquad \chi_*(\zeta/2)=1.
\]
Thus the single cutoff operator in
\eqref{pole:fixed-band-assumption} is exactly \(U_\Phi f_\delta\) on
all these data. Equation \eqref{pole:shrinking-ratio} contradicts
that estimate.

We conclude that no holomorphic chamber representative can be
unbounded relative to \(|\zeta|\). There are only finitely many
chambers, so their bounds have a finite maximum. Their representatives
agree with the original selection almost everywhere, proving
\eqref{pole:essential-bound}.
\end{proof}

\section{Proofs of the complex classifications and consequences}
\label{sec:classification-completion}

\begin{proof}[Proof of Theorem~\ref{thm:classification}]
Proposition~\ref{prop:selection} proves the equivalence of conditions
\textup{(ii)} and \textup{(iii)}. Under \textup{(iii)}, it constructs
a single admissible selection $\Phi$ that is holomorphic on the
chambers of a finite arrangement of real hyperplanes through the
origin and satisfies
\[
 |\Phi(\zeta)|\le C_P|\zeta|.
\]
Theorem~\ref{thm:bounded-full-range} proves
\eqref{eq:complex-sogge} for this selection, for every finite exponent,
every smooth annular cutoff, and every fixed bounded complex time
disk. This proves \textup{(iii)}$\Rightarrow$\textup{(i)} and the
additional conclusions of the theorem.

Conversely, assume \textup{(i)} and choose an admissible selection
\((E,\Phi)\) satisfying \eqref{eq:complex-sogge}. Taking \(p=4\),
\(R=2\) and \(\chi=\chi_*\) gives \eqref{sel:fixed-band}. Propositions~\ref{prop:flatness}
and~\ref{prop:no-poles} give \eqref{sel:essential-bound}.
On the full-measure cone
\(\{\zeta\in E:G(\zeta)\ne0,\ |\Phi(\zeta)|\le C|\zeta|\}\),
with \(C\) sufficiently large, \(\Phi\) is a root of \(Q\).
The last assertion of Proposition~\ref{prop:selection} therefore
gives a finite root of \(Q\) in every direction, including those
where \(G=0\). This proves \textup{(ii)}.
\end{proof}

\begin{proof}[Proof of Theorem~\ref{thm:selection-classification}]
Condition \textup{(i)} implies \textup{(ii)} by taking $p=4$, any
fixed positive $\eps$, $R=2$, and $\chi=\chi_*$. The permitted factor
$2^\eps$ is a fixed constant.

Assume \textup{(ii)}. Proposition~\ref{prop:flatness} gives a
representative that is holomorphic on the chambers of a finite real
hyperplane arrangement. Proposition~\ref{prop:no-poles} then gives
\eqref{sel:essential-bound}. Thus \textup{(iii)} holds.

Conversely, assume \textup{(iii)}, and denote the holomorphic
representative on a chamber $C$ by $\phi_C$. The root identity holds
everywhere on $C$, since it holds almost everywhere and its left-hand
side is continuous. Positive real homogeneity also holds everywhere:
for each fixed $a>0$, the two holomorphic functions
$\phi_C(a\zeta)$ and $a\phi_C(\zeta)$ agree almost everywhere on
$C$, and hence everywhere there. Here $aC=C$, and dilation preserves
null sets.

Choose a finite constant strictly larger than the essential bound in
\eqref{sel:essential-bound}. The corresponding pointwise bound holds
on each chamber by continuity: any strict violation would hold on a
nonempty open subset and contradict essential boundedness. The
resulting representative is therefore a bounded chamberwise
holomorphic algebraic root selection. Theorem~\ref{thm:bounded-full-range}
applies and proves \eqref{eq:complex-sogge} for every finite exponent,
every smooth annular cutoff, and every fixed bounded complex time
disk. Changing the selection on a null set leaves its Fourier
multiplier unchanged. This proves \textup{(i)} and the final assertion.
\end{proof}

\subsection{An oscillatory product estimate}

\begin{corollary}[Oscillatory product estimate]
\label{cor:product}
Let $\Phi$ be any admissible selection satisfying the equivalent
conditions of Theorem~\ref{thm:selection-classification}. For every
fixed bounded complex time disk $D$, fixed
$\chi_1,\chi_2\in C_c^\infty(\mathcal A_{\C})$, and every $\eps>0$,
\[
 \|T_{\Phi,R}^{\chi_1}f\,T_{\Phi,R}^{\chi_2}h\|_{L^2(\C^2\times D)}
 \le C_\eps R^\eps\|f\|_{L^4(\C^2)}\|h\|_{L^4(\C^2)},
 \qquad R\ge2.
\]
The estimate holds for all $f,h\in L^4(\C^2)$, using the bounded
extensions of the propagators. In particular it holds for two
angularly separated pieces.
\end{corollary}

\begin{proof}
Apply \eqref{eq:complex-sogge}, with the bounded-disk conclusion of
Theorem~\ref{thm:selection-classification}, at $p=4$ with loss
$\eps/2$ to each factor, and then use H\"older's inequality.
\end{proof}

\subsection{Puiseux orders and switching normals}

The two geometric conditions in the selection classification can be
read from finite algebraic data. Pass to the primitive square-free
characteristic polynomial. Its leading temporal coefficient and
discriminant define finitely many exceptional directions in
$\mathbb{CP}^1$. On the complement of the corresponding complex
lines, choose a finite smooth conic semialgebraic stratification
compatible with the selected root labels, as in the proof of
Proposition~\ref{prop:flatness}. A three-dimensional stratum is a
genuine switching stratum when its two adjacent open strata carry
distinct root sheets.

If these genuine switching strata have vanishing second fundamental
form, the same proof places them in finitely many real hyperplanes
through the origin. Refine that arrangement by the real argument cuts
used in Sections~\ref{sec:globalization} and \ref{sec:poles}. Near
each exceptional direction, the selected root on a chamber is then
represented by one fixed Puiseux sheet
\[
 \Phi(\zeta)=\zeta_2g(\zeta_1/\zeta_2),
 \qquad
 g(w)=\sum_{k=k_0}^{\infty}b_k w^{k/e},\quad b_{k_0}\ne0.
\]
An identically zero sheet is included separately. The coefficients and
leading exponent belong to the sheet actually selected on that
chamber.

\begin{corollary}[Finite tests for a prescribed selection]
\label{cor:selection-geometric}
For an admissible semialgebraic selection, the full complex local
smoothing estimates hold if and only if:
\begin{enumerate}[label=\textup{(\alph*)}]
 \item every smooth three-dimensional stratum of a genuine switching
 interface, away from the exceptional complex lines, has vanishing
 second fundamental form; and
 \item after the resulting finite real hyperplane refinement, every
 selected Puiseux sheet approaching an exceptional direction has
 $k_0/e\ge0$, or is identically zero.
\end{enumerate}
Equivalently, the real Gauss map of the smooth switching strata has
finite image, and none of the selected sheets has a pole at a boundary
direction approached by its chamber.
\end{corollary}

\begin{proof}
The finite semialgebraic conic stratification in the proof of
Proposition~\ref{prop:flatness} shows that \textup{(a)} is exactly
the finite hyperplane condition, modulo lower-dimensional sets and
artificial boundaries carrying the same root. Indeed, on every
connected smooth switching stratum, vanishing second fundamental
form makes the normal line constant. Conicity makes its containing
affine hyperplane pass through the origin. After adding these
finitely many hyperplanes, interfaces carrying the same root glue,
and the remaining set of real dimension at most two cannot disconnect
an open convex chamber. Thus a single holomorphic root represents
the selection almost everywhere on each chamber. Conversely, a
finite hyperplane representation forces every genuine smooth
switching stratum to be flat. A continuous Gauss map with finite
image is constant on every connected stratum, and therefore has zero
differential; this proves the equivalent formulation in terms of
normals.

On a Puiseux sector, $k_0/e<0$ is equivalent to a pole, whereas
$k_0/e\ge0$ gives a bounded branch. There are finitely many chambers,
exceptional directions, and algebraic sheets. Away from fixed
neighborhoods of these directions, the polynomial root bound is
uniform on the remaining compact angular set. Near them, a selected
sheet with nonnegative leading exponent is bounded. A negative
leading exponent makes the selected holomorphic representative
unbounded along its approaching chamber; by continuity this is an
essential, rather than merely pointwise, failure of boundedness.
Consequently \textup{(b)} is equivalent to essential boundedness.
Apply Theorem~\ref{thm:selection-classification}.
\end{proof}

In particular, within a class where finite real hyperplane cuts are
already part of the admissibility requirement, the only remaining
condition is \eqref{sel:essential-bound}. For the larger semialgebraic
class, the two square roots in Section~\ref{sec:selection-statements}
show that boundedness alone is insufficient.

\subsection{If complex homogeneity is imposed}

\begin{corollary}\label{cor:complex-homogeneous}
Suppose, in addition, that the admissible selection is homogeneous under
all nonzero complex dilations, with this identity understood almost
everywhere for each fixed dilation. It satisfies the equivalent
conditions of Theorem~\ref{thm:selection-classification} if and only if
it agrees almost everywhere with a complex linear form
$L(\zeta)=a\zeta_1+b\zeta_2$. In that case $\tau-L(\zeta)$ divides
$P$.
\end{corollary}

\begin{proof}
A complex linear phase gives a spatial translation, so it satisfies
the estimates. Conversely, choose the bounded chamberwise holomorphic
representative supplied by the theorem, with cutting hyperplanes
$H_1,\ldots,H_N$. For each $\nu$, the intersection
\[
 \Lambda_\nu=H_\nu\cap iH_\nu
\]
is a complex line. If $\zeta_0$ lies outside their union, then, for
each $\nu$, the function
$\theta\mapsto\ell_\nu(e^{i\theta}\zeta_0)$, for a defining real
linear form $\ell_\nu$, is a nonzero sinusoid. Choose
$\alpha\in S^1$ so that $\alpha\zeta_0$ avoids every $H_\nu$.
On a neighborhood of $\zeta_0$ the function
\[
 F_\alpha(\zeta)=\alpha^{-1}\Phi_C(\alpha\zeta)
\]
is holomorphic, where $C$ is the chamber containing
$\alpha\zeta_0$. Complex homogeneity makes $F_\alpha$ agree almost
everywhere with the original selection. Different choices of
$\alpha$ therefore agree on overlaps by continuity. They define a
holomorphic function off the finite union of the $\Lambda_\nu$.

Essential boundedness holds pointwise on this holomorphic
representative. Each line away from the origin is removable by the
one-variable removable singularity theorem, with the other complex
coordinate as a parameter. Explicitly, in local coordinates where
the line is $w_1=0$, integration of
$F(s,w_2)/(s-w_1)$ over a fixed small circle $|s|=\rho$ gives a
holomorphic extension in both variables; boundedness gives agreement
on the punctured polydisk. Distinct complex lines through the origin
do not meet away from the origin, so this removes all line
singularities there. The remaining isolated point at the origin is
also removable. On a sufficiently small polydisk, the same Cauchy
integral over a nonzero circle in the first coordinate defines an
extension, agrees with $F$ when the second coordinate is nonzero,
and hence agrees throughout the punctured polydisk by continuity.

The resulting function is entire. Positive real homogeneity passes
to the extension by continuity, so its Taylor expansion at zero has
only terms of total degree one. It is therefore $L$ as claimed. The
polynomial identity $P(L(\zeta),\zeta)=0$ holds everywhere, and
division by the monic linear polynomial $\tau-L(\zeta)$ proves the
divisibility.
\end{proof}

\section{Comparison of real and complex local smoothing}
\label{sec:comparison}

Exponential growth and damping have opposite effects on the
comparison of the two polynomial classes.

\begin{corollary}[The two polynomial classes are not nested]
\label{cor:not-nested}
Identify the coefficient rings in the two definitions with
$\C[\tau,u_1,u_2]$ by using real or complex values of the spatial
variables. Then neither $\mathsf{RLS}_2$ nor $\mathsf{CLS}_2$ contains
the other.
\end{corollary}

\begin{proof}
Consider first
\[
 A(\tau,u)=(\tau-iu_2)^2.
\]
It is homogeneous and monic in $\tau$, so
Corollary~\ref{cor:monic} gives $A\in\mathsf{CLS}_2$.
On real frequencies its only root is $i\xi_2$. On the open semicircle
$\xi_2>0$ this root has positive imaginary part, so the stability
condition in Theorem~\ref{real:thm:phi} fails. Therefore
$A\notin\mathsf{RLS}_2$.

Conversely, consider
\[
 B(\tau,u)=(u_2\tau-u_1^2)^2+u_1^4
          =u_2^2\tau^2-2u_2u_1^2\tau+2u_1^4.
\]
This is \(P_+\) of Section~\ref{real:sec:examples}. Its stable
selection has damping equal to the absolute value of its real part,
so \(B\in\mathsf{RLS}_2\).
The common factor of all three temporal coefficients of $B$ is $1$,
whereas
\[
 \gcd(-2u_2u_1^2,u_2^2)=u_2
\]
up to a nonzero constant. Theorem~\ref{thm:classification} gives
$B\notin\mathsf{CLS}_2$.
\end{proof}

For \(A\) the complex-time propagator acts by translation on
frequency-localized data, whereas the real-time multiplier grows
exponentially on an open half-space. For \(B\) damping compensates
for the pole in real time, whereas the primitive polynomial has no
finite root over the complex projective direction \([1:0]\).

\enlargethispage{1.2\baselineskip}
\smallskip
\section*{Acknowledgments}
This work was supported by the National Key R\&D Program of China (2025YFA1017603).

\section*{AI Declaration}
We used ChatGPT (OpenAI) to explore possible proof strategies, assist with calculations, identify related work, and edit the prose. We independently checked the mathematical arguments and take responsibility for the manuscript, including its references.

\medskip
{\small
\noindent
(Bin Deng) School of Mathematics and Statistics, Wuhan University, Wuhan,
Hubei 430072, P.R. China.
Email: \href{mailto:dbmath@whu.edu.cn}{dbmath@whu.edu.cn}
\par\smallskip
\noindent
(Jiahuan Li and Yilu Liu) School of Mathematical Sciences, University of
Science and Technology of China, Hefei, Anhui 230026, P.R. China.
Emails: \href{mailto:jiahuan@mail.ustc.edu.cn}{jiahuan@mail.ustc.edu.cn},
\href{mailto:liuylgeoanaly@mail.ustc.edu.cn}{liuylgeoanaly@mail.ustc.edu.cn}
\par}
\end{document}